\documentclass[preprint,11pt]{elsarticle}

\biboptions{numbers}
\usepackage[a4paper,margin=2.5cm]{geometry}
\usepackage[T1]{fontenc}
\usepackage{lmodern}
\usepackage{amsmath,amssymb,amsthm}
\numberwithin{equation}{section}
\usepackage{enumitem}
\usepackage{booktabs}
\usepackage{array}
\usepackage{xcolor}
\usepackage[colorlinks,linkcolor=blue!55!black,citecolor=blue!55!black,urlcolor=blue!55!black]{hyperref}

\setlist[itemize]{topsep=2pt,itemsep=1pt,parsep=0pt}
\setlist[enumerate]{topsep=2pt,itemsep=1pt,parsep=0pt}

\newtheoremstyle{noteplain}{\medskipamount}{\medskipamount}{\itshape}{}{\bfseries}{.}{.5em}%
{\thmname{#1}\thmnumber{ #2}\thmnote{ (#3)}}
\newtheoremstyle{noterem}{\medskipamount}{\medskipamount}{\normalfont}{}{\itshape}{.}{.5em}%
{\thmname{#1}\thmnumber{ #2}\thmnote{ (#3)}}
\theoremstyle{noteplain}
\newtheorem{theorem}{Theorem}[section]
\newtheorem{lemma}[theorem]{Lemma}
\newtheorem{proposition}[theorem]{Proposition}
\newtheorem{corollary}[theorem]{Corollary}
\theoremstyle{noterem}
\newtheorem{remark}[theorem]{Remark}

\newcommand{\R}{\mathbb{R}}
\newcommand{\nrm}[1]{\lVert #1\rVert}
\newcommand{\abs}[1]{\lvert #1\rvert}
\newcommand{\ip}[2]{\langle #1,#2\rangle}
\newcommand{\Ialpha}{I_{\alpha}}
\newcommand{\hM}{\widehat{M}}
\newcommand{\Jdelta}{j_{\delta}}
\newcommand{\Nnod}{\mathcal{N}^{\mathrm{nod}}}

\begin{document}
	\begin{frontmatter}

		\title{Sign-changing normalized solutions of the Kirchhoff--Choquard equation: existence and mass intervals}

		\author[label1]{Dechen Wang\corref{cor1}}
		\address[label1]{School of Mathematics and Statistics, Shandong Normal University, Jinan 250014, China}
		\cortext[cor1]{Corresponding author. E-mail address: wangdc1009@163.com.}

		\begin{abstract}
			\noindent
			We study sign-changing solutions of the Kirchhoff--Choquard equation
			$-M(\nrm{\nabla u}_{2}^{2})\Delta u+\lambda u=(\Ialpha*\abs{u}^{p})\abs{u}^{p-2}u$
			with prescribed mass $\nrm{u}_{2}^{2}=c$ on a bounded domain under subcritical growth. Since the sign-changing class is \emph{open} in the mass sphere and its energy infimum is generally unattained, we fix $\lambda$, minimize the action over the \emph{nodal Nehari set} closed by a mass truncation, and sweep $\lambda$ to match the mass.

			\smallskip
			\noindent
			For a general modulus $M$, uniform negative definiteness ensures that a sufficiently small truncation attains a sign-changing minimizer. Under an \emph{inactivity condition}, the one-sided derivatives of the truncated value function are half the minimum and maximum masses of truncated ground states; if the mass is single-valued, these fill an interval and every mass therein is attained. For $b>0$ below the sharp dichotomy threshold $q=2(\kappa+1)$, these bounds and the large-frequency growth of the truncated level remove single-valuedness on a half-line, provided negative definiteness persists there (automatic for $p>2\kappa+2$, in the odd class, and on an explicit bounded frequency range in the remaining band). At large frequency the Kirchhoff term forces positive mass on both nodal components, making inactivity automatic for every fixed truncation when $\kappa\ge2$ and for a sufficiently small one when $\kappa=1$.

			\smallskip
			\noindent
			For $b=0$ the truncation is exact below a checkable threshold, and on compact frequency windows where the mass is single-valued, untruncated ground states carry a mass interval. In the odd class with $b>0$, the constraint qualification is uniform and free of $\delta$, yielding an unconditional half-line of masses.

		\end{abstract}


	\end{frontmatter}
	\vspace*{-6pt}

	\noindent

	\section{Introduction and main results}\label{sec:intro}

	\subsection{Background and hypotheses}
	\textbf{The problem.} We consider the Kirchhoff--Choquard equation
	\begin{equation}\label{eq:eq}
		-M\bigl(\nrm{\nabla u}_{2}^{2}\bigr)\Delta u+\lambda u=\bigl(\Ialpha*\abs{u}^{p}\bigr)\abs{u}^{p-2}u,\qquad u\in H^{1}_{0}(\Omega),
	\end{equation}
	with $\Omega\subset\R^{N}$ a bounded smooth connected domain, $M(t)=a+bt^{\kappa}$ and $\Ialpha$ the Riesz potential, under the \emph{mass constraint} $\nrm{u}_{2}^{2}=c$; here $\lambda\in\R$ is the Lagrange multiplier of the constraint and the pair $(u,\lambda)$ is a \emph{normalized solution}. Two nonlocalities act at once: in $M(\tau)$ the tension is slaved to the gradient energy $\tau=\nrm{\nabla u}_{2}^{2}$ rather than to the local strain \cite{Kirchhoff83}, and the Choquard term models polaron/Hartree--Fock interaction \cite{Lieb77,Lions80,Pekar54}.

	\smallskip
	\noindent

	One-signed normalized solutions of Kirchhoff--Choquard equations and systems have been obtained at fixed mass, without the frequency as a sweeping parameter \cite{FeiZhang2024,Gao2026,GoelGupta2026,GoelGuptaRai2025,Guo2026,LiuSun2024,Liu2019,WangSun2025,WangSunLiu2025}; they correspond to the one-signed case (Remark \ref{rem:consist}). Sign-changing solutions at \emph{fixed} frequency have been obtained by minimization on the nodal Nehari set \cite{ZhongTang2018}, by a Coxeter-symmetric min--max \cite{Xia2023}, and by a gluing and Brouwer degree argument yielding radial solutions with a prescribed number of sign changes \cite{ChenZhou2022}; the minimization device gives sign-changing solutions with a prescribed number of sign changes \cite{Deng2015} and least-energy sign-changing solutions \cite{YaoMu2017,YangTang2025} for the Kirchhoff equation with a \emph{local} nonlinearity, and has been implemented for Kirchhoff--Choquard in the \emph{discrete} setting \cite{DiscKC}. Under a mass constraint, Wang--Chang \cite{WangChang} use a localized symmetric min--max for the \emph{local} Kirchhoff equation on bounded domains, covering every prescribed mass in the $L^{2}$-subcritical range and small mass in the critical and supercritical regimes, and De Coster--Dovetta--Galant--Serra \cite{CDGS} develop the action approach for the \emph{local} NLS on bounded domains. There the modulus is constant, so along an amplitude scaling $u\mapsto su$ the nodal Nehari conditions contain only the two powers $s^{2}$ and $s^{2p}$, with no intermediate term; this scaling structure is what the action approach exploits (see \S\ref{sec:auto}), and it is lost when $M$ is non-constant. None of the works above treats the Choquard convolution together with a non-constant modulus and the frequency as a sweeping parameter.

	\smallskip
	\noindent

	Closest to the action part of the present paper is R\u{a}dulescu--Wang--Zhang \cite{RWZ2026}, who treat the \emph{local} Kirchhoff equation on bounded domains in the range $p>4$. At this threshold every nodal fibre has a unique global maximizer and the nodal Nehari projection is non-degenerate, so no truncation is needed. They prove attainment and the one-sided derivative formula for the action level, compare action ground states with least-energy normalized nodal solutions above an explicit mass threshold, describe the large-mass two-peak and small-mass second-eigenvalue asymptotics, and construct planar domains where the comparison fails at arbitrarily small mass. The local nonlinearity and $p>4$ are essential to these refinements; in the Kirchhoff--Choquard equation the convolution couples the two sign parts, and below the analogue $p>2\kappa+2$ of their threshold the nodal projection need not be non-degenerate, which is why the present paper works with a closed truncation and the non-singularity analysis of \S\ref{sec:nehariset}.

	\smallskip
	\noindent

	In this paper we address \eqref{eq:eq} and look for \emph{sign-changing} normalized solutions with a prescribed mass, in the continuous bounded-domain setting and without any restriction on the mass.

	\smallskip
	\noindent

	\textbf{Why not minimization.} At \emph{fixed} frequency, sign-changing solutions are obtained by minimizing over the nodal Nehari/Pohozaev set, and their energy is strictly above the ground-state level. Under a mass constraint the sign-changing class $\{u\in H^{1}_{0}(\Omega):\ \nrm{u}_{2}^{2}=c,\ u^{\pm}\not\equiv0\}$ is \emph{open} in the mass sphere, and its constrained energy infimum is in general not attained: a minimizing sequence may converge to a one-signed function, i.e.\ to the boundary $\{u^{+}\equiv0\}\cup\{u^{-}\equiv0\}$ of the class. We therefore do not minimize over it: we fix $\lambda$, minimize over the nodal Nehari set closed by a mass truncation, and then sweep $\lambda$ to match a prescribed mass. This is the one-parameter action method of De Coster--Dovetta--Galant--Serra, whose key conclusion is that the mass set is an interval. Two effects of the Kirchhoff modulus are new: it is evaluated at the \emph{total} gradient energy $\tau=\tau(u^{+})+\tau(u^{-})$, so the two Nehari conditions are coupled, and the amplitude fibre is no longer monotone; the nodal Nehari conditions, the regularity of $\lambda(\cdot)$ and the non-singularity therefore need new arguments, and produce new hypotheses.

	\smallskip
	\noindent

	\textbf{Hypotheses.} We collect the standing assumptions of the paper.
	\begin{enumerate}[label=(H\arabic*),leftmargin=2.8em,itemsep=1pt]
		\item $N\ge3$, $0<\alpha<N$, $\alpha>(N-4)^{+}$;
		\item $M(t)=a+bt^{\kappa}$, $a>0$, $b\ge0$, $\kappa\ge1$;
		\item $2<p<p_{\alpha}^{*}:=\dfrac{N+\alpha}{N-2}$ and $q:=Np-N-\alpha$ satisfies $q>2$;
	\end{enumerate}
	and one further condition, specific to the Kirchhoff structure:
	\begin{enumerate}[label=(H\arabic*),start=4,leftmargin=2.8em,itemsep=1pt]
		\item $p>\kappa+1$: it makes the action \emph{bounded below} on the nodal Nehari set \eqref{eq:lower} and the order comparison in the non-emptiness argument strict; it is not needed when $b=0$.
	\end{enumerate}

	\emph{The admissible window.} With $b>0$, \textup{(H3)} and \textup{(H4)} confine $p$ to
	\[
	p\in\bigl(\kappa+1,\ p_{\alpha}^{*}\bigr)\cap\Bigl(\tfrac{N+\alpha+2}{N},\infty\Bigr),
	\]
	non-empty if and only if $\alpha>(N-2)\kappa-2$; there $q>2$ is the binding growth constraint when $\alpha\ge N\kappa-2$, while $p>\kappa+1$ decides non-emptiness at the endpoint $\alpha=(N-2)\kappa-2$.

	Throughout, $C$ denotes a positive constant, independent of $u$, whose value may change from line to line and whose dependence on the data is indicated where it occurs; $\|\cdot\|_{q}$ denotes the norm of $L^{q}(\Omega)$ and $|\Omega|$ its measure. For $u\in H^{1}_{0}(\Omega)$ we set $u^{\pm}:=\max\{\pm u,0\}$ and $\tau(u):=\nrm{\nabla u}_{2}^{2}$. All thresholds below depend only on $N,\alpha,p,\kappa,a,b,\Omega$ and, where applicable, on $\lambda$ and the fixed reference function $v$. A numeral subscript marks a constant local to the proof in which it occurs, while constants in statements carry a distinguishing mark, as $\delta_{*}$, $\hat\delta$, $C_{\star}$ or $\sigma_{\star}$.

	Two constants are used throughout: $\lambda_{1}(\Omega)$ is the first Dirichlet eigenvalue of $-\Delta$ on $H^{1}_{0}(\Omega)$ and $\lambda_{*}:=-a\lambda_{1}(\Omega)$. We also set
	\[
	a_{\lambda}:=a+\frac{\min\{\lambda,0\}}{\lambda_{1}(\Omega)},
	\quad
	\gamma_{0}(\lambda):=\Bigl(\frac12-\frac{1}{2p}\Bigr)a_{\lambda},
	\]
	both positive exactly when $\lambda>\lambda_{*}$. Finally, $R_{\Omega}>0$ denotes any number with $2R_{\Omega}\ge\operatorname{diam}\Omega$, so that $I_{\alpha}(x-y)\ge(2R_{\Omega})^{\alpha-N}$ for distinct $x,y\in\Omega$.

	$J_{\lambda}$ is the energy functional associated with \eqref{eq:eq}; its explicit formula is recorded in \S\ref{sec:set}.

	For $\delta>0$ put
	\begin{equation}\label{eq:trunc}
		\Nnod_{\lambda,\delta}:=\bigl\{u\in H^{1}_{0}(\Omega):\ J_{\lambda}'(u)[u^{+}]=J_{\lambda}'(u)[u^{-}]=0,\ \nrm{u^{\pm}}_{2}\ge\delta\bigr\},
	\end{equation}
	a \emph{closed} subset of $H^{1}_{0}(\Omega)$, to which the variational principle applies directly (\S\ref{sec:nehariset}), and let
	\begin{equation}
		\Jdelta(\lambda):=\inf_{\Nnod_{\lambda,\delta}}J_{\lambda}.
	\end{equation} The truncation keeps both nodal parts away from zero; Theorem \ref{thm:exist} shows that the minimizer satisfies $\nrm{u^{\pm}}_{2}>\delta$ and is therefore a sign-changing solution of \eqref{eq:eq}.

	Write $\mathfrak{M}_{\delta}:=\{\nrm{u}_{2}^{2}:\ u\in\Nnod_{\lambda,\delta},\ \lambda>\lambda_{*},\ J_{\lambda}(u)=\Jdelta(\lambda)\}$ for the set of masses realized by truncated ground states. Whenever $K_{\lambda,\delta}\ne\varnothing$, put $m_{\delta}^{-}(\lambda):=\min_{u\in K_{\lambda,\delta}}\nrm{u}_{2}^{2}$ and $m_{\delta}^{+}(\lambda):=\max_{u\in K_{\lambda,\delta}}\nrm{u}_{2}^{2}$; when the mass is single-valued on $K_{\lambda,\delta}$, we write $m_{\delta}(\lambda)$ for its common value.

	\emph{Uniform negative definiteness.} Let $\mathcal M(u)$ be the $2\times2$ matrix of the nodal constraint at $u$ displayed in \eqref{eq:matM2}. The natural-constraint and compactness arguments of \S\ref{sec:nehariset} require $\mathcal M(u)$ to be uniformly negative definite on the sublevel set
	\begin{equation}\label{eq:X}
		X_{\lambda,\delta}:=\bigl\{u\in\Nnod_{\lambda,\delta}:\ J_{\lambda}(u)\le\Jdelta(\lambda)+1\bigr\},
	\end{equation}
	that is,
	\begin{equation}\label{eq:NDminus}
		\textup{(ND)}_{\lambda,\delta}:\qquad \mathcal M(u)\ \le\ -\gamma I\quad\text{for every }u\in X_{\lambda,\delta},\ \text{with }\gamma>0\text{ independent of }u .
	\end{equation}

	\subsection{Main method and results}

	\textbf{Method.} Three structural properties carry the argument.
	\begin{itemize}
		\item \emph{Affine structure.} On the nodal Nehari set the action is affine in the frequency, with $\lambda$-independent coefficients, so prescribing the mass reduces to one dimension.
		\item \emph{Natural constraint.} A quantitative deformation lemma and a Brouwer-degree argument on the two-dimensional scaling plane show that local minimizers on the truncated set are critical points, under the uniform negative definiteness \eqref{eq:NDminus}.
		\item \emph{Non-emptiness and compactness.} Non-emptiness comes from a Poincar\'e--Miranda argument with an explicit threshold, and attainment from Ekeland's principle on a closed truncated sublevel set.
	\end{itemize}

	\emph{On novelty.} What is new is the \emph{normalized} framework: the \textbf{affine structure} of the nodal Nehari set, the \textbf{mass interval}, the \textbf{closed truncation}, and the \textbf{sharp mass-positivity dichotomy} of Theorem \ref{thm:dichotomy}, which identifies $q=2(\kappa+1)$ as the exponent separating a uniform positive mass bound from concentration-driven collapse. Two further results complete the picture: for $M\equiv a$ the truncation is variationally exact below a checkable threshold (Proposition \ref{prop:exact}), and in the odd class with $b>0$ the constraint qualification is uniform and free of $\delta$, which yields an \emph{unconditional} mass interval and the large-frequency scaling of the odd level (Theorems \ref{thm:oddinterval} and \ref{thm:oddscale}). For the general truncated class, the level has the same large-frequency scaling without any attainment assumption and both nodal components have a large-frequency lower bound; below the threshold, assuming \textup{(ND)}$_{\lambda,\delta}$ on a half-line, a half-line mass interval follows without single-valuedness or a prior inactivity assumption (Propositions \ref{prop:generaltrunc}, \ref{prop:masscomp} and \ref{prop:gtrunc}).

	\begin{theorem}[Truncated nodal action ground states]\label{thm:exist}
		Assume \textup{(H1)--(H4)} and let $\lambda>\lambda_{*}$. Fix $v\in H^{1}_{0}(\Omega)$ with $v^{\pm}\not\equiv0$. There is $\hat\delta=\hat\delta(\lambda;v)>0$ such that for every $\delta\in(0,\hat\delta)$ satisfying \textup{(ND)}$_{\lambda,\delta}$, the level $\Jdelta(\lambda)$ is attained at some $u\in\Nnod_{\lambda,\delta}$, which is a sign-changing weak solution of \eqref{eq:eq} with $\nrm{u^{\pm}}_{2}>\delta$, and moreover $u\in C^{1,\beta_0}(\overline\Omega)\cap C^{2,\beta_0}_{\mathrm{loc}}(\Omega)$ for some $\beta_0\in(0,\min\{\alpha,1\})$.
	\end{theorem}

	\begin{remark}[A partial removable range for \textup{(ND)}]\label{rem:ndflow}
		In the non-empty range $\kappa+1<p\le2\kappa$ (which forces $\kappa>1$), the descending-flow invariant-set method of Liu--Sun \cite{LiuSun2001} is expected to apply to the present Kirchhoff--Choquard problem and to yield, for every $\lambda>\lambda_{*}$, a sign-changing critical point of $J_{\lambda}$ without \textup{(ND)}$_{\lambda,\delta}$ and without truncation; the invariant-set separation and compactness checks in this nonlocal setting are not carried out here. In any case this would give only fixed-frequency existence, rather than the truncated minimizer in Theorem \ref{thm:exist}, so \textup{(ND)} remains a genuine hypothesis outside the verified ranges.
	\end{remark}

	\begin{theorem}[Mass interval]\label{thm:interval}
		Assume \textup{(H1)--(H4)}. Fix $v\in H^{1}_{0}(\Omega)$ with $v^{\pm}\not\equiv0$ and $\delta\in(0,\min\{\underline{\delta}(v),\underline{\delta}^{-}(v)\}]$, with $\underline{\delta}(v)$ as in Proposition \ref{prop:quant} and $\underline{\delta}^{-}(v)$ as in Corollary \ref{cor:negs}. For every $\lambda>\lambda_{*}$, assume \textup{(ND)}$_{\lambda,\delta}$ and the inactivity condition
		\begin{equation}\label{eq:TI}
			\textup{(TI)}_{\lambda,\delta}:\qquad \text{there is }\eta>0\text{ with }\nrm{u^{\pm}}_{2}\ \ge\ \delta+\eta\quad\text{for every }u\in X_{\lambda,\delta}.
		\end{equation}
		Then
		\begin{enumerate}
			\item $\Jdelta$ is locally Lipschitz on $(\lambda_{*},\infty)$ and its one-sided derivatives are given by
			\begin{equation}\label{eq:danskin}
				\bigl(\Jdelta\bigr)'_{+}(\lambda)=\frac12\min_{u\in K_{\lambda,\delta}}\nrm{u}_{2}^{2},
				\quad
				\bigl(\Jdelta\bigr)'_{-}(\lambda)=\frac12\max_{u\in K_{\lambda,\delta}}\nrm{u}_{2}^{2},
			\end{equation}
			where $K_{\lambda,\delta}:=\{u\in\Nnod_{\lambda,\delta}:\ J_{\lambda}(u)=\Jdelta(\lambda)\}$ is the truncated ground-state set;
			\item if $\Jdelta$ is differentiable at $\lambda$, then $\bigl(\Jdelta\bigr)'(\lambda)=\frac12\nrm{u}_{2}^{2}$ for every $u\in K_{\lambda,\delta}$;
			\item $\mathfrak{M}_{\delta}\supset 2\bigl(\Jdelta\bigr)'(D)$, where $D$ is the differentiability set of $\Jdelta$; if $(\Jdelta)'$ is continuous on $(\lambda_{*},\infty)$ and not constant, then $\mathfrak{M}_{\delta}$ contains a non-degenerate interval.
		\end{enumerate}
	\end{theorem}

		\begin{corollary}\label{cor:bfull}
		Assume \textup{(H1)--(H3)} with $M\equiv a$, and let $\lambda>\lambda_{*}$. Fix $v$ with $v^{\pm}\not\equiv0$. Then:
		\begin{enumerate}
			\item for every sufficiently small $\delta>0$, the equation \eqref{eq:eq} has a sign-changing solution $u\in C^{1,\beta_0}(\overline\Omega)\cap C^{2,\beta_0}_{\mathrm{loc}}(\Omega)$ for some $\beta_0\in(0,\min\{\alpha,1\})$, with $J_{\lambda}(u)=\Jdelta(\lambda)$;
			\item for every compact interval $K\subset(\lambda_{*},\infty)$ there is $\delta_{K}>0$ such that, for every $\delta\in(0,\delta_{K})$ and every $\lambda\in K$, $K_{\lambda,\delta}=K_{\lambda}:=\{u\in\Nnod_{\lambda}:\ J_{\lambda}(u)=\inf_{\Nnod_{\lambda}}J_{\lambda}\}\neq\varnothing$, and every $u\in K_{\lambda}$ is a sign-changing solution of \eqref{eq:eq}; if the mass is single-valued on every $K_{\lambda}$ with $\lambda\in K$, then the masses of these solutions form an interval (possibly degenerate), and every value of this interval is carried by a sign-changing normalized solution;
			\item if $\Omega$ is star-shaped, then for every $\delta>0$ there is $\lambda_{1}(\delta)>0$ such that for every $\lambda\ge\lambda_{1}(\delta)$, the set $X_{\lambda,\delta}$ contains no weak solution of \eqref{eq:eq}.
		\end{enumerate}
	\end{corollary}

		For $b>0$, Corollary \ref{cor:notrunc} identifies the automatic regimes in which the truncation, \textup{(ND)} and the inactivity condition can be dispensed with altogether.

		\textbf{The odd class.} Let $\mathcal R$ be a coordinate reflection leaving $\Omega$ invariant and put
	\[
	\mathcal O_{\lambda}:=\Nnod_{\lambda}\cap\{u\circ\mathcal R=-u\},\qquad
	J^{\mathrm{odd}}(\lambda):=\inf_{\mathcal O_{\lambda}}J_{\lambda},\qquad
	K^{\mathrm{odd}}_{\lambda}:=\bigl\{u\in\mathcal O_{\lambda}:\ J_{\lambda}(u)=J^{\mathrm{odd}}(\lambda)\bigr\}.
	\]

	\begin{theorem}\label{thm:oddinterval}
		Assume \textup{(H1)--(H4)}, $b>0$, $2<q<2(\kappa+1)$, and let $\Omega$ be invariant under the coordinate reflection $\mathcal R$. Then:
		\begin{enumerate}
			\item $J^{\mathrm{odd}}$ is locally Lipschitz and strictly increasing on $(\lambda_{*},\infty)$, hence differentiable almost everywhere; for every $\lambda>\lambda_{*}$ its one-sided derivatives are
			\begin{equation}\label{eq:odddanskin}
				\begin{aligned}
				\bigl(J^{\mathrm{odd}}\bigr)'_{+}(\lambda)&=\frac12\min_{u\in K^{\mathrm{odd}}_{\lambda}}\nrm{u}_{2}^{2},\\
				\bigl(J^{\mathrm{odd}}\bigr)'_{-}(\lambda)&=\frac12\max_{u\in K^{\mathrm{odd}}_{\lambda}}\nrm{u}_{2}^{2},
				\end{aligned}
			\end{equation}
			and at every differentiability point $\lambda$ one has $\bigl(J^{\mathrm{odd}}\bigr)'(\lambda)=\frac12\nrm{u}_{2}^{2}$ for every $u\in K^{\mathrm{odd}}_{\lambda}$;
			\item for every $\ell>0$ and every $c$ satisfying
			\begin{equation}\label{eq:oddmass0}
				c>\mu_{0}(\ell):=\frac1{\lambda_{1}(\Omega)}\Bigl[\frac{2p(\kappa+1)\,J^{\mathrm{odd}}(\ell)}{(p-\kappa-1)\,b}\Bigr]^{\frac1{\kappa+1}},
			\end{equation}
			the function $f_{c}(\lambda):=J^{\mathrm{odd}}(\lambda)-\frac c2\lambda$ attains its minimum on $(\lambda_{*},\infty)$ at a point $\tilde\lambda\ge\ell$. At any such minimizer, $J^{\mathrm{odd}}$ is differentiable with $\bigl(J^{\mathrm{odd}}\bigr)'(\tilde\lambda)=c/2$, and every $u\in K^{\mathrm{odd}}_{\tilde\lambda}$ is an odd, hence sign-changing, solution of \eqref{eq:eq} with multiplier $\tilde\lambda$ and $\nrm{u}_{2}^{2}=c$; in particular the masses of the odd ground states cover $(\mu_{0}(\ell),\infty)$.
		\end{enumerate}
	\end{theorem}

	The following sharp dichotomy shows that $q=2(\kappa+1)$ separates a uniform positive mass bound from concentration-driven collapse.

	Put
	\begin{equation}\label{eq:oddED}
		E:=\frac{2(\kappa+1)-q}{(2\kappa+2)(p-1)-q\kappa}\ ;
	\end{equation}
	by \textup{(H4)} the denominator is positive, and $E>0$ exactly when $q<2(\kappa+1)$.

	\begin{theorem}[A sharp mass-positivity dichotomy]\label{thm:dichotomy}
		Assume \textup{(H1)--(H4)} and recall $q=Np-N-\alpha>2$.
		\begin{enumerate}
			\item \emph{(Positivity)} If $b>0$ and $q\le2(\kappa+1)$, then for every $\lambda>\lambda_{*}$, \emph{every} $u\in\Nnod_{\lambda}$ satisfies
			\begin{equation}\label{eq:masspos}
				\nrm{u}_{2}^{2}\ \ge\ \rho_{*}(\lambda):=a_{\lambda}^{\frac{2\kappa+2-q}{\kappa(2p-q)}}\,b^{\frac{q-2}{\kappa(2p-q)}}\,(pC_{\star})^{-\frac{2}{2p-q}}\ >\ 0,
			\end{equation}
			where $C_{\star}=C_{\star}(N,\alpha,p)$ is the constant of the interpolation estimate \eqref{eq:gn}. If moreover $q<2(\kappa+1)$, there are $\lambda_{\mathrm{m}}>0$ and $c_{\mathrm{m}}>0$, depending only on the data, such that every $\lambda\ge\lambda_{\mathrm{m}}$ and every $u\in\Nnod_{\lambda}$ satisfy
			\begin{equation}\label{eq:massgrowth}
				\nrm{u}_{2}^{2}\ \ge\ c_{\mathrm{m}}\,\lambda^{E}.
			\end{equation}
			\item \emph{(Collapse)} If $b=0$, or $b>0$ and $q>2(\kappa+1)$, then for every $\lambda\in\R$
			\begin{equation}\label{eq:collapse}
				\inf\bigl\{\nrm{u}_{2}^{2}:\ u\in\Nnod_{\lambda}\bigr\}=0,
			\end{equation}
			approached along an explicit sign-changing family of two congruent concentrating bumps, with mass $O\bigl(\varepsilon^{(q-2)/(p-1)}\bigr)$ for $b=0$ and $O\bigl(\varepsilon^{(q-2\kappa-2)/(p-\kappa-1)}\bigr)$ for $b>0$.
		\end{enumerate}
	\end{theorem}

\begin{proposition}[General truncated class: interval without single-valuedness]\label{prop:gtrunc}
Assume \textup{(H1)--(H4)}, $b>0$ and $2<q<2(\kappa+1)$. Fix $v\in H^{1}_{0}(\Omega)$ with $v^{\pm}\not\equiv0$ and $\delta\in(0,\min\{\underline{\delta}(v),\underline{\delta}^{-}(v)\}]$, with $\underline{\delta}(v)$ as in Proposition \ref{prop:quant} and $\underline{\delta}^{-}(v)$ as in Corollary \ref{cor:negs}. Assume there is $\lambda_{\mathrm{nd}}>\lambda_{*}$ such that \textup{(ND)}$_{\lambda,\delta}$ holds for every $\lambda\ge\lambda_{\mathrm{nd}}$. There is $\delta_{*}>0$, depending only on the data and on the fixed profile entering Theorem \ref{thm:oddscale}, such that, for the fixed $\delta$, if $\delta<\delta_{*}$ then there is $\lambda_{0}(\delta)>0$ for which \textup{(TI)}$_{\lambda,\delta}$ holds for every $\lambda\ge\lambda_{0}(\delta)$. Put $L:=\max\{\lambda_{0}(\delta),\lambda_{\mathrm{nd}}\}$. For every $\ell>L$ put
\[
\Upsilon_{\delta}(\ell):=\max\left\{\frac1{\lambda_{1}(\Omega)}\Bigl[\frac{2p(\kappa+1)}{(p-\kappa-1)b}\,\Jdelta(\ell)\Bigr]^{\frac1{\kappa+1}},\ \frac{2\Jdelta(\ell)}{\ell-L}\right\}.
\]
Then for every $c>\Upsilon_{\delta}(\ell)$ there exists $\tilde\lambda\ge\ell$ such that every $u\in K_{\tilde\lambda,\delta}$ is a sign-changing weak solution of \eqref{eq:eq} with $\nrm{u}_{2}^{2}=c$; in particular $\mathfrak{M}_{\delta}\supset(\Upsilon_{\delta}(\ell),\infty)$.
\end{proposition}

The half-line condition in Proposition \ref{prop:gtrunc} is a genuine hypothesis in the general class: the automatic criteria of \S\ref{sec:kirchhoff} cover all $\lambda>\lambda_{*}$ when $p>2\kappa+2$ or in the odd class, whereas in the band $\kappa+1<p\le2\kappa+2$ they give only the bounded positive frequency range of Corollary \ref{cor:notrunc}.

	\textbf{Organization.} \S\ref{sec:set} sets up the variational framework; \S\ref{sec:nehariset} develops the fixed-frequency theory for a general modulus; \S\ref{sec:auto} treats the autonomous case $M\equiv a$, the mass machinery and the exactness of the truncation (Proposition \ref{prop:exact}); \S\ref{sec:kirchhoff} treats $b>0$: the odd class with its scaling (Theorem \ref{thm:oddscale}) and the proof of its unconditional mass interval (Theorem \ref{thm:oddinterval}), and the proof of the mass-positivity dichotomy.

	\section{The variational framework}\label{sec:set}

	\subsection{Functionals, nodal Nehari set and truncation}

	Throughout $\Omega\subset\R^{N}$ is a bounded smooth connected domain and $\lambda\in\R$ is the Lagrange multiplier of the mass constraint $\nrm{u}_{2}^{2}=c$ in \eqref{eq:eq}. For $v,w\in H^{1}_{0}(\Omega)$ put $\Psi(v,w):=\frac1p\int(\Ialpha|v|^{p})|w|^{p}$ and $\Psi(v):=\Psi(v,v)$; $\Psi$ is symmetric and homogeneous of degree $2p$ but \emph{not} bilinear. For fixed $\lambda$ let
	\begin{equation}
		J_{\lambda}(u)=\tfrac12\hM\bigl(\tau(u)\bigr)+\frac{\lambda}{2}\nrm{u}_{2}^{2}-\tfrac12\Psi(u),
	\end{equation}
	with $\hM(t):=\int_{0}^{t}M$. Under \textup{(H1)--(H3)}, $J_{\lambda}\in C^{2}(H^{1}_{0}(\Omega))$: with $\sigma_{0}=2Np/(N+\alpha)<2^{*}$, the embedding $H^{1}_{0}(\Omega)\hookrightarrow L^{\sigma_{0}}$ and the $C^{1}$ map $v\mapsto|v|^{p}$ from $L^{\sigma_{0}}$ to $L^{2N/(N+\alpha)}$, together with the boundedness of the HLS form on $L^{2N/(N+\alpha)}\times L^{2N/(N+\alpha)}$ and the H\"older pairing of $(I_{\alpha}*|v|^{p})\in L^{2N/(N-\alpha)}$ with $|v|^{p-2}hk\in L^{2N/(N+\alpha)}$, give the two derivatives. Its Euler--Lagrange equation is \eqref{eq:eq}, and the \emph{nodal} Nehari set is
	\begin{equation}
		\Nnod_{\lambda}:=\{u:\ u^{\pm}\not\equiv0,\ J_{\lambda}'(u)[u^{\pm}]=0\ \text{both}\},
	\end{equation}
	equivalently $G_{+}(u)=G_{-}(u)=0$, where $G_{+}(v):=J_{\lambda}'(v)[v^{+}]$ and $G_{-}(v):=-J_{\lambda}'(v)[v^{-}]$. The condition $J_{\lambda}'(u)[u^{\pm}]=0$ is equivalent to
	\begin{equation}
		M(\tau)\tau(u^{\pm})+\lambda\nrm{u^{\pm}}_{2}^{2}=p\bigl(\Psi(u^{\pm})+\Psi_{\mathrm{c}}\bigr),
	\end{equation}
	where $\Psi_{\mathrm{c}}:=\Psi(u^{+},u^{-})=\frac1p\int(\Ialpha\abs{u^{+}}^{p})\abs{u^{-}}^{p}\ge0$ is the \textbf{cross term};
	the modulus is evaluated at the \textbf{total} energy $\tau=\tau(u^{+})+\tau(u^{-})$ (Kirchhoff coupling).
	Adding and subtracting the two identities gives the equivalent \textbf{decoupled} form (the cross terms cancel):
	\begin{equation}\label{eq:cond2}
		\begin{cases}
			M(\tau)\tau+\lambda\nrm{u}_{2}^{2}=p\Psi(u),\\[2pt]
			M(\tau)\bigl(\tau(u^{+})-\tau(u^{-})\bigr)+\lambda\bigl(\nrm{u^{+}}_{2}^{2}-\nrm{u^{-}}_{2}^{2}\bigr)=p\bigl(\Psi(u^{+})-\Psi(u^{-})\bigr).
		\end{cases}
	\end{equation}
	Every sign-changing solution $u$ of \eqref{eq:eq} automatically belongs to $\Nnod_{\lambda}$.

	\begin{lemma}[Properties of the Choquard term]\label{lem:psi}
		Assume \textup{(H1)--(H3)} and put $\vartheta:=\frac{2p-q}{2}$, $\sigma_{0}:=\frac{2Np}{N+\alpha}$, $\theta:=\frac{q}{2p}$. Then:
		\begin{enumerate}
			\item[(i)] the Choquard form $\langle f,g\rangle\mapsto\int(\Ialpha*f)g$ is positive definite, so $\Psi_{\mathrm{c}}^{2}\le\Psi(u^{+})\Psi(u^{-})$ for every $u\in H^{1}_{0}(\Omega)$;
			\item[(ii)] for every $w\in H^{1}_{0}(\Omega)$, with $C_{\star}=C_{\star}(N,\alpha,p)$,
			\begin{equation}\label{eq:gn}
				\Psi(w)\ \le\ C_{\star}\nrm{w}_{2}^{2\vartheta}\tau(w)^{p-\vartheta},
				\quad\text{and hence, by Poincar\'e,}\quad
				\Psi(w)\ \le\ C_{\star}\lambda_{1}(\Omega)^{-\vartheta}\tau(w)^{p};
			\end{equation}
			\item[(iii)] $\Psi_{\mathrm{c}}\le C_{\star}\nrm{u^{+}}_{2}^{\vartheta}\nrm{u^{-}}_{2}^{\vartheta}\bigl(\tau(u^{+})\tau(u^{-})\bigr)^{q/4}$, and if $\tau(u)\le\mathcal{T}$, then
			\[
			\Psi_{\mathrm{c}}\ \le\ C_{\star}\Bigl(\frac{\mathcal{T}}{\lambda_{1}(\Omega)}\Bigr)^{\vartheta/2}\mathcal{T}^{q/4}\nrm{u^{-}}_{2}^{\vartheta}\tau(u^{-})^{q/4},
			\qquad
			\Psi_{\mathrm{c}}\ \le\ C_{\star}\lambda_{1}(\Omega)^{-\vartheta}\mathcal{T}^{p/2}\tau(u^{-})^{p/2};
			\]
			\item[(iv)] if $u\in\Nnod_{\lambda}$ and $\lambda>\lambda_{*}$, then $a_{\lambda}\tau(u^{\pm})\le p\bigl(\Psi(u^{\pm})+\Psi_{\mathrm{c}}\bigr)$ and $a_{\lambda}\tau(u)+b\tau(u)^{\kappa+1}\le p\Psi(u)$.
		\end{enumerate}
	\end{lemma}

	\begin{proof}
		(i) In Fourier variables $\int(\Ialpha*f)f=c_{N}\int_{\R^{N}}\abs{\xi}^{-\alpha}\abs{\hat f(\xi)}^{2}\,d\xi\ge0$ (the symbol of $\Ialpha$ is $c_{N}\abs{\xi}^{-\alpha}$), so the Cauchy--Schwarz inequality for this positive-definite form, applied to $\abs{u^{+}}^{p}$ and $\abs{u^{-}}^{p}$, gives $\Psi_{\mathrm{c}}^{2}\le\Psi(u^{+})\Psi(u^{-})$.

		(ii) Let $s=t=\frac{2N}{N+\alpha}$, so that $\frac1s+\frac1t=1+\frac{\alpha}{N}$. The symmetric HLS inequality gives
		\[
		\Psi(w)=\frac1p\int(\Ialpha*|w|^{p})|w|^{p}\ \le\ C\,\nrm{|w|^{p}}_{s}^{2}=C\,\nrm{w}_{\sigma_{0}}^{2p}.
		\]
		By \textup{(H3)}, $\sigma_{0}<2^{*}$ and $0<\vartheta<p$; the Gagliardo--Nirenberg interpolation $\nrm{w}_{\sigma_{0}}\le C\tau(w)^{\theta/2}\nrm{w}_{2}^{1-\theta}$, with $\frac1{\sigma_{0}}=\theta(\frac12-\frac1N)+\frac{1-\theta}{2}$ satisfied by $\theta=\frac{q}{2p}$, together with $p\theta=p-\vartheta$ and $2p(1-\theta)=2\vartheta$, gives the first bound; the second follows from $\nrm{w}_{2}^{2}\le\tau(w)/\lambda_{1}(\Omega)$.

		(iii) Combine (i) and (ii) with $\Psi_{\mathrm{c}}\le(\Psi(u^{+})\Psi(u^{-}))^{1/2}$ and $(p-\vartheta)/2=q/4$; under $\tau(u)\le\mathcal{T}$ use $\tau(u^{\pm})\le\mathcal{T}$ and Poincar\'e's inequality $\nrm{u^{+}}_{2}\le(\mathcal{T}/\lambda_{1}(\Omega))^{1/2}$ for the first bound and $\nrm{u^{-}}_{2}\le(\tau(u^{-})/\lambda_{1}(\Omega))^{1/2}$ for the second.

		(iv) By Poincar\'e, $\lambda\nrm{u^{\pm}}_{2}^{2}\ge\min\{\lambda,0\}\tau(u^{\pm})/\lambda_{1}(\Omega)$, and $M(\tau)\ge a$; hence the Nehari identity for $u^{\pm}$ gives $a_{\lambda}\tau(u^{\pm})\le M(\tau)\tau(u^{\pm})+\lambda\nrm{u^{\pm}}_{2}^{2}=p\bigl(\Psi(u^{\pm})+\Psi_{\mathrm{c}}\bigr)$. Adding the two identities gives $M(\tau)\tau+\lambda\nrm{u}_{2}^{2}=p\Psi(u)$, and the same inequality for $\tau$ yields the second bound.
	\end{proof}

	We adopt the convention that $\delta=0$ means that no truncation is imposed; we write $\Nnod_{\lambda}$ and $j(\lambda)$ for the corresponding set and level, so that $j(\lambda)=\inf_{\Nnod_{\lambda}}J_{\lambda}$.

	On $\Nnod_{\lambda}$, using the first identity of \eqref{eq:cond2}, the energy splits into the $\tau$, Kirchhoff and mass terms
	\begin{equation}\label{eq:coeff}
		J_{\lambda}(u)=\frac a2\Bigl(1-\frac1p\Bigr)\tau(u)
		+\frac b2\Bigl(\frac1{\kappa+1}-\frac1p\Bigr)\tau(u)^{\kappa+1}
		+\frac\lambda2\Bigl(1-\frac1p\Bigr)\nrm{u}_{2}^{2}.
	\end{equation}
	Under \textup{(H4)} $p>\kappa+1$, the $b$-coefficient $\frac1{\kappa+1}-\frac1p$ is positive, so the $b$-part is non-negative, and dropping it gives
	\begin{equation}\label{eq:lower}
		J_{\lambda}(u)\ \ge\ a\tau\Bigl(\frac12-\frac1{2p}\Bigr)+\frac{\lambda}{2}\nrm{u}_{2}^{2}\Bigl(1-\frac1p\Bigr)\ \ge\ 0\qquad(\lambda\ge0).
	\end{equation}
	By Poincar\'e's inequality $\tau\ge\lambda_{1}\nrm{u}_{2}^{2}$, the mass term is absorbed into $\tau$: for $\lambda>\lambda_{*}$,
	\begin{equation}\label{eq:coer2}
		J_{\lambda}(u)\ \ge\ \gamma_{0}(\lambda)\tau(u),
	\end{equation}
	so $J_{\lambda}$ is \textbf{coercive} on $\Nnod_{\lambda}$; for $\lambda<\lambda_{*}$ the coefficient in this estimate is negative and coercivity fails.

	\subsection{Regularity of solutions}
	\begin{proposition}\label{prop:reg}
		Let $u\in H^{1}_{0}(\Omega)$ be a weak solution of \eqref{eq:eq} and assume \textup{(H1)--(H3)}. Then $u\in W^{2,\sigma}(\Omega)$ for every finite $\sigma<\infty$, and $u\in C^{1,\beta_0}(\overline\Omega)\cap C^{2,\beta_0}_{\mathrm{loc}}(\Omega)$ for some $\beta_0\in(0,\min\{\alpha,1\})$.
	\end{proposition}

	\begin{proof}
		Put $M_{0}:=M(\tau)\ge a>0$ and $g:=M_{0}^{-1}(\Ialpha*|u|^{p})|u|^{p-2}u$, so that $-\Delta u=g-(\lambda/M_{0})u$. The standard $L^{r}$ bootstrap applies: by the HLS inequality and the $W^{2,r}$ estimate, the Sobolev embedding raises the integrability of $u$ at each step; under \textup{(H3)} the exponent reaches $r>N/2$ in finitely many steps, hence $u\in L^{\infty}(\Omega)$. Since $g\in L^{\sigma}$ for every $\sigma<\infty$, the $W^{2,\sigma}$ estimate with $\sigma>N$ and the Sobolev--Morrey embedding give $u\in C^{1,\beta}(\overline\Omega)$ for every $\beta<1$. Choose $\beta_0\in(0,\min\{\alpha,1\})$; the standard H\"older estimate for the Riesz potential gives $\Ialpha*|u|^{p}\in C^{0,\beta_0}(\overline\Omega)$, while $|u|^{p-2}u\in C^{1}(\overline\Omega)$ because $p>2$, so $g\in C^{0,\beta_0}(\overline\Omega)$. The Schauder regularity theory then gives $u\in C^{2,\beta_0}_{\mathrm{loc}}(\Omega)$.
	\end{proof}

	\subsection{The Choquard term: bounds and compactness}

	\begin{lemma}[Uniform bounds for the Choquard term]\label{lem:unif}
		Let $R_{\Omega}>0$ satisfy $2R_{\Omega}\ge\operatorname{diam}\Omega$. Then $I_{\alpha}(x-y)\ge(2R_{\Omega})^{\alpha-N}$ for distinct $x,y\in\Omega$, and for every $v\in H^{1}_{0}(\Omega)$,
		\begin{equation}
			\Psi(v)\ \ge\ \frac1p(2R_{\Omega})^{\alpha-N}\nrm{v}_{p}^{2p}
			\ \ge\ \frac1p(2R_{\Omega})^{\alpha-N}\abs{\Omega}^{2-p}\nrm{v}_{2}^{2p}.
		\end{equation}
	\end{lemma}

	\begin{proof}
		On $\Omega$ one has $\abs{x-y}\le\operatorname{diam}\Omega\le2R_{\Omega}$ and $\alpha<N$, so $I_{\alpha}(x-y)=\abs{x-y}^{\alpha-N}\ge(2R_{\Omega})^{\alpha-N}$. Substituting this bound into the convolution integral defining $\Psi(v)$ gives
	\[
		\Psi(v)\ge\frac1p(2R_{\Omega})^{\alpha-N}\int_\Omega\int_\Omega\abs{v(x)}^{p}\abs{v(y)}^{p}\,dx\,dy=\frac1p(2R_{\Omega})^{\alpha-N}\nrm{v}_{p}^{2p},
	\]
	the first inequality. For the second, H\"older's inequality gives $\nrm{v}_{p}\ge\nrm{v}_{2}\abs{\Omega}^{1/p-1/2}$, and $2p\bigl(\frac1p-\frac12\bigr)=2-p$.
	\end{proof}

	\begin{lemma}[Compactness of the Choquard derivative]\label{lem:psicomp}
		Assume \textup{(H1)}, \textup{(H3)}. If $u_{n}\rightharpoonup u$ in $H^{1}_{0}(\Omega)$, then $\Psi'(u_{n})\to\Psi'(u)$ in $H^{-1}$, where $\Psi'(v)=2(\Ialpha*\abs{v}^{p})\abs{v}^{p-2}v$.
	\end{lemma}

	\begin{proof}
		Choose $\sigma$ such that
		\[
		p<\sigma<2^{*},\quad \frac{p}{\sigma}>\frac{\alpha}{N},\quad
		\frac{2p-1}{\sigma}\le\frac{N+2+2\alpha}{2N},
		\]
		which is possible by \textup{(H3)}. Set $1/s:=p/\sigma-\alpha/N$, so $s>1$. By HLS and H\"older, for every $v$,
		\[
		\nrm{(\Ialpha*\abs{v}^{p})\abs{v}^{p-2}v}_{(2^{*})'}\le C\,\nrm{v}_{\sigma}^{2p-1}.
		\]

		By Rellich's theorem and the uniqueness of the weak limit, the whole sequence satisfies $u_n\to u$ in $L^\sigma$: every subsequence has a further subsequence converging strongly in $L^\sigma$, necessarily to $u$. The standard elementary estimates for $\abs{\cdot}^p$ and $\abs{\cdot}^{p-2}\cdot$ give
		\[
		\bigl\|\abs{u_n}^{p}-\abs{u}^{p}\bigr\|_{\sigma/p}\to0,\quad
		\bigl\|\abs{u_n}^{p-2}u_n-\abs{u}^{p-2}u\bigr\|_{\sigma/(p-1)}\to0.
		\]
		Adding and subtracting the limit integrand gives $\Psi'(u_n)-\Psi'(u)=2\bigl[\Ialpha*(\abs{u_n}^{p}-\abs{u}^{p})\bigr]\abs{u}^{p-2}u+2(\Ialpha*\abs{u_n}^{p})\bigl(\abs{u_n}^{p-2}u_n-\abs{u}^{p-2}u\bigr)$; with $\abs{u}^{p-2}u$ bounded and the convolution factor bounded in $L^s$, HLS and H\"older bound the two terms by $C\|\abs{u_n}^{p}-\abs{u}^{p}\|_{\sigma/p}$ and $C\|\Ialpha*\abs{u_n}^{p}\|_s\,\|\abs{u_n}^{p-2}u_n-\abs{u}^{p-2}u\|_{\sigma/(p-1)}$, both tending to $0$ in $L^{(2^{*})'}\subset H^{-1}(\Omega)$.
	\end{proof}

	\section{The nodal Nehari set: structure, non-emptiness and attainment}\label{sec:nehariset}

	This section treats the fixed-$\lambda$ problem: the \emph{affine structure} of the action on the nodal Nehari set (Lemma \ref{lem:affine}) is the basis of the envelope argument of \S\ref{sec:auto}, and it also yields the criteria for the non-singularity and negative definiteness of the constraint matrix that the truncation argument needs; we then prove quantitative non-emptiness (Proposition \ref{prop:quant}) and attainment for the closed truncated set \eqref{eq:trunc} (Lemma \ref{lem:T1}).

	For $u\in H^{1}_{0}(\Omega)$ put
	\begin{equation}
		A(u):=\tfrac12\hM(\tau)-\frac{M(\tau)\tau}{2p}
	\end{equation}
	\subsection{Structure and the natural constraint}
	\begin{lemma}[Affine structure]\label{lem:affine}
		Let $u\in H^{1}_{0}(\Omega)$ with $\nrm{u}_{2}>0$ and $u^{\pm}\not\equiv0$, and set
		\begin{equation}\label{eq:lamu}
			\lambda(u):=\frac{p\Psi(u)-M(\tau)\tau}{\nrm{u}_{2}^{2}} .
		\end{equation}
		Then
		\begin{enumerate}
			\item $u\in\Nnod_{\lambda}$ if and only if
			\begin{equation}\label{eq:iff}
				\lambda=\lambda(u)
				\quad\text{and}\quad
				M(\tau)\bigl(\tau(u^{+})-\tau(u^{-})\bigr)+\lambda\bigl(\nrm{u^{+}}_{2}^{2}-\nrm{u^{-}}_{2}^{2}\bigr)=p\bigl(\Psi(u^{+})-\Psi(u^{-})\bigr);
			\end{equation}
			in particular, after inserting $\lambda=\lambda(u)$, the second relation of \eqref{eq:iff} becomes a constraint on $u$ alone.
			\item For every $\lambda\in\R$ and every $u\in\Nnod_{\lambda}$,
			\begin{equation}
				J_{\lambda}(u)=A(u)+\frac{\lambda}{2}\Bigl(1-\frac1p\Bigr)\nrm{u}_{2}^{2},
			\end{equation}
			where $A(u)$ involves no $\lambda$; that is, on the nodal Nehari set the energy is affine in $\lambda$ with $\lambda$-independent coefficients, its slope being $\frac12(1-\frac1p)\nrm{u}_{2}^{2}$.
		\end{enumerate}
	\end{lemma}

	\begin{proof}
		(1) is \eqref{eq:cond2}: the first identity gives $\lambda=\lambda(u)$ (since $\nrm{u}_{2}>0$) and the second is the displayed relation; conversely \eqref{eq:cond2} can be recovered from it.
		(2) By $J_\lambda(u)=\frac12\hM(\tau)+\frac\lambda2\nrm{u}_{2}^{2}-\frac12\Psi(u)$ and $p\Psi=M\tau+\lambda\nrm{u}_{2}^{2}$ from \eqref{eq:cond2},
		\[
		J_\lambda(u)=\tfrac12\hM(\tau)+\frac\lambda2\nrm{u}_{2}^{2}-\frac{M(\tau)\tau+\lambda\nrm{u}_{2}^{2}}{2p}
		=A(u)+\frac\lambda2\Bigl(1-\frac1p\Bigr)\nrm{u}_{2}^{2}. \qedhere
		\]
	\end{proof}

	\noindent

	Parametrizing $\Nnod_{\lambda}$ by ``$u$ together with $\lambda(u)$'', the objective is \emph{affine} in the parameter, while the constraint \eqref{eq:iff} is $\lambda$-independent.

	The nodal Nehari set is in general \emph{not} a $C^{1}$ submanifold of $H^{1}_{0}(\Omega)$: the truncations $v\mapsto v^{\pm}$ are continuous but not Lipschitz there, so the implicit function theorem is unavailable \cite{BW03}. The natural-constraint property is therefore established by a quantitative deformation and a Brouwer-degree argument on the two-dimensional scaling plane, following the scheme of \cite{BPW2025} (see also \cite{Shuai2015} for the Kirchhoff setting); only the \emph{continuity} of the truncations is used. We first record the standard topological tools and an algebraic lemma.

		\begin{lemma}[Quantitative deformation]\label{lem:defo}
		Let $X$ be a Banach space, $J\in C^{1}(X,\R)$, $S\subset X$, $c\in\R$ and $\varepsilon,\rho>0$ be such that
		\[
		\nrm{J'(v)}_{X^{*}}\ \ge\ \frac{8\varepsilon}{\rho}
		\qquad\text{for every }v\in J^{-1}\bigl([c-2\varepsilon,c+2\varepsilon]\bigr)\cap S_{2\rho},
		\]
		where $S_{2\rho}:=\{v\in X:\ \operatorname{dist}(v,S)\le2\rho\}$. Then there is a continuous map $\eta:[0,1]\times X\to X$ such that
		\begin{enumerate}
			\item[(i)] $\eta(t,v)=v$ if $t=0$ or $v\notin J^{-1}([c-2\varepsilon,c+2\varepsilon])\cap S_{2\rho}$;
			\item[(ii)] $J(\eta(1,v))\le c-\varepsilon$ for every $v\in J^{-1}([c-\varepsilon,c+\varepsilon])\cap S$;
			\item[(iii)] $t\mapsto J(\eta(t,v))$ is non-increasing for every $v\in X$;
			\item[(iv)] $\nrm{\eta(t,v)-v}_{X}\le\rho$ for every $(t,v)\in[0,1]\times X$.
		\end{enumerate}
	\end{lemma}
	\begin{proof}
		This is the standard quantitative deformation lemma \cite[Lemma~2.3]{Willem1996}.
	\end{proof}

	\begin{lemma}[Brouwer degree in the plane]\label{lem:deg}
		Let $\mathcal D\subset\R^{2}$ be bounded and open and $F\in C(\overline{\mathcal D},\R^{2})$ with $0\notin F(\partial\mathcal D)$. Then:
		\begin{enumerate}
			\item[(1)] if $F\in C^{1}(\mathcal D,\R^{2})$ has a unique zero $z_{0}\in\mathcal D$ and $\det DF(z_{0})\ne0$, then $\deg(F,\mathcal D,0)=\operatorname{sign}\det DF(z_{0})$;
			\item[(2)] if $H\in C([0,1]\times\overline{\mathcal D},\R^{2})$ satisfies $0\notin H(\sigma,\partial\mathcal D)$ for every $\sigma\in[0,1]$, then $\deg(H(\sigma,\cdot),\mathcal D,0)$ is independent of $\sigma$;
			\item[(3)] if $\deg(F,\mathcal D,0)\ne0$, then $F$ has a zero in $\mathcal D$.
		\end{enumerate}
		These are the normalization, homotopy-invariance and existence properties of the Brouwer degree \cite{Lloyd1978}.
	\end{lemma}
	\begin{proof}
		This is the standard theory of the Brouwer degree \cite{Lloyd1978}.
	\end{proof}

	\begin{lemma}[Quantitative descent on the truncated nodal set]\label{lem:descent}
		Assume \textup{(H1)--(H3)}, let $\lambda\in\R$, $\delta\ge0$, and let $u\in\Nnod_{\lambda,\delta}$ satisfy, for constants $\mathcal{T},\eta_{\star},\gamma>0$,
		\[
		\tau(u)\le \mathcal{T},\qquad \nrm{u^{\pm}}_{2}\ge\delta+\eta_{\star},\qquad \mathcal M(u)\le-\gamma I,\qquad J_{\lambda}'(u)\ne0 .
		\]
		Then for every $r>0$ there are $\varepsilon_{\star}>0$ and $v\in\Nnod_{\lambda,\delta}$ with
		\[
		J_{\lambda}(v)\ \le\ J_{\lambda}(u)-\varepsilon_{\star},\qquad \nrm{\nabla v-\nabla u}_{2}\ \le\ r ,
		\]
		where $\varepsilon_{\star}$ depends only on $r$, $\nrm{J_{\lambda}'(u)}_{H^{-1}}$, $\mathcal{T},\eta_{\star},\gamma$ and $N,\alpha,p,\kappa,a,b,\Omega,\delta,\lambda$.
	\end{lemma}

	\begin{proof}
	\emph{Step 1 (localization).} By Poincar\'e's inequality, $\tau(u)\ge2\lambda_{1}(\delta+\eta_{\star})^{2}>0$. Since $J_{\lambda}\in C^{2}$, choose $\rho_{1}>0$ such that $\tau\ge\tau(u)/4$ on $B(u,\rho_{1})$ and $J_{\lambda}'$ is $L$-Lipschitz there, and fix $\delta_{0}>0$ with
	\[
		3\delta_{0}\ \le\ \min\bigl\{\rho_{1},\,r,\,\sqrt{\lambda_{1}}\,\eta_{\star}/2,\,\nrm{J_{\lambda}'(u)}_{H^{-1}}/(2L),\,\sqrt{\tau(u)}/2\bigr\}.
	\]
	Then every $v$ with $\nrm{\nabla v-\nabla u}_{2}\le3\delta_{0}$ satisfies
	\begin{equation}\label{eq:descloc}
		\nrm{J_{\lambda}'(v)}_{H^{-1}}\ge\tfrac12\nrm{J_{\lambda}'(u)}_{H^{-1}},\qquad \tau(v)\ge\tau(u)/4,\qquad \nrm{v^{\pm}}_{2}\ge\delta+\eta_{\star}/2 .
	\end{equation}
	(The mass bound uses the $1$-Lipschitz property of truncation in $L^{2}$ and Poincar\'e's inequality: $\nrm{v^{\pm}-u^{\pm}}_{2}\le\nrm{v-u}_{2}\le\lambda_{1}^{-1/2}\nrm{\nabla v-\nabla u}_{2}$.)

	\emph{Step 2 (the scaling plane).} For $\alpha,\beta>0$ put $g(\alpha,\beta):=\alpha u^{+}-\beta u^{-}$. Along this plane $g^{+}=\alpha u^{+}$ and $g^{-}=\beta u^{-}$, so, with $\tau_{\pm}:=\tau(u^{\pm})$,
	\[
		\tau(g)=\alpha^{2}\tau_{+}+\beta^{2}\tau_{-},\qquad
		\Psi(g,g^{+})=\alpha^{2p}\Psi(u^{+})+\alpha^{p}\beta^{p}\Psi_{\mathrm{c}},\qquad
		\Psi(g,g^{-})=\beta^{2p}\Psi(u^{-})+\alpha^{p}\beta^{p}\Psi_{\mathrm{c}} .
	\]
	In particular $\Psi(g)=\alpha^{2p}\Psi(u^{+})+\beta^{2p}\Psi(u^{-})+2\alpha^{p}\beta^{p}\Psi_{\mathrm{c}}$. Since $\tau(g)$ stays away from $0$ near $(1,1)$, $J_{\lambda}\circ g$ is $C^{2}$ and $\Phi_{0}:=(G_{+}\circ g,\,G_{-}\circ g)$ is $C^{1}$ there; moreover $J_{\lambda}'(g)[g^{+}]=\alpha\,J_{\lambda}'(g)[u^{+}]$ gives $\partial_{\alpha}(J_{\lambda}\circ g)=G_{+}(g)/\alpha$ and $\partial_{\beta}(J_{\lambda}\circ g)=G_{-}(g)/\beta$, hence $\nabla(J_{\lambda}\circ g)(1,1)=\bigl(G_{+}(u),G_{-}(u)\bigr)=0$ and $D\Phi_{0}(1,1)=D^{2}(J_{\lambda}\circ g)(1,1)$.

	Recall $G_{\pm}(v)=M(\tau(v))\tau(v^{\pm})+\lambda\nrm{v^{\pm}}_{2}^{2}-p\,\Psi(v,v^{\pm})$. Differentiating $G_{\pm}\circ g$ at $(1,1)$ along the scaling directions $u^{+}$ and $-u^{-}$ gives, with $W_{\pm}:=M(\tau)\tau_{\pm}+\lambda\nrm{u^{\pm}}_{2}^{2}=p\bigl(\Psi(u^{\pm})+\Psi_{\mathrm{c}}\bigr)$,
	\begin{equation}\label{eq:matM}
		G_{+}'(u)[u^{+}]=2M'(\tau)\tau_{+}^{2}+2(1-p)W_{+}+p^{2}\Psi_{\mathrm{c}},\quad
		G_{+}'(u)[-u^{-}]=2M'(\tau)\tau_{+}\tau_{-}-p^{2}\Psi_{\mathrm{c}},
	\end{equation}
	and symmetrically for $G_{-}$. Hence
	\begin{equation}\label{eq:matM2}
		\mathcal M(u)=\begin{pmatrix}\mathsf{a}_{+}+p^{2}\Psi_{\mathrm{c}} & \eta-p^{2}\Psi_{\mathrm{c}}\\[2pt]
			\eta-p^{2}\Psi_{\mathrm{c}} & \mathsf{a}_{-}+p^{2}\Psi_{\mathrm{c}}\end{pmatrix},
		\quad
		\mathsf{a}_{\pm}:=2M'(\tau)\tau_{\pm}^{2}+2(1-p)W_{\pm},\quad \eta:=2M'(\tau)\tau_{+}\tau_{-},
	\end{equation}
	and
	\begin{equation}\label{eq:detM}
		\det\mathcal M(u)=(\mathsf{a}_{+}+p^{2}\Psi_{\mathrm{c}})(\mathsf{a}_{-}+p^{2}\Psi_{\mathrm{c}})-(\eta-p^{2}\Psi_{\mathrm{c}})^{2}.
	\end{equation}
	Thus $D^{2}(J_{\lambda}\circ g)(1,1)=\mathcal M(u)\le-\gamma I$. Taylor's formula and the continuity of $D^{2}(J_{\lambda}\circ g)$ give $\delta_{1}\in(0,\tfrac12)$ such that, on $\mathcal D:=(1-\delta_{1},1+\delta_{1})^{2}$,
	\begin{equation}\label{eq:descplane}
		(J_{\lambda}\circ g)(z)\ \le\ J_{\lambda}(u)-\tfrac{\gamma}{4}\abs{z-(1,1)}^{2}\ \text{ on }\overline{\mathcal D},
		\qquad
		(J_{\lambda}\circ g)(z)\ \le\ J_{\lambda}(u)-\tfrac{\gamma}{4}\delta_{1}^{2}\ \text{ on }\partial\mathcal D,
	\end{equation}
	$D^{2}(J_{\lambda}\circ g)\le-\tfrac{\gamma}{2}I$ on $\overline{\mathcal D}$, and $\nrm{\nabla g(z)-\nabla u}_{2}\le\delta_{0}$ for $z\in\overline{\mathcal D}$ (shrink $\delta_{1}$ if necessary). On $\overline{\mathcal D}$, $J_{\lambda}\circ g$ is strictly concave, so $(1,1)$ is its unique critical point and hence the unique zero of $\Phi_{0}$ in $\overline{\mathcal D}$; put $\varrho:=\max_{z\in\partial\mathcal D}(J_{\lambda}\circ g)(z)\le J_{\lambda}(u)-\tfrac{\gamma}{4}\delta_{1}^{2}<J_{\lambda}(u)$.

	\emph{Step 3 (degree, deformation and conclusion).} Since $\det D\Phi_{0}(1,1)=\det\mathcal M(u)\ge\gamma^{2}>0$, Lemma \ref{lem:deg}\textup{(1)} gives $\deg(\Phi_{0},\mathcal D,0)=+1$. Apply Lemma \ref{lem:defo} with $X=H^{1}_{0}(\Omega)$, $J=J_{\lambda}$, $S:=\overline{B}(u,\delta_{0})$, $\rho:=\delta_{0}$ and
	\[
		\varepsilon:=\min\bigl\{(J_{\lambda}(u)-\varrho)/4,\ \delta_{0}\nrm{J_{\lambda}'(u)}_{H^{-1}}/16\bigr\}>0 .
	\]
	Since $S_{2\rho}=\overline{B}(u,3\delta_{0})$ and $\nrm{J_{\lambda}'}_{H^{-1}}\ge\tfrac12\nrm{J_{\lambda}'(u)}_{H^{-1}}\ge8\varepsilon/\delta_{0}$ on $S_{2\rho}$ by \eqref{eq:descloc}, the lemma yields a deformation $\eta$. Define $\Theta:[0,1]\times\overline{\mathcal D}\to\R^{2}$ by
	\[
		\Theta(\sigma,z):=\bigl(G_{+}(\eta(\sigma,g(z))),\,G_{-}(\eta(\sigma,g(z)))\bigr).
	\]
	This is continuous, and for $z\in\partial\mathcal D$ one has $J_{\lambda}(g(z))\le\varrho\le J_{\lambda}(u)-4\varepsilon$, so Lemma \ref{lem:defo}\textup{(i)} gives $\eta(\sigma,g(z))=g(z)$; hence $\Theta(\sigma,\cdot)=\Phi_{0}$ on $\partial\mathcal D$ and $0\notin\Theta(\sigma,\partial\mathcal D)$. By homotopy invariance and existence (Lemma \ref{lem:deg}\textup{(2),(3)}), there is $z_{0}\in\mathcal D$ with $\Theta(1,z_{0})=0$. Put $v:=\eta(1,g(z_{0}))$; then $G_{+}(v)=G_{-}(v)=0$. By Lemma \ref{lem:defo}\textup{(iv)}, $\nrm{\nabla v-\nabla u}_{2}\le\delta_{0}+\delta_{0}=2\delta_{0}\le r$, and \eqref{eq:descloc} gives $\nrm{v^{\pm}}_{2}\ge\delta+\eta_{\star}/2>\delta$, so $v\in\Nnod_{\lambda,\delta}$. Moreover $J_{\lambda}(g(z_{0}))\le J_{\lambda}(u)$ by \eqref{eq:descplane}; if $J_{\lambda}(g(z_{0}))\le J_{\lambda}(u)-\varepsilon$, Lemma \ref{lem:defo}\textup{(iii)} gives $J_{\lambda}(v)\le J_{\lambda}(u)-\varepsilon$, while otherwise $g(z_{0})\in J_{\lambda}^{-1}([J_{\lambda}(u)-\varepsilon,J_{\lambda}(u)+\varepsilon])\cap S$ and Lemma \ref{lem:defo}\textup{(ii)} gives the same. Thus the required $\varepsilon_{\star}:=\varepsilon$ works. Since $\tau(u)\in\bigl[2\lambda_{1}(\delta+\eta_{\star})^{2},\,\mathcal{T}\bigr]$, all constants above are controlled only by $r$, $\nrm{J_{\lambda}'(u)}_{H^{-1}}$, $\mathcal{T},\eta_{\star},\gamma$ and $N,\alpha,p,\kappa,a,b,\Omega,\delta,\lambda$.
\end{proof}

	\begin{lemma}[The nodal Nehari set is a natural constraint]\label{lem:manifold}
		Assume \textup{(H1)--(H3)}, let $\lambda\in\R$, $\delta\ge0$, and let $u\in\Nnod_{\lambda,\delta}$ with $\nrm{u^{\pm}}_{2}>\delta$ be a local minimizer of $J_{\lambda}$ on $\Nnod_{\lambda,\delta}$ for the $H^{1}_{0}(\Omega)$ topology. If $\mathcal M(u)$ is negative definite, then $J_{\lambda}'(u)=0$.
	\end{lemma}

	\begin{proof}
		Let $r>0$ be such that $J_{\lambda}(u)\le J_{\lambda}(v)$ for every $v\in\Nnod_{\lambda,\delta}$ with $\nrm{\nabla v-\nabla u}_{2}\le r$. Suppose $J_{\lambda}'(u)\ne0$. Apply Lemma \ref{lem:descent} with $\mathcal{T}:=\tau(u)$, $\eta_{\star}:=\min\{\nrm{u^{+}}_{2},\nrm{u^{-}}_{2}\}-\delta>0$ and $\gamma>0$ the smallest eigenvalue of $-\mathcal M(u)$: it yields $v\in\Nnod_{\lambda,\delta}$ with $\nrm{\nabla v-\nabla u}_{2}\le r$ and $J_{\lambda}(v)<J_{\lambda}(u)$, a contradiction.
	\end{proof}

	\subsection{Persistence and criteria for non-singularity and negative definiteness}

	We next examine how the truncated nodal Nehari set behaves under a small shift of the frequency $\lambda\mapsto\mu$. For $\mu\in\R$, let $\mathcal M_{\mu}(u)$ denote the matrix \eqref{eq:matM2} built at the frequency $\mu$, that is, with $W_{\pm}$ therein replaced by $M(\tau(u))\tau_{\pm}(u)+\mu\nrm{u^{\pm}}_{2}^{2}$; it is the Jacobian, along the scaling plane, of the nodal constraint at $u$ when $u\in\Nnod_{\mu}$, and $\mathcal M_{\lambda}(u)=\mathcal M(u)$ at the ambient frequency.

	\begin{lemma}[Persistence of truncated nodal Nehari states under small frequency shifts]\label{lem:corr}
		Assume \textup{(H1)--(H3)}. Let $\lambda\in\R$, $\delta\ge0$, $\eta_{\star}>0$, $\sigma_{\star}>0$, $\mathcal{T}>0$, and let $S\subset\Nnod_{\lambda,\delta}$ be a set such that
		\[
		\tau(u)\le \mathcal{T},\quad \abs{\det\mathcal M_{\lambda}(u)}\ge \sigma_{\star},\quad \nrm{u^{\pm}}_{2}\ge\delta+\eta_{\star}
		\qquad\text{for every }u\in S .
		\]
		Then there are $\varepsilon>0$ and $C>0$, depending only on $N,\alpha,p,\kappa,a,b,\Omega,\delta,\eta_{\star},\sigma_{\star},\mathcal{T}$, such that for every $u\in S$ and every $\mu\in\R$ with $\abs{\mu-\lambda}\le\varepsilon$ there is $z=(z_{+},z_{-})\in\R^{2}$ such that, with $v_{z}:=u+z_{+}u^{+}-z_{-}u^{-}$,
		\[
		\abs{z}\le C\abs{\mu-\lambda},
		\quad
		\nrm{\nabla(v_{z}-u)}_{2}\le C\abs{\mu-\lambda},
		\quad
		v_{z}\in\Nnod_{\mu,\delta} .
		\]
	\end{lemma}

	\begin{proof}
		For $\mu\in\R$ let $G_{\pm,\mu}(v):=J_{\mu}'(v)[\pm v^{\pm}]$, so that $G_{\pm,\mu}(v)=G_{\pm}(v)+(\mu-\lambda)\nrm{v^{\pm}}_{2}^{2}$ and $\Nnod_{\mu,\delta}=\{v:\ G_{+,\mu}(v)=G_{-,\mu}(v)=0,\ \nrm{v^{\pm}}_{2}\ge\delta\}$.
		For $\abs{z}\le1/2$ one has $v_{z}^{+}=(1+z_{+})u^{+}$ and $v_{z}^{-}=(1+z_{-})u^{-}$. Since $z\mapsto v_{z}$ is affine and $J_{\mu}\in C^{2}$, $\Phi_{\mu}(z):=\bigl(G_{+,\mu}(v_{z}),G_{-,\mu}(v_{z})\bigr)$ is $C^{1}$ in $(z,\mu)$, and
		\[
		\Phi_{\mu}(0)=(\mu-\lambda)\bigl(\nrm{u^{+}}_{2}^{2},\,\nrm{u^{-}}_{2}^{2}\bigr),
		\quad
		D_{z}\Phi_{\mu}(0)=\mathcal M_{\lambda}(u)+2(\mu-\lambda)\begin{pmatrix}\nrm{u^{+}}_{2}^{2}&0\\[2pt]0&\nrm{u^{-}}_{2}^{2}\end{pmatrix}.
		\]
		Both identities follow from $G_{\pm,\mu}(v_{z})=G_{\pm}(v_{z})+(\mu-\lambda)(1+z_{\pm})^{2}\nrm{u^{\pm}}_{2}^{2}$: at $z=0$ use $G_{\pm}(u)=0$, and for the derivative use $D_{z}\Phi_{\lambda}(0)=\mathcal M(u)=\mathcal M_{\lambda}(u)$, the computation \eqref{eq:matM} of Lemma \ref{lem:descent}, the added term contributing $2(\mu-\lambda)\nrm{u^{\pm}}_{2}^{2}$ on the diagonal and nothing off it.
		On $S$ the entries of $\mathcal M_{\lambda}(u)$ are at most a constant $C=C(\mathcal{T},N,\alpha,p,\kappa,a,b,\Omega)$ (since $\tau_{\pm}\le\tau(u)\le \mathcal{T}$, $M'$ is bounded on $[0,\mathcal{T}]$, and the Nehari identity gives $W_{\pm}=p\bigl(\Psi(u^{\pm})+\Psi_{\mathrm{c}}\bigr)\le C\tau(u)^{p}$ by \textup{(H3)}), $\abs{\det\mathcal M_{\lambda}(u)}\ge \sigma_{\star}$ by assumption, and Poincar\'e gives $\nrm{u^{\pm}}_{2}^{2}\le\lambda_{1}(\Omega)^{-1}\mathcal{T}$; hence $\abs{\Phi_{\mu}(0)}\le2\lambda_{1}(\Omega)^{-1}\mathcal{T}\abs{\mu-\lambda}$.
		The perturbation in the second display being diagonal with entries at most $2\lambda_{1}(\Omega)^{-1}\mathcal{T}\abs{\mu-\lambda}$, expanding the $2\times2$ determinant gives $\det D_{z}\Phi_{\mu}(0)=\det\mathcal M_{\lambda}(u)+O(\abs{\mu-\lambda})$, uniformly on $S$; hence there is $\varepsilon_{1}>0$, depending only on $\mathcal{T},\sigma_{\star},\Omega$, such that for $\abs{\mu-\lambda}\le\varepsilon_{1}$ one has $\abs{\det D_{z}\Phi_{\mu}(0)}\ge \sigma_{\star}/2$ and all entries of $D_{z}\Phi_{\mu}(0)$ at most $2C$, so Cramer's rule gives $\abs{D_{z}\Phi_{\mu}(0)^{-1}\xi}\le\frac{8C}{\sigma_{\star}}\abs{\xi}$ for every $\xi\in\R^{2}$.
		Moreover $D_{z}\Phi_{\mu}(z)$ is Lipschitz in $(z,\mu)$ on $\abs{z}\le1/2$, uniformly on $S$, with a constant $L$: its entries are built from the bounded quantities $\tau_{\pm}$, $\nrm{u^{\pm}}_{2}^{2}$, $\Psi(u^{\pm})$, $\Psi_{\mathrm{c}}$ and from $M,M'$ evaluated at $\tau(v_{z})\in\bigl[\tfrac12\lambda_{1}(\Omega)(\delta+\eta_{\star})^{2},\,3\mathcal{T}\bigr]$, where $M''$ is bounded. For the terms carrying $\mu$, the Nehari identity
		\[
		\lambda\nrm{u^{\pm}}_{2}^{2}=p\bigl(\Psi(u^{\pm})+\Psi_{\mathrm{c}}\bigr)-M(\tau)\tau_{\pm}
		\]
		together with \textup{(H3)} and the boundedness of $M$ on $[0,\mathcal{T}]$ gives $\abs{\lambda}\nrm{u^{\pm}}_{2}^{2}\le C_{\mu}$, where $C_{\mu}$ depends only on $\mathcal{T}$ and the fixed data; hence, for $\abs{\mu-\lambda}\le1$,
		\[
		\abs{\mu}\nrm{u^{\pm}}_{2}^{2}\ \le\ C_{\mu}+\abs{\mu-\lambda}\nrm{u^{\pm}}_{2}^{2}\ \le\ C_{\mu}+\lambda_{1}(\Omega)^{-1}\mathcal{T}.
		\]
		Thus $L$, and consequently $\varepsilon_{1},\varepsilon,C$ below, do not depend on $\lambda$.
		The quantitative implicit function theorem, in its contraction form, now applies with these bounds, all uniform on $S$. Put $A:=D_{z}\Phi_{\mu}(0)$ and $r_{0}:=2\abs{A^{-1}\Phi_{\mu}(0)}$; by the bounds of the two preceding paragraphs, $r_{0}\le C\,\sigma_{\star}^{-1}\lambda_{1}(\Omega)^{-1}\mathcal{T}\abs{\mu-\lambda}$, so $r_{0}\le1/2$ as soon as $\abs{\mu-\lambda}$ is small. For such $\mu$, on $\overline{B(0,r_{0})}$ the map $T(z):=z-A^{-1}\Phi_{\mu}(z)$ satisfies $\abs{T(0)}=r_{0}/2$ and $\abs{DT(z)}\le\frac{8C}{\sigma_{\star}}Lr_{0}\le\frac12$; shrinking $\varepsilon_{1}$ if necessary, we therefore obtain $\varepsilon\in(0,\varepsilon_{1}]$ such that, for $\abs{\mu-\lambda}\le\varepsilon$, $T$ maps $\overline{B(0,r_{0})}$ into itself and is a contraction there. Its fixed point $z$ satisfies $\abs{z}\le r_{0}\le C\abs{\mu-\lambda}$, and $\Phi_{\mu}(z)=0$, i.e.\ $v_{z}\in\Nnod_{\mu}$.
		Finally $\nrm{v_{z}^{\pm}}_{2}=(1+z_{\pm})\nrm{u^{\pm}}_{2}\ge(1-C\varepsilon)(\delta+\eta_{\star})\ge\delta$ for $\varepsilon$ small, so $v_{z}\in\Nnod_{\mu,\delta}$, and $\nrm{\nabla(v_{z}-u)}_{2}\le\abs{z}\bigl(\tau_{+}^{1/2}+\tau_{-}^{1/2}\bigr)\le C\abs{\mu-\lambda}$, since $v_{z}-u=z_{+}u^{+}-z_{-}u^{-}$ and $\tau_{\pm}\le \mathcal{T}$.
	\end{proof}
	\begin{lemma}[Uniform negative definiteness]\label{lem:unifnd}
		Assume \textup{(H1)--(H3)}. Let $S\subset\Nnod_{\lambda}$ and $\mathcal{T},\sigma_{\star},d_{\star}>0$ be such that, for every $u\in S$,
		\[
		\tau(u)\le \mathcal{T},\qquad \det\mathcal M(u)\ge \sigma_{\star},\qquad \mathcal M_{11}(u),\ \mathcal M_{22}(u)\ \le\ -d_{\star}.
		\]
		Then $\mathcal M(u)\le-\gamma I$ on $S$ for some $\gamma=\gamma(\mathcal{T},\sigma_{\star},N,\alpha,p,\kappa,a,b,\Omega)>0$.
	\end{lemma}

	\begin{proof}
		$\mathcal M(u)$ is symmetric with negative trace and positive determinant, so both eigenvalues $\lambda_{\min}\le\lambda_{\max}$ are negative. Its entries are bounded by a constant $C=C(\mathcal{T},N,\alpha,p,\kappa,a,b,\Omega)$, the entry bound in the proof of Lemma \ref{lem:corr}, whence $\abs{\lambda_{\min}}\le2C$ and $\abs{\lambda_{\max}}=\det\mathcal M(u)/\abs{\lambda_{\min}}\ge \sigma_{\star}/(2C)=:\gamma$; both eigenvalues are therefore at most $-\gamma$.
	\end{proof}

	\emph{Checkable criteria.} For a general sign-changing $u$ the determinant \eqref{eq:detM} has no definite sign, and what can be verified is the following: a sufficient condition valid for every $M$ (Corollary \ref{cor:nondeg}), and, when $b=0$, the fact that negative definiteness is automatic (Corollary \ref{cor:balance}).
	\begin{corollary}[A checkable criterion for negative definiteness]\label{cor:nondeg}
		Assume \textup{(H1)--(H4)}, $\lambda\ge0$ and $u\in\Nnod_{\lambda}$, and set
		\[
		W_{\pm}:=M(\tau)\tau_{\pm}+\lambda\nrm{u^{\pm}}_{2}^{2},\quad \mathsf{a}_{\pm}:=2M'(\tau)\tau_{\pm}^{2}+2(1-p)W_{\pm}.
		\]
		If
		\begin{equation}\label{eq:overlap}
			\mathsf{a}_{\pm}+p^{2}\Psi_{\mathrm{c}}\ <\ -\bigl|\eta-p^{2}\Psi_{\mathrm{c}}\bigr|
		\end{equation}
		holds for both signs, then $\det\mathcal M(u)>0$ and both diagonal entries are negative, so $\mathcal M(u)$ is negative definite.
	\end{corollary}

	\begin{proof}
		By \eqref{eq:detM},
		\[
		\det\mathcal M=(\mathsf{a}_{+}+p^{2}\Psi_{\mathrm{c}})(\mathsf{a}_{-}+p^{2}\Psi_{\mathrm{c}})-(\eta-p^{2}\Psi_{\mathrm{c}})^{2}.
		\]
		Condition \eqref{eq:overlap} makes both diagonal factors negative and gives $\abs{\mathsf{a}_{\pm}+p^{2}\Psi_{\mathrm{c}}}>\abs{\eta-p^{2}\Psi_{\mathrm{c}}}$; hence the product of the two diagonal factors exceeds the square term, and $\det\mathcal M>0$.
	\end{proof}

	\begin{corollary}[\texorpdfstring{$b=0$}{b=0}: negative definiteness is automatic]\label{cor:balance}
		Assume \textup{(H1)--(H3)}, let $M\equiv a$ ($b=0$) and $\lambda\in\R$, and let $u\in\Nnod_{\lambda}$. Then
		\begin{equation}
			\det\mathcal M(u)\ \ge\ p^{2}(p-2)(3p-2)\,\Psi(u^{+})\Psi(u^{-})>0,
		\end{equation}
		and $\mathcal M_{11}(u),\mathcal M_{22}(u)\le-2p(p-1)\min\{\Psi(u^{+}),\Psi(u^{-})\}<0$, so that $\mathcal M(u)$ is negative definite. In particular, when $b=0$ the hypothesis \textup{(ND)}$_{\lambda,\delta}$ of Theorems \ref{thm:exist} and \ref{thm:interval} is satisfied \emph{automatically}: pointwise on $\Nnod_{\lambda}$, and, for $\lambda>\lambda_{*}$, uniformly on every truncated sublevel set $X_{\lambda,\delta}$ with $\delta>0$.
	\end{corollary}

	\begin{proof}
		For $b=0$ one has $\eta=0$, $W_{\pm}=p\bigl(\Psi(u^{\pm})+\Psi_{\mathrm{c}}\bigr)$ and $\mathcal M_{12}=-p^{2}\Psi_{\mathrm{c}}$; with $\widetilde X:=2(p-1)\Psi(u^{+})+(p-2)\Psi_{\mathrm{c}}$ and $\widetilde Y:=2(p-1)\Psi(u^{-})+(p-2)\Psi_{\mathrm{c}}$ this gives $\mathcal M_{11}=-p\widetilde X$, $\mathcal M_{22}=-p\widetilde Y$ and
		\begin{equation}\label{eq:balance2}
			\det\mathcal M=p^{2}\bigl(\widetilde X\widetilde Y-p^{2}\Psi_{\mathrm{c}}^{2}\bigr)\ \ge\ p^{2}\bigl[4(p-1)^{2}-p^{2}\bigr]\Psi(u^{+})\Psi(u^{-})=p^{2}(p-2)(3p-2)\,\Psi(u^{+})\Psi(u^{-})\ >\ 0,
		\end{equation}
		using $\widetilde X\ge2(p-1)\Psi(u^{+})$, $\widetilde Y\ge2(p-1)\Psi(u^{-})$, the Choquard Cauchy--Schwarz inequality $\Psi_{\mathrm{c}}^{2}\le\Psi(u^{+})\Psi(u^{-})$, and $4(p-1)^{2}-p^{2}=(p-2)(3p-2)>0$.

		By Lemma \ref{lem:unif}, $\Psi(u^{\pm})\ge\frac1p(2R_{\Omega})^{\alpha-N}\abs{\Omega}^{2-p}\nrm{u^{\pm}}_{2}^{2p}$, and $\nrm{u^{\pm}}_{2}\ge\delta$ on $\Nnod_{\lambda,\delta}$; \eqref{eq:balance2} therefore gives
		\[
		\inf_{u\in\Nnod_{\lambda,\delta}}\det\mathcal M(u)\ \ge\ (p-2)(3p-2)\,(2R_{\Omega})^{2(\alpha-N)}\abs{\Omega}^{2(2-p)}\,\delta^{4p}\ >\ 0 .
		\]
		The diagonal bound $\mathcal M_{11}=-p\widetilde X\le-2p(p-1)\Psi(u^{+})$ and its counterpart for $\mathcal M_{22}$, together with the same lower bound on $\Psi(u^{\pm})$, give uniform negative diagonal bounds on $\Nnod_{\lambda,\delta}$; for $\lambda>\lambda_{*}$, on every sublevel set $X_{\lambda,\delta}$ the coercivity bound \eqref{eq:coer2} controls $\tau$, so Lemma \ref{lem:unifnd} yields \textup{(ND)}$_{\lambda,\delta}$ there.
	\end{proof}

	\subsection{Non-emptiness}
	\begin{proposition}[Quantitative non-emptiness]\label{prop:quant}
	Assume \textup{(H1)--(H4)} and $\lambda\ge0$. Fix $v\in H^{1}_{0}(\Omega)$ with $v^{\pm}\not\equiv0$. There are explicit positive thresholds $\delta_{*}(\lambda;v)$, $\underline{\delta}(v)$ and $\Lambda(v)$ such that
	\begin{enumerate}
		\item $\Nnod_{\lambda,\delta}\ne\varnothing$ for every $\delta\in(0,\delta_{*}(\lambda;v)]$;
		\item $\underline{\delta}(v)\le\inf_{\lambda\ge0}\delta_{*}(\lambda;v)$: one $\delta\le\underline{\delta}(v)$ serves all $\lambda\ge0$;
		\item $\lambda\mapsto\delta_{*}(\lambda;v)$ is continuous on $[0,\infty)$, and $\delta_{*}(\lambda;v)=\min\{\nrm{v^{+}}_{2},\nrm{v^{-}}_{2}\}$ for every $\lambda\ge\Lambda(v)$.
	\end{enumerate}
\end{proposition}

\begin{proof}
	For the fixed $v$ put
	\[
	\tau_{\pm}:=\tau(v^{\pm}),\quad m_{\pm}:=\nrm{v^{\pm}}_{2}^{2},\quad
	\Psi_{\pm}:=\Psi(v^{\pm}),
	\]
	and let \(\Psi_{\mathrm c}:=\Psi(v^{+},v^{-})\) be the cross term of \(v\); set
	\(\tau_{\min}:=\min\{\tau_{+},\tau_{-}\}\),
	\(m_{\min}:=\min\{m_{+},m_{-}\}\),
	\(\Psi_{\max}:=\max\{\Psi_{+},\Psi_{-}\}\). Define
	\begin{equation}\label{eq:Rlambda}
		R(\lambda):=\max\Bigl\{1,\
		\Bigl[\frac{2(a\tau_\pm+\lambda m_\pm)}{p\Psi_\pm}\Bigr]^{\frac1{2p-2}},\
		\Bigl[\frac{2b\tau(v)^{\kappa}\tau_\pm}{p\Psi_\pm}\Bigr]^{\frac1{2(p-\kappa-1)}}\Bigr\},
	\end{equation}
	where each $\pm$ is taken simultaneously and the maximum is over both sign choices, and
	\begin{equation}\label{eq:deltastar}
		s_{*}(\lambda):=\min\Bigl\{1,\ \Bigl[\frac{a\tau_{+}+\lambda m_{+}}{p\bigl(\Psi_{+}+R(\lambda)^{p}\Psi_{\mathrm{c}}\bigr)}\Bigr]^{\frac1{p-2}}\Bigr\},
		\quad
		\delta_{*}(\lambda;v):=\min\bigl\{s_{*}(\lambda)\sqrt{m_{+}},\ t_{*}(\lambda)\sqrt{m_{-}}\bigr\},
	\end{equation}
	where $t_{*}$ is $s_{*}$ with $+\leftrightarrow-$. Put $b_{0}:=\min\{a\tau_{\min},m_{\min}\}$ and
	\begin{equation}\label{eq:deltaflat}
		\underline{\delta}(v):=\min\{\sqrt{m_{+}},\sqrt{m_{-}}\}\cdot
		\min\Bigl\{1,\ \Bigl[\frac{b_{0}}{p\bigl(\Psi_{\max}+2R(1)^{p}\Psi_{\mathrm{c}}\bigr)}\Bigr]^{\frac1{p-2}}\Bigr\},
	\end{equation}
	and
	\[
	\Lambda(v):=\max\Bigl\{1,\ \Bigl[\frac{p\bigl(\Psi_{\max}+2R(1)^{p}\Psi_{\mathrm{c}}\bigr)}{m_{\min}}\Bigr]^{\frac{2p-2}{p-2}}\Bigr\}.
	\]

	\emph{Amplitude scaling and the Poincar\'e--Miranda map.} For $s,t>0$ set $u_{s,t}:=sv^{+}-tv^{-}$. Since the supports of $v^{+}$ and $v^{-}$ are disjoint,
	\[
	\tau(u_{s,t})=s^{2}\tau_{+}+t^{2}\tau_{-},\quad
	\Psi(u_{s,t}^{+})=s^{2p}\Psi_{+},\quad
	\Psi(u_{s,t}^{-})=t^{2p}\Psi_{-},\quad
	\Psi_{\mathrm{c}}(u_{s,t})=s^{p}t^{p}\Psi_{\mathrm{c}}.
	\]
	Define
	\[
	G_{1}(s,t):=M(\tau(u_{s,t}))\tau_{+}+\lambda m_{+}-p\bigl(s^{2p-2}\Psi_{+}+s^{p-2}t^{p}\Psi_{\mathrm{c}}\bigr),
	\]
	\[
	G_{2}(s,t):=M(\tau(u_{s,t}))\tau_{-}+\lambda m_{-}-p\bigl(t^{2p-2}\Psi_{-}+t^{p-2}s^{p}\Psi_{\mathrm{c}}\bigr).
	\]
	Since $p>2$, both extend continuously to $[0,\infty)^{2}$, and for $s,t>0$ one has $u_{s,t}\in\Nnod_{\lambda}$ if and only if $G_{1}=G_{2}=0$.

	\emph{Step 1 (an explicit Poincar\'e--Miranda rectangle).} Consider $G_{1},G_{2}$ on $[0,R]^{2}$ with $R=R(\lambda)$. On the axes, $G_{1}(0,t)=M(t^{2}\tau_{-})\tau_{+}+\lambda m_{+}\ge a\tau_{+}>0$ and $G_{2}(s,0)\ge a\tau_{-}>0$. On the far edges, using $R^{2}\tau_{+}+t^{2}\tau_{-}\le R^{2}\tau(v)$ (as $t\le R$) and dropping the non-positive cross term,
	\[
	G_{1}(R,t)\ \le\ a\tau_{+}+\lambda m_{+}+bR^{2\kappa}\tau(v)^{\kappa}\tau_{+}-pR^{2p-2}\Psi_{+}.
	\]
	By \eqref{eq:Rlambda}, $\frac p2R^{2p-2}\Psi_{+}\ge a\tau_{+}+\lambda m_{+}$ and, since $2p-2>2\kappa$ by \textup{(H4)}, $\frac p2R^{2p-2}\Psi_{+}\ge bR^{2\kappa}\tau(v)^{\kappa}\tau_{+}$; adding the two gives $G_{1}(R,t)\le0$ for every $t\in[0,R]$, and symmetrically $G_{2}(s,R)\le0$; together with the strict axis conditions, Poincar\'e--Miranda yields $(s,t)\in(0,R]^{2}$ with $G_{1}=G_{2}=0$, i.e.\ $u_{0}:=sv^{+}-tv^{-}\in\Nnod_{\lambda}$.

	\emph{Step 2 (lower bounds at any zero).} At any such zero, $M\ge a$ and $t\le R$ give
	\[
	a\tau_{+}+\lambda m_{+}\ \le\ p\,s^{2p-2}\Psi_{+}+p\,s^{p-2}t^{p}\Psi_{\mathrm{c}}.
	\]
	If $s\le1$ then $s^{2p-2}\le s^{p-2}$, so the right-hand side is $\le p\,s^{p-2}\bigl(\Psi_{+}+R^{p}\Psi_{\mathrm{c}}\bigr)$, whence $s\ge s_{*}(\lambda)$; if $s>1$ then $s\ge1\ge s_{*}(\lambda)$ trivially. Symmetrically $t\ge t_{*}(\lambda)$. Therefore $\nrm{u_{0}^{+}}_{2}=s\sqrt{m_{+}}\ge\delta_{*}(\lambda;v)$ and $\nrm{u_{0}^{-}}_{2}\ge\delta_{*}(\lambda;v)$, so $u_{0}\in\Nnod_{\lambda,\delta}$ for every $\delta\le\delta_{*}(\lambda;v)$. This is (1).

	\emph{Step 3 (uniformity, continuity and saturation).} Put
	\[
	\tilde{D}:=\Psi_{\max}+2R(1)^{p}\Psi_{\mathrm{c}},\qquad
	Q_\pm(\lambda):=\frac{a\tau_\pm+\lambda m_\pm}{p\bigl(\Psi_\pm+R(\lambda)^{p}\Psi_{\mathrm{c}}\bigr)},
	\]
	so that $s_{*}=\min\{1,Q_+^{1/(p-2)}\}$ and $t_{*}=\min\{1,Q_-^{1/(p-2)}\}$. Since $a\tau_{\pm}+\lambda m_{\pm}\le(a\tau_{\pm}+m_{\pm})(1+\lambda)$, one has $R(\lambda)\le R(1)(1+\lambda)^{1/(2p-2)}$. For $0\le\lambda\le1$, this gives $R(\lambda)^{p}\le2R(1)^{p}$ and $Q_\pm(\lambda)\ge a\tau_{\min}/(p\tilde{D})$; for $\lambda\ge1$, it gives
	\[
	Q_\pm(\lambda)\ \ge\ \frac{m_{\min}}{p\tilde{D}}\lambda^{\frac{p-2}{2p-2}}.
	\]
	In both regimes $Q_\pm(\lambda)\ge b_{0}/(p\tilde{D})$, which gives (2). For $\lambda\ge\Lambda(v)$ the second bound gives $Q_\pm(\lambda)\ge1$, hence $s_{*}=t_{*}=1$, and therefore $\delta_{*}(\lambda;v)=\min\{\sqrt{m_{+}},\sqrt{m_{-}}\}$ on that range. Continuity of $R(\lambda)$, $s_{*}(\lambda)$, $t_{*}(\lambda)$ and $\delta_{*}(\lambda;v)$ on $[0,\infty)$ follows from \eqref{eq:Rlambda}--\eqref{eq:deltaflat}. This proves (2) and (3).
\end{proof}

	\begin{corollary}[Non-emptiness down to \texorpdfstring{$\lambda_{*}$}{lambda_*}]\label{cor:negs}
		Assume \textup{(H1)--(H4)}. Fix $v\in H^{1}_{0}(\Omega)$ with $v^{\pm}\not\equiv0$, and write $\tau_{\pm},m_{\pm},\Psi_{\max},R(\lambda)$ as in the proof of Proposition \ref{prop:quant}.
		\begin{enumerate}
			\item If $\lambda>-a\min\{\tau_{+}/m_{+},\tau_{-}/m_{-}\}$, then $\Nnod_{\lambda,\delta}\ne\varnothing$ for every $\delta\in(0,\delta_{*}(\lambda;v)]$, where $\delta_{*}(\lambda;v)$ is given by the same formulas \eqref{eq:Rlambda}--\eqref{eq:deltastar}, which remain well defined for $\lambda>-a\min\{\tau_{+}/m_{+},\tau_{-}/m_{-}\}$.
			\item There is an explicit positive threshold
			\begin{equation}\label{eq:deltaflatneg}
				\underline{\delta}^{-}(v):=\min\{\sqrt{m_{+}},\sqrt{m_{-}}\}\cdot\min\Bigl\{1,\Bigl[\frac{a\min\{\tau_{+}-\lambda_{1}m_{+},\tau_{-}-\lambda_{1}m_{-}\}}{p\bigl(\Psi_{\max}+R(0)^{p}\Psi(v^{+},v^{-})\bigr)}\Bigr]^{\frac1{p-2}}\Bigr\}>0,
			\end{equation}
			such that one $\delta\le\min\{\underline{\delta}(v),\underline{\delta}^{-}(v)\}$ makes $\Nnod_{\lambda,\delta}$ non-empty simultaneously for every $\lambda\ge\lambda_{*}$.
		\end{enumerate}
	\end{corollary}

	\begin{proof}
		The proof of Proposition \ref{prop:quant} uses $\lambda\ge0$ only through the positivity $a\tau_{\pm}+\lambda m_{\pm}>0$: the axis values satisfy $G_{1}(0,t)\ge a\tau_{+}+\lambda m_{+}$ and $G_{2}(s,0)\ge a\tau_{-}+\lambda m_{-}$, the far-edge right-hand sides only decrease, and Step 2 is unchanged. The construction therefore remains valid whenever $a\tau_{\pm}+\lambda m_{\pm}>0$ on both parts, which is (1). This item asserts only the non-emptiness of the set; the coercivity and variational arguments below are used for $\lambda>\lambda_{*}$.

		For (2), let $\lambda\in[\lambda_{*},0]$. By Poincar\'e, $\tau_{\pm}/m_{\pm}\ge\lambda_{1}(\Omega)$, strict since neither $v^{+}$ nor $v^{-}$ is a first eigenfunction, and $R(\lambda)\le R(0)$; hence $a\tau_{\pm}+\lambda m_{\pm}\ge a(\tau_{\pm}-\lambda_{1}m_{\pm})>0$. Repeating Step 3 of that proof with $R(\lambda)\le R(0)$ in the denominator gives \eqref{eq:deltaflatneg}.
	\end{proof}

	\subsection{Attainment}
	\begin{lemma}[Continuity of the truncated ground-state selection]\label{lem:select}
		Assume \textup{(H1)--(H4)}, fix $\delta>0$, let $\lambda_{j}\to\lambda_{0}$ in $(\lambda_{*},\infty)$, let $u_{j}\in K_{\lambda_{j},\delta}$, suppose that $K_{\lambda_{0},\delta}=\{u_{0},-u_{0}\}$ for some $u_{0}$, and that \textup{(ND)}$_{\lambda,\delta}$ and the inactivity condition \eqref{eq:TI} hold for every $\lambda$ in a neighbourhood of $\lambda_{0}$.
		Then $\operatorname{dist}_{H^{1}_{0}}\bigl(u_{j},\{u_{0},-u_{0}\}\bigr)\to0$ and $\Jdelta(\lambda_{j})\to\Jdelta(\lambda_{0})$.
	\end{lemma}

	\begin{proof}
		\emph{Upper bound of the levels.} For $\limsup_{j}\Jdelta(\lambda_{j})\le\Jdelta(\lambda_{0})$ one cannot test with $u_{0}$ directly, since it need not belong to $\Nnod_{\lambda_{j},\delta}$. But $u_{0}$ satisfies the hypotheses of Lemma \ref{lem:corr} with $S=\{u_{0}\}$, $\mathcal{T}:=\tau(u_0)$, $\eta_{\star}:=\frac12\min\{\nrm{u_{0}^{+}}_{2},\nrm{u_{0}^{-}}_{2}\}-\frac\delta2>0$ and $\sigma_{\star}:=\abs{\det\mathcal M_{\lambda_{0}}(u_{0})}>0$ (the former by the inactivity at $u_{0}$, the latter by \eqref{eq:NDminus}), so that lemma gives $v_{j}\in\Nnod_{\lambda_{j},\delta}$ with $\nrm{\nabla(v_{j}-u_{0})}_{2}\le C|\lambda_{j}-\lambda_{0}|$; hence $\Jdelta(\lambda_{j})\le J_{\lambda_{j}}(v_{j})\le J_{\lambda_{0}}(u_{0})+C|\lambda_{j}-\lambda_{0}|\to\Jdelta(\lambda_{0})$. In particular the levels $J_{\lambda_{j}}(u_{j})=\Jdelta(\lambda_{j})$ are bounded, and coercivity \eqref{eq:coer2} at the frequencies $\lambda_{j}$, where $\gamma_{0}(\lambda_{j})\ge\gamma_{0}>0$ near $\lambda_{0}$, bounds $\tau(u_{j})$, hence $\nrm{\nabla u_{j}}_{2}$, and by Poincar\'e's inequality $\nrm{u_{j}}_{2}$.

		\emph{Strong convergence.} For $j$ large, \eqref{eq:TI} puts $u_{j}$ in the interior of the constraint $\nrm{u^{\pm}}_{2}\ge\delta$ and \eqref{eq:NDminus} makes $\mathcal M_{\lambda_{j}}(u_{j})$ negative definite, so Lemma \ref{lem:manifold}, applied to the minimizer $u_{j}$, gives $J_{\lambda_{j}}'(u_{j})=0$. Since $J_{\mu}=J_{\lambda_{0}}+\frac{\mu-\lambda_{0}}{2}\nrm{\cdot}_{2}^{2}$,
		\[
		J_{\lambda_{0}}'(u_{j})=J_{\lambda_{j}}'(u_{j})+(\lambda_{0}-\lambda_{j})\,u_{j}=(\lambda_{0}-\lambda_{j})\,u_{j}\ \longrightarrow\ 0\quad\text{in }H^{-1},
		\]
		the sequence $(u_{j})$ being bounded. Along a subsequence $u_{j}\rightharpoonup u$; by Lemma \ref{lem:psicomp} $\Psi'(u_{j})\to\Psi'(u)$ in $H^{-1}$, and the subtraction argument of Lemma \ref{lem:T1} ($J_{\lambda_{0}}'(u_{j})[u_{j}-u]\to0$, $J_{\lambda_{0}}'(u)[u_{j}-u]\to0$ and $M\ge a>0$) gives $M(\tau(u_{j}))\nrm{\nabla(u_{j}-u)}_{2}^{2}\to0$, that is $u_{j}\to u$ strongly in $H^{1}_{0}(\Omega)$.

		\emph{Identification of the limit.} By the strong convergence and the continuity of $G_{\pm}$ one has $u\in\Nnod_{\lambda_{0},\delta}$; moreover $J_{\lambda_{0}}(u_{j})=J_{\lambda_{j}}(u_{j})-\frac{\lambda_{j}-\lambda_{0}}{2}\nrm{u_{j}}_{2}^{2}\to J_{\lambda_{0}}(u)$, so that
		\[
		\Jdelta(\lambda_{0})\ \le\ J_{\lambda_{0}}(u)\ =\ \lim_{j}\Jdelta(\lambda_{j})\ \le\ \Jdelta(\lambda_{0})
		\]
		by the upper bound. Hence $u\in K_{\lambda_{0},\delta}=\{u_{0},-u_{0}\}$ and $\Jdelta(\lambda_{j})\to\Jdelta(\lambda_{0})$ along this subsequence. Every subsequence of $(u_{j})$ admits a further subsequence with the same properties, so $\Jdelta(\lambda_{j})\to\Jdelta(\lambda_{0})$ and $\operatorname{dist}_{H^{1}_{0}}\bigl(u_{j},\{u_{0},-u_{0}\}\bigr)\to0$.
	\end{proof}

	\begin{lemma}[Uniform non-vanishing of the two Nehari masses]\label{lem:rho0}
		Assume \textup{(H1)--(H3)}, let $\lambda>\lambda_{*}$ and $\mathcal{T}>0$. Then there is $\widehat{\rho}=\widehat{\rho}(\lambda,\mathcal{T})>0$, which may be chosen non-decreasing in $\lambda$ and non-increasing in $\mathcal{T}$, such that \emph{every} $u\in\Nnod_{\lambda}$ with $\tau(u)\le \mathcal{T}$ satisfies
		\[
		\nrm{u^{\pm}}_{2}^{2}\ \ge\ \widehat{\rho}\ >\ 0 .
		\]
	\end{lemma}

	\begin{proof}
		We may assume $\mathcal{T}\ge\max\{1,1/\lambda_{1}(\Omega)\}$, replacing $\mathcal{T}$ by this maximum if necessary; then $\tau(u)\le\mathcal{T}$ implies $\nrm{u}_{2}\le\mathcal{T}$ by Poincar\'e. By Lemma \ref{lem:psi}(ii)--(iii),
		\[
		\Psi(u^{-})+\Psi_{\mathrm{c}}\ \le\ C\bigl(\nrm{u^{-}}_{2}^{2\vartheta}+\nrm{u^{-}}_{2}^{\vartheta}\bigr)\ \le\ C\nrm{u^{-}}_{2}^{\vartheta}
		\qquad(\nrm{u^{-}}_{2}\le1),
		\]
		with $C=C(\mathcal{T})$ absorbing $\tau(u)\le \mathcal{T}$ and $\nrm{u}_{2}\le \mathcal{T}$.

		By Lemma \ref{lem:psi}(iii), $\Psi_{\mathrm{c}}\le C_{\star}\lambda_{1}(\Omega)^{-\vartheta}\mathcal{T}^{p/2}\tau(u^{-})^{p/2}$.

		\emph{Step 1 ($\tau(u^{-})$ does not vanish).} The Nehari identity $G_{-}(u)=0$ together with $M(\tau)\ge a$, $\lambda\nrm{u^{-}}_{2}^{2}\ge\min\{\lambda,0\}\tau(u^{-})/\lambda_{1}$ and \eqref{eq:gn} gives
		\[
		a_{\lambda}\tau(u^{-})\ \le\ M(\tau)\tau(u^{-})+\lambda\nrm{u^{-}}_{2}^{2}\ =\ p\bigl(\Psi(u^{-})+\Psi_{\mathrm{c}}\bigr)
		\ \le\ pC_{\star}\lambda_{1}(\Omega)^{-\vartheta}\bigl(\tau(u^{-})^{p}+\mathcal{T}^{p/2}\tau(u^{-})^{p/2}\bigr),
		\]
		so that, after division by $\tau(u^{-})$, $a_{\lambda}\le pC_{\star}\lambda_{1}(\Omega)^{-\vartheta}\bigl(\tau(u^{-})^{p-1}+\mathcal{T}^{p/2}\tau(u^{-})^{p/2-1}\bigr)$. Since $p>2$ both exponents are positive, so the right-hand side is strictly increasing in $\tau(u^{-})$ and tends to $0$ as $\tau(u^{-})\downarrow0$; hence $\tau(u^{-})\ge\tau_{0}$ for some $\tau_{0}=\tau_{0}(\lambda,\mathcal{T})>0$, and $\tau_{0}\to0$ as $\mathcal{T}\to\infty$.

		\emph{Step 2 (hence $\nrm{u^{-}}_{2}$ does not vanish).} Substituting Step 1 into the same identity,
		\[
		a_{\lambda}\tau_{0}\ \le\ a_{\lambda}\tau(u^{-})\ \le\ p\bigl(\Psi(u^{-})+\Psi_{\mathrm{c}}\bigr)\ \le\ pC\nrm{u^{-}}_{2}^{\vartheta},
		\]
		and if $\nrm{u^{-}}_{2}\ge1$ the conclusion $\nrm{u^{-}}_{2}^{2}\ge\widehat{\rho}$ is trivial, so we may assume $\nrm{u^{-}}_{2}<1$ in the estimate above and conclude
		\[
		\nrm{u^{-}}_{2}^{2}\ \ge\ \widehat{\rho}:=\min\Bigl\{1,\ \bigl(a_{\lambda}\tau_{0}/(pC)\bigr)^{2/\vartheta}\Bigr\}\ >\ 0 .
		\]
		The same argument with $+$ and $-$ interchanged gives $\nrm{u^{+}}_{2}^{2}\ge\widehat{\rho}$. Moreover $\tau_{0}$ is the unique root of the strictly increasing function $\tau\mapsto\tau^{p-1}+\mathcal{T}^{p/2}\tau^{p/2-1}$ at the level $a_{\lambda}\lambda_{1}^{\vartheta}/(pC_{\star})$; as $\mathcal{T}$ increases this function increases pointwise, so $\tau_{0}$ decreases, while the constant $C=C(\mathcal{T})$ of Step 2 may be chosen non-decreasing in $\mathcal{T}$ (it absorbs only $\tau(u)\le\mathcal{T}$ and $\nrm{u}_{2}\le\mathcal{T}$); hence $\mathcal{T}\mapsto\widehat{\rho}(\lambda,\mathcal{T})$ is non-increasing. Since $C$ does not depend on $\lambda$ and $\lambda\mapsto a_{\lambda}$ is non-decreasing, $\lambda\mapsto\widehat{\rho}(\lambda,\mathcal{T})$ is non-decreasing.
	\end{proof}

	\begin{lemma}[Compactness and attainment on the truncated set]\label{lem:T1}
		Assume \textup{(H1)--(H4)}, let $\lambda>\lambda_{*}$ and $\delta\in(0,\delta_{*}(\lambda;v)]$, assume \textup{(ND)}$_{\lambda,\delta}$, i.e.\ the uniform negative definiteness \eqref{eq:NDminus}, and assume the inactivity condition \eqref{eq:TI}. Let $(u_{n})\subset\Nnod_{\lambda,\delta}$ with $J_{\lambda}(u_{n})\to\Jdelta(\lambda)$. Then
		\begin{enumerate}
			\item[(i)] \emph{Boundedness}: $\tau(u_{n})\le C$ and $\nrm{u_{n}}_{2}\le C$, with $C$ depending only on $N,\alpha,p,\kappa,a,b,\Omega,\delta,\lambda$ and $v$;
			\item[(ii)] \emph{Attainment}: there is $u\in\Nnod_{\lambda,\delta}$ with $J_{\lambda}(u)=\Jdelta(\lambda)$, and the Palais--Smale sequence of the proof has a subsequence converging to it strongly in $H^{1}_{0}(\Omega)$; in particular $u^{\pm}\not\equiv0$, since $\nrm{u^{\pm}}_{2}\ge\delta$ is preserved in the closed set.
		\end{enumerate}
	\end{lemma}

	\begin{proof}
		\emph{Boundedness.} By \eqref{eq:coer2}, any minimizing sequence has $\tau\le C$ and, by Poincar\'e, $\nrm{u}_{2}\le C$ (here the boundedness of $\Omega$ and $\gamma_{0}(\lambda)>0$, i.e.\ $\lambda>\lambda_{*}$, are used).

		\emph{A Palais--Smale sequence at the level $\Jdelta(\lambda)$.} The set $\Nnod_{\lambda,\delta}$ is closed in $H^{1}_{0}(\Omega)$: the conditions $G_{\pm}(u)=0$ are continuous and $\nrm{u^{\pm}}_{2}\ge\delta$ is a closed condition.
		By \eqref{eq:coer2}, $J_{\lambda}$ is bounded below on $\Nnod_{\lambda,\delta}$, so $\Jdelta(\lambda)$ is finite. On the complete metric space $X_{\lambda,\delta}$ of \eqref{eq:X} we apply \textbf{Ekeland's variational principle} to $J_{\lambda}$ and obtain a sequence, still denoted $(w_{n})$, with
		\begin{equation}\label{eq:ekeland}
			J_{\lambda}(w_{n})\to\Jdelta(\lambda),\quad
			J_{\lambda}(w_{n})\ \le\ J_{\lambda}(v)+\sigma_{n}\nrm{\nabla v-\nabla w_{n}}_{2}\quad\text{for every }v\in X_{\lambda,\delta},
		\end{equation}
		where $\sigma_{n}\downarrow0$.
		By \eqref{eq:TI}, $\nrm{u^{\pm}}_{2}\ge\delta+\eta_{0}$ on $X_{\lambda,\delta}$ with $\eta_{0}>0$ independent of $u$: the truncation is therefore inactive there.

		\emph{Palais--Smale via quantitative descent.} We claim $\nrm{J_{\lambda}'(w_{n})}_{H^{-1}}\to0$. Suppose not; then along a subsequence $\nrm{J_{\lambda}'(w_{n})}_{H^{-1}}\ge\mu_{0}>0$. The hypotheses of Lemma \ref{lem:descent} hold at $w_{n}$ with constants uniform in $n$: $\tau(w_{n})\le\bar{\mathcal T}(\lambda)$ by \eqref{eq:coer2} and \eqref{eq:deltas}; $\nrm{w_{n}^{\pm}}_{2}\ge\delta+\eta_{0}$ by the previous paragraph; and $\mathcal M(w_{n})\le-\gamma I$ by \textup{(ND)}$_{\lambda,\delta}$. Applying Lemma \ref{lem:descent} with $r=1$ yields $v_{n}\in\Nnod_{\lambda,\delta}$ with
		\[
		J_{\lambda}(v_{n})\ \le\ J_{\lambda}(w_{n})-\varepsilon_{\star},\qquad \nrm{\nabla v_{n}-\nabla w_{n}}_{2}\ \le\ 1,
		\]
		where $\varepsilon_{\star}>0$ depends only on $\mu_{0},\bar{\mathcal T}(\lambda),\eta_{0},\gamma$ and the data, not on $n$. Indeed, the proof of Lemma \ref{lem:descent} is monotone in $\|J_\lambda'(\cdot)\|_{H^{-1}}$: using $\mu_0$ in place of $\|J_\lambda'(w_n)\|_{H^{-1}}$ in its construction (with $\delta_0\le\mu_0/(2L)$) gives $\varepsilon_\star\ge\min\{\gamma\delta_1^2/16,\delta_0\mu_0/16\}>0$, with $\delta_0,\delta_1$ as in that proof. For $n$ large, $J_{\lambda}(v_{n})\le J_{\lambda}(w_{n})\le\Jdelta(\lambda)+1$, so $v_{n}\in X_{\lambda,\delta}$, and \eqref{eq:ekeland} tested at $v=v_{n}$ gives $\varepsilon_{\star}\le\sigma_{n}\nrm{\nabla v_{n}-\nabla w_{n}}_{2}\le\sigma_{n}\to0$, a contradiction. Hence
		\begin{equation}
			J_{\lambda}(w_{n})\to\Jdelta(\lambda),\quad \nrm{J_{\lambda}'(w_{n})}_{H^{-1}}\to0 .
		\end{equation}

		By boundedness the sequence $(w_{n})$ is bounded in $H^{1}_{0}(\Omega)$; let $w_{n}\rightharpoonup w$ in $H^{1}_{0}(\Omega)$ along a subsequence. By Lemma \ref{lem:psicomp}, $\Psi'(w_{n})\to\Psi'(w)$ in $H^{-1}$ (this is where \textup{(H3)} enters).
		Since $\nrm{J_{\lambda}'(w_{n})}_{H^{-1}}\to0$ and $(w_{n})$ is bounded, $J_{\lambda}'(w_{n})[w_{n}-w]\to0$, while $J_{\lambda}'(w)[w_{n}-w]\to0$ as $w_{n}-w\rightharpoonup0$. Subtracting and using $M\ge a>0$ and $\ip{\nabla w}{\nabla(w_{n}-w)}\to0$ gives $M(\tau_{n})\nrm{\nabla(w_{n}-w)}_{2}^{2}\to0$, hence $w_{n}\to w$ in $H^{1}_{0}(\Omega)$.
		Thus $w\in\Nnod_{\lambda,\delta}$ and $J_{\lambda}(w)=\Jdelta(\lambda)$; since $\Nnod_{\lambda,\delta}$ is closed, $\nrm{w^{\pm}}_{2}\ge\delta>0$. Moreover $w\in X_{\lambda,\delta}$, so \eqref{eq:TI} gives $\nrm{w^{\pm}}_{2}>\delta$, and \textup{(ND)}$_{\lambda,\delta}$ gives $\mathcal M(w)\le-\gamma I$; Lemma \ref{lem:manifold}, applied to the minimizer $w$, yields $J_{\lambda}'(w)=0$, so $w$ is a sign-changing weak solution.
	\end{proof}

	\begin{proof}[Proof of Theorem \ref{thm:exist}]

		Set
		\begin{equation}\label{eq:deltas}
			\hat\delta(\lambda;v):=\min\bigl\{\delta_{*}(\lambda;v),\ \sqrt{\widehat{\rho}\bigl(\lambda,\bar{\mathcal T}(\lambda)\bigr)}\bigr\},
			\quad
			\bar{\mathcal T}(\lambda):=\frac{J_{\lambda}(u_{0})+1}{\gamma_{0}(\lambda)},
		\end{equation}
		with $\delta_{*}$ the constant \eqref{eq:deltastar} of Proposition \ref{prop:quant}, $\widehat{\rho}$ the constant of Lemma \ref{lem:rho0}, $u_{0}$ the point of Proposition \ref{prop:quant} for $\lambda\ge0$ and of Corollary \ref{cor:negs}\textup{(1)} for $\lambda<0$, and $\gamma_{0}$ the coercivity constant \eqref{eq:coer2}; thus $\hat\delta\le\delta_{*}$.
		Non-emptiness is Proposition \ref{prop:quant}(1) for $\lambda\ge0$ and Corollary \ref{cor:negs}\textup{(1)} for $\lambda<0$ (its threshold condition follows from $\lambda>\lambda_{*}$), and finiteness of $\Jdelta(\lambda)$ is \eqref{eq:coer2}. The set $\Nnod_{\lambda,\delta}$ is closed in $H^{1}_{0}(\Omega)$ always. Under \textup{(ND)}$_{\lambda,\delta}$ and $\delta<\hat\delta(\lambda;v)$, \eqref{eq:deltas} gives $\delta^{2}<\widehat{\rho}(\lambda,\bar{\mathcal T}(\lambda))$; since $u_{0}\in\Nnod_{\lambda,\delta}$ gives $\Jdelta(\lambda)\le J_{\lambda}(u_{0})$, \eqref{eq:coer2} yields $\tau\le\bar{\mathcal T}(\lambda)$ on $X_{\lambda,\delta}$, so Lemma \ref{lem:rho0} yields \eqref{eq:TI} with gap $\eta:=\sqrt{\widehat{\rho}(\lambda,\bar{\mathcal T}(\lambda))}-\delta>0$; Lemma \ref{lem:T1} gives attainment, the limit being a weak solution by Lemma \ref{lem:manifold}, whose negative-definiteness hypothesis is \eqref{eq:NDminus}. Regularity is Proposition \ref{prop:reg}.
	\end{proof}

	\section{The autonomous case}\label{sec:auto}

	This section treats $M\equiv a$ ($b=0$): then $\hM(\tau)=a\tau$, \textup{(H4)} is void, the growth restrictions reduce to the subcritical bound of \textup{(H3)} together with $q>2$, and \eqref{eq:NDminus} holds automatically by Corollary \ref{cor:balance}. The mass machinery developed in the second half --- the one-sided derivatives of $\Jdelta$, the intermediate-value argument, the behaviour of the lower endpoint, the large-frequency limit and boundedness of the truncated mass, and the case $\lambda<0$ --- uses neither $M'\equiv0$ nor the monotonicity of the amplitude fibre, and is reused verbatim in \S\ref{sec:kirchhoff}. With $b=0$ the $b$-term in \eqref{eq:Rlambda} is absent, so Proposition \ref{prop:quant} and Corollary \ref{cor:negs} hold without \textup{(H4)}, their proofs being unchanged.

	\begin{lemma}[Danskin formula for the value function]\label{lem:danskin}
		Assume \textup{(H1)--(H4)}, fix $v\in H^{1}_{0}(\Omega)$ with $v^{\pm}\not\equiv0$ and $\delta\in(0,\min\{\underline{\delta}(v),\underline{\delta}^{-}(v)\}]$, with $\underline{\delta}(v)$ and $\underline{\delta}^{-}(v)$ as in Proposition \ref{prop:quant} and Corollary \ref{cor:negs}, and assume \eqref{eq:TI} for every $\lambda>\lambda_{*}$. Then $\Jdelta$ is locally Lipschitz on $(\lambda_{*},\infty)$, and for every $\lambda>\lambda_{*}$
		\begin{equation}
			\bigl(\Jdelta\bigr)'_{+}(\lambda)=\frac12\min_{u\in K_{\lambda,\delta}}\nrm{u}_{2}^{2},
			\quad
			\bigl(\Jdelta\bigr)'_{-}(\lambda)=\frac12\max_{u\in K_{\lambda,\delta}}\nrm{u}_{2}^{2}.
		\end{equation}
	\end{lemma}

	\begin{proof}
		\emph{Step 1 (feasible points nearby give the upper bound).} Let $u\in K_{\lambda,\delta}$. Write
		$G_{\pm,\mu}(v):=J_{\mu}'(v)[\pm v^{\pm}]$, so that
		$\Nnod_{\mu,\delta}=\{v:\ G_{+,\mu}(v)=G_{-,\mu}(v)=0,\ \nrm{v^{\pm}}_{2}\ge\delta\}$. Since $u\in K_{\lambda,\delta}\subset X_{\lambda,\delta}$ and \eqref{eq:TI} holds, $\nrm{u^{\pm}}_{2}>\delta$; by \eqref{eq:NDminus} at this fixed $\lambda$, $\mathcal M_{\lambda}(u)\le-\gamma I$ for some $\gamma>0$, hence $\abs{\det\mathcal M_{\lambda}(u)}\ge\gamma^{2}=:\sigma_{\star}>0$. The point $u$ therefore satisfies the hypotheses of Lemma \ref{lem:corr} with $S=\{u\}$, $\mathcal{T}:=\tau(u)$ and $\eta_{\star}:=\min\{\nrm{u^{+}}_{2},\nrm{u^{-}}_{2}\}-\delta>0$. That lemma, applied with $\mu=\lambda+h$, gives for every small $h>0$ a point $v_h\in\Nnod_{\lambda+h,\delta}$ with
		\[
		\nrm{\nabla(v_h-u)}_{2}\le C h ,
		\]
		with $C$ independent of $h$; Poincar\'e's inequality then controls the corresponding $L^{2}$ distance.
		Since $J_{\lambda}'(u)=0$ (Lemma \ref{lem:manifold}, with \eqref{eq:NDminus} at the minimizer $u\in K_{\lambda,\delta}\subset X_{\lambda,\delta}$), one has $J_{\lambda+h}'(u)=h\,u$, and a Taylor expansion gives
		\[
		\Jdelta(\lambda+h)\ \le\ J_{\lambda+h}(v_h)
		=J_{\lambda+h}(u)+h\ip{u}{v_h-u}+O(h^{2})
		=\Jdelta(\lambda)+\tfrac h2\,\nrm{u}_{2}^{2}+O(h^{2}).
		\]
		As $u\in K_{\lambda,\delta}$ is arbitrary, $\limsup_{h\downarrow0}\frac{\Jdelta(\lambda+h)-\Jdelta(\lambda)}{h}\le\frac12\min_{u\in K_{\lambda,\delta}}\nrm{u}_{2}^{2}$.

		\emph{Step 2 (every minimizing point is close to $K_{\lambda,\delta}$).} Let $h_n\downarrow0$ and $u_n\in K_{\lambda+h_n,\delta}$. Step 1 gives $\limsup_{n}\Jdelta(\lambda+h_n)\le\Jdelta(\lambda)$, so \eqref{eq:coer2} bounds $\tau(u_n)$ near $\lambda$. Along a subsequence $u_n\rightharpoonup u$; since $J_{\lambda}'(u_n)=-h_nu_n\to0$ in $H^{-1}$ by the natural constraint at $\lambda+h_n$, the subtraction step of Lemma \ref{lem:T1} together with Lemma \ref{lem:psicomp} upgrades this to strong convergence $u_n\to u$ in $H^{1}_{0}(\Omega)$. By continuity $u\in\Nnod_{\lambda,\delta}$, and
		\[
		J_{\lambda}(u)=\lim_nJ_{\lambda}(u_n)=\lim_n\Bigl(\Jdelta(\lambda+h_n)-\tfrac12h_n\nrm{u_n}_{2}^{2}\Bigr)=\limsup_n\Jdelta(\lambda+h_n)\le\Jdelta(\lambda),
		\]
		so $u\in K_{\lambda,\delta}$. Now $u_n$ is \emph{not} admissible at the frequency $\lambda$, so $J_{\lambda}(u_n)$ cannot be compared with $\Jdelta(\lambda)$ directly; we first move $u_n$ back to $\Nnod_{\lambda,\delta}$. For each $n$ the singleton $S_n:=\{u_n\}$ satisfies the hypotheses of Lemma \ref{lem:corr} with \emph{base} frequency $\mu_n:=\lambda+h_n$, target frequency $\mu=\lambda$, and $\mathcal{T}:=\sup_n\tau(u_n)<\infty$ --- the constants in that lemma depend only on $N,\alpha,p,\kappa,a,b,\Omega,\delta,\eta_{\star},\sigma_{\star},\mathcal{T}$, hence are uniform in $n$. Indeed, the points are bounded in $H^{1}_{0}(\Omega)$ as shown above; $\nrm{u_{n}^{\pm}}_{2}\ge\delta+\eta_{0}$ for $n$ large with $\eta_{0}>0$ by \eqref{eq:TI} and the strong convergence; and $\abs{\det\mathcal M_{\mu_n}(u_{n})}\ge\frac12\abs{\det\mathcal M_{\lambda}(u)}\ge\frac{\sigma_{\star}}{2}>0$ for $n$ large, since $(u,\mu)\mapsto\det\mathcal M_{\mu}(u)$ is continuous in the strong topology (its entries are continuous functions of $u,\mu$, built from $\tau_{\pm}$, $W_{\pm}$, $\Psi_{\mathrm{c}}$ and $M'(\tau)$), $(u_{n},\mu_{n})\to(u,\lambda)$ strongly, and $\abs{\det\mathcal M_{\lambda}(u)}\ge \sigma_{\star}>0$ by \eqref{eq:NDminus} at the \emph{single} frequency $\lambda$. Applying it to $S_n$ gives $w_n\in\Nnod_{\lambda,\delta}$ and $\nrm{\nabla(w_n-u_n)}_{2}\le C\abs{\mu_n-\lambda}=Ch_n$ with a constant $C$ \emph{independent of $n$}. By the natural constraint at the frequency $\lambda+h_n$ (Lemma \ref{lem:manifold}, with \eqref{eq:NDminus} at $\lambda+h_n$, since $u_n\in K_{\lambda+h_n,\delta}\subset X_{\lambda+h_n,\delta}$) one has $J_{\lambda+h_n}'(u_n)=0$, hence $J_{\lambda}'(u_n)=-h_nu_n$, and a Taylor expansion gives
		\[
		J_{\lambda}(w_n)=J_{\lambda}(u_n)-h_n\ip{u_n}{w_n-u_n}+O(h_n^{2})=J_{\lambda}(u_n)+O(h_n^{2}),
		\]
		the last step because $\ip{u_n}{w_n-u_n}=O(h_n)$. Since $w_n\in\Nnod_{\lambda,\delta}$ and $J_{\lambda+h_n}(u_n)=\Jdelta(\lambda+h_n)$, this yields
		\[
		\begin{aligned}
			\frac{\Jdelta(\lambda+h_n)-\Jdelta(\lambda)}{h_n}
			&\ \ge\ \tfrac12\nrm{u_{n}}_{2}^{2}-O(h_n)\ \longrightarrow\ \tfrac12\nrm{u}_{2}^{2}\ \ge\ \frac12\min_{u\in K_{\lambda,\delta}}\nrm{u}_{2}^{2}.
		\end{aligned}
		\]
		Together with Step 1 this gives $(\Jdelta)'_{+}(\lambda)=\frac12\min_{K_{\lambda,\delta}}\nrm{u}_{2}^{2}$. The same argument with $h<0$ (where the roles of $\min$ and $\max$ are exchanged) gives $(\Jdelta)'_{-}(\lambda)=\frac12\max_{K_{\lambda,\delta}}\nrm{u}_{2}^{2}$.

		\emph{Step 3 (local Lipschitz continuity).} Since the one-sided derivatives computed in Steps 1--2 are finite at every point, $\Jdelta$ is continuous on $(\lambda_{*},\infty)$; hence on a compact subinterval of $(\lambda_{*},\infty)$ the levels $\Jdelta$ are bounded, and on the sublevel sets $X_{\lambda,\delta}$ of \eqref{eq:X} coercivity \eqref{eq:coer2} bounds $\tau$, hence $\nrm{u}_{2}^{2}$; as $K_{\lambda,\delta}\subset X_{\lambda,\delta}$, the one-sided derivatives just computed are bounded there, and a function with bounded one-sided derivatives on an interval is Lipschitz on it.
	\end{proof}

	\subsection{The mass set contains the image of the derivative}
	\begin{proposition}[The truncated mass set contains the image of the derivative]\label{prop:interval}
		Assume \textup{(H1)--(H4)}, fix $v$ and $\delta\in(0,\min\{\underline{\delta}(v),\underline{\delta}^{-}(v)\}]$ as in Lemma \ref{lem:danskin}, and assume \eqref{eq:NDminus} and \eqref{eq:TI} for every $\lambda>\lambda_{*}$. Then
		\begin{enumerate}
			\item $\Jdelta$ is locally Lipschitz on $(\lambda_{*},\infty)$ and hence differentiable almost everywhere; at every differentiability point $\lambda$, \emph{every} $u\in K_{\lambda,\delta}$ satisfies
			\begin{equation}\label{eq:atdiff}
				\bigl(\Jdelta\bigr)'(\lambda)=\frac12\nrm{u}_{2}^{2};
			\end{equation}
			\item with $D$ the differentiability set of $\Jdelta$,
			\begin{equation}\label{eq:massrange}
				\mathfrak{M}_{\delta}\ \supset\ \Bigl\{\nrm{u}_{2}^{2}:\ u\in K_{\lambda,\delta},\ \lambda\in D\Bigr\}
				=\ 2\bigl(\Jdelta\bigr)'(D).
			\end{equation}
			If in addition $(\Jdelta)'\in C^{0}(\lambda_{*},\infty)$ (equivalently, the mass is single-valued on every $K_{\lambda,\delta}$, as follows from (1) and Corollary \ref{cor:massfull}), then $2(\Jdelta)'(D)$ contains an interval, and so does $\mathfrak{M}_{\delta}$; that interval is \emph{non-degenerate} as soon as $(\Jdelta)'$ is not constant.
		\end{enumerate}
	\end{proposition}

	\begin{proof}
		(1) Local Lipschitz continuity and the one-sided derivatives are Lemma \ref{lem:danskin}, hence $\Jdelta$ is differentiable almost everywhere by Rademacher's theorem.
		At a differentiability point $\lambda$, Lemma \ref{lem:danskin} gives $\bigl(\Jdelta\bigr)'_{\pm}(\lambda)=\frac12\min_{K}\nrm{u}_{2}^{2}$ and $\frac12\max_{K}\nrm{u}_{2}^{2}$; equality of the two yields \eqref{eq:atdiff}.
		(2) By (1), the mass $\nrm{u}_{2}^{2}=2(\Jdelta)'(\lambda)$ carried by every $u\in K_{\lambda,\delta}$ with $\lambda\in D$ belongs to $\mathfrak{M}_{\delta}$, which gives \eqref{eq:massrange}.
		If $(\Jdelta)'$ is continuous, then $D=(\lambda_{*},\infty)$ and $(\Jdelta)'(D)$ is the image of an interval under a continuous function, hence an interval (the intermediate value theorem); it consists of positive numbers because every $u\in\Nnod_{\lambda,\delta}$ satisfies $\nrm{u}_{2}^{2}\ge2\delta^{2}>0$, and it is non-degenerate unless $(\Jdelta)'$ is constant.
	\end{proof}

		\begin{corollary}[Mass interval under single-valuedness]\label{cor:massfull}
		Under the hypotheses of Proposition \ref{prop:interval} for every $\lambda>\lambda_{*}$, suppose in addition that the mass is single-valued on every $K_{\lambda,\delta}$. Then $\Jdelta\in C^{1}(\lambda_{*},\infty)$, $\bigl(\Jdelta\bigr)'(\lambda)=\frac12 m_{\delta}(\lambda)$, and $\mathfrak{M}_{\delta}=m_{\delta}((\lambda_{*},\infty))$, an interval containing $m_{\delta}(0)$. Moreover:
		\begin{enumerate}
			\item if $\lim_{\lambda\to\infty}m_{\delta}(\lambda)=+\infty$, then $\mathfrak{M}_{\delta}\supset(L,\infty)$ with $L:=\inf_{\lambda>\lambda_{*}}m_{\delta}(\lambda)$, so $\mathfrak{M}_{\delta}$ contains a non-degenerate interval;
			\item if in addition $m_{\delta}(\lambda)\ge m_{\delta}(0)$ for every $\lambda>\lambda_{*}$, then $L=m_{\delta}(0)$ and $\mathfrak{M}_{\delta}=[m_{\delta}(0),\infty)$.
		\end{enumerate}
		By Proposition \ref{prop:masslim} and Remark \ref{rem:masslimb}, the divergence hypothesis $\lim_{\lambda\to\infty}m_{\delta}(\lambda)=+\infty$ of \textup{(1)} --- and hence the hypotheses of \textup{(2)} --- can hold only when $b>0$ and $q<2(\kappa+1)$.
	\end{corollary}

	\begin{proof}
		By Lemma \ref{lem:danskin} and single-valuedness, the one-sided derivatives coincide at every $\lambda>\lambda_*$, so $\Jdelta$ is differentiable on $(\lambda_{*},\infty)$ with $\bigl(\Jdelta\bigr)'(\lambda)=\frac12m_{\delta}(\lambda)$; in particular $\Jdelta$ is continuous. By Lemma \ref{lem:T1} (whose hypotheses are assumed for every $\lambda>\lambda_*$), $K_{\lambda,\delta}\ne\varnothing$ for every $\lambda>\lambda_*$, and hence $\mathfrak{M}_{\delta}=m_{\delta}((\lambda_{*},\infty))$.
		To prove that $m_{\delta}$ is continuous, let $\lambda_{j}\to\lambda_{0}\in(\lambda_{*},\infty)$ and choose $u_{j}\in K_{\lambda_{j},\delta}$. Since $\Jdelta$ is continuous, $\Jdelta(\lambda_{j})\to\Jdelta(\lambda_{0})$, and coercivity \eqref{eq:coer2} bounds $(u_{j})$ in $H^{1}_{0}(\Omega)$. Along a subsequence $u_{j}\rightharpoonup u$; by the natural constraint at $\lambda_{j}$ one has $J_{\lambda_{j}}'(u_{j})=0$, hence $J_{\lambda_{0}}'(u_{j})=(\lambda_{0}-\lambda_{j})u_{j}\to0$ in $H^{-1}$, and the subtraction step of Lemma \ref{lem:T1} together with Lemma \ref{lem:psicomp} gives strong convergence $u_{j}\to u$. By continuity $u\in\Nnod_{\lambda_{0},\delta}$, and
		\[
		J_{\lambda_{0}}(u)=\lim_{j}J_{\lambda_{0}}(u_{j})=\lim_{j}\Bigl(\Jdelta(\lambda_{j})+\tfrac12(\lambda_{0}-\lambda_{j})\nrm{u_{j}}_{2}^{2}\Bigr)=\Jdelta(\lambda_{0}),
		\]
		so $u\in K_{\lambda_{0},\delta}$ and $\nrm{u}_{2}^{2}=m_{\delta}(\lambda_{0})$ by single-valuedness. The same argument applied to every subsequence shows that $m_{\delta}(\lambda_{j})\to m_{\delta}(\lambda_{0})$. Thus $m_{\delta}$ and $\bigl(\Jdelta\bigr)'=\frac12m_{\delta}$ are continuous, i.e.\ $\Jdelta\in C^{1}(\lambda_{*},\infty)$. Since $0\in(\lambda_{*},\infty)$, the interval $\mathfrak{M}_{\delta}=m_{\delta}((\lambda_{*},\infty))$ contains $m_{\delta}(0)$.

		For \textup{(1)}, $m_{\delta}$ is continuous, $\inf_{\lambda>\lambda_{*}}m_{\delta}(\lambda)=L$ and $\lim_{\lambda\to\infty}m_{\delta}(\lambda)=+\infty$, so the intermediate value theorem gives $(L,\infty)\subset m_{\delta}((\lambda_{*},\infty))$. For \textup{(2)}, the lower bound $m_{\delta}\ge m_{\delta}(0)$ gives $L=m_{\delta}(0)$ and excludes values below $m_{\delta}(0)$, while $0\in(\lambda_{*},\infty)$ gives $m_{\delta}(0)\in\mathfrak{M}_{\delta}$; hence $\mathfrak{M}_{\delta}=[m_{\delta}(0),\infty)$.
	\end{proof}

	\begin{proposition}[Positivity of the lower endpoint at \texorpdfstring{$\lambda=0$}{lambda=0}]\label{prop:lowerend}
		Assume \textup{(H1)--(H4)} and let $\delta<\hat\delta(0;v)$ as in Theorem \ref{thm:exist} and \eqref{eq:deltas}. Then every truncated ground state $u\in K_{0,\delta}$ satisfies
		\begin{equation}\label{eq:lowerend}
			\nrm{u}_{2}^{2}\ \ge\ 2\widehat{\rho}\bigl(0,\bar{\mathcal T}(0)\bigr)>0,
		\end{equation}
		where $\widehat{\rho}$ is the constant of Lemma \ref{lem:rho0} and $\bar{\mathcal T}(0)$ is the sublevel bound of \eqref{eq:deltas}; in particular $m_{\delta}^{-}(0)\ge2\widehat{\rho}(0,\bar{\mathcal T}(0))>0$. If moreover $b>0$ and $q\le2(\kappa+1)$, the stronger untruncated bound of Theorem \ref{thm:dichotomy}\textup{(1)} applies: \emph{every} $u\in\Nnod_{0}$ satisfies \eqref{eq:masspos}, with no truncation or sublevel restriction.
	\end{proposition}

	\begin{proof}
		By Theorem \ref{thm:exist} at $\lambda=0$ --- where $0>\lambda_{*}$, and \textup{(ND)}$_{0,\delta}$ is automatic for $b=0$ by Corollary \ref{cor:balance} and holds for $b>0$ by Proposition \ref{prop:ndregime}\textup{(1)} --- $K_{0,\delta}\ne\varnothing$. Let $u\in K_{0,\delta}$. The point $u_{0}$ constructed in Proposition \ref{prop:quant} lies in $\Nnod_{0,\delta}$, so $\Jdelta(0)\le J_{0}(u_{0})$. Coercivity \eqref{eq:coer2} at $\lambda=0$ gives $\gamma_{0}(0)\tau(u)\le J_{0}(u)=\Jdelta(0)\le J_{0}(u_{0})$, and hence $\tau(u)\le\bar{\mathcal T}(0)$. Lemma \ref{lem:rho0} therefore applies to $u$ and yields $\nrm{u^{\pm}}_{2}^{2}\ge\widehat{\rho}(0,\bar{\mathcal T}(0))$; summing the two parts gives \eqref{eq:lowerend}.
	\end{proof}

	\subsection{The mass at infinity and boundedness for \texorpdfstring{$b=0$}{b=0}}

	\begin{proposition}[Large-frequency limit of the truncated mass]\label{prop:masslim}
		Assume \textup{(H1)--(H3)}, let $M\equiv a$ ($b=0$), and fix $\delta>0$. If $K_{\lambda,\delta}\ne\varnothing$ for every sufficiently large $\lambda$, then every $u\in K_{\lambda,\delta}$ satisfies $2\delta^{2}\le\nrm{u}_{2}^{2}$, with
		\begin{equation}\label{eq:masslim}
			\lim_{\lambda\to\infty}\ \sup_{u\in K_{\lambda,\delta}}\ \nrm{u}_{2}^{2}\ =\ 2\delta^{2};
			\qquad\text{in particular}\qquad \lim_{\lambda\to\infty}m_{\delta}^{\pm}(\lambda)=2\delta^{2}.
		\end{equation}
	\end{proposition}

	\begin{proof}
		\emph{Step 1 (a two-bump test point of mass $2\delta^{2}$).} Fix $\varphi\in C_{c}^{\infty}(B(0,1))$ with $0\le\varphi\le1$ and $\varphi\not\equiv0$, two distinct points $x_{\pm}\in\Omega$, $d:=|x_{+}-x_{-}|>0$, and $\varepsilon_{0}>0$ with $\varepsilon_{0}\le d/4$ and $\overline{B(x_{\pm},\varepsilon_{0})}\subset\Omega$. For $0<\varepsilon\le\varepsilon_{0}$ write $\varphi_{\pm}^{\varepsilon}:=\varphi\bigl((\cdot-x_{\pm})/\varepsilon\bigr)$ and set
		\[
			\tau_{0}:=\tau(\varphi),\qquad m_{0}:=\nrm{\varphi}_{2}^{2},\qquad \Psi_{0}:=\Psi(\varphi),\qquad c_{0}:=\frac{\tau_{0}}{m_{0}},
			\qquad \Psi_{\mathrm{c},\varepsilon}:=\Psi(\varphi_{+}^{\varepsilon},\varphi_{-}^{\varepsilon}),
		\]
		so that $\tau(\varphi_{\pm}^{\varepsilon})=\varepsilon^{N-2}\tau_{0}$, $\nrm{\varphi_{\pm}^{\varepsilon}}_{2}^{2}=\varepsilon^{N}m_{0}$, $\Psi(\varphi_{\pm}^{\varepsilon})=\varepsilon^{N+\alpha}\Psi_{0}$, while $|x-y|\ge d/2$ on the supports and $I_{\alpha}\le(d/2)^{\alpha-N}$ give
		\begin{equation}\label{eq:psic0}
			0\ \le\ \Psi_{\mathrm{c},\varepsilon}\ \le\ C_{1}\,\varepsilon^{2N},\qquad C_{1}:=\frac1p\Bigl(\frac d2\Bigr)^{\alpha-N}\nrm{\varphi}_{p}^{2p}.
		\end{equation}
		For $A>0$ put $w:=A\bigl(\varphi_{+}^{\varepsilon}-\varphi_{-}^{\varepsilon}\bigr)$, so that $w^{+}=A\varphi_{+}^{\varepsilon}$ and $w^{-}=A\varphi_{-}^{\varepsilon}$. The two nodal parts are congruent translates, so $G_{+}(w)=G_{-}(w)$; moreover
		\[
			\tau(w)=2A^{2}\varepsilon^{N-2}\tau_{0},\qquad
			\nrm{w^{\pm}}_{2}^{2}=A^{2}\varepsilon^{N}m_{0},
		\]
		\[
			\Psi(w^{\pm})=A^{2p}\varepsilon^{N+\alpha}\Psi_{0},\qquad
			\Psi_{\mathrm{c}}(w)=A^{2p}\Psi_{\mathrm{c},\varepsilon}.
		\]
		Prescribing the mass of each nodal part, $\nrm{w^{\pm}}_{2}^{2}=\delta^{2}$, fixes $A=A(\varepsilon):=\delta\varepsilon^{-N/2}m_{0}^{-1/2}$; with this choice $w\in\Nnod_{\lambda,\delta}$ if and only if $G_{+}(w)=0$, that is $a\tau(w^{+})+\lambda\delta^{2}=p\bigl(\Psi(w^{+})+\Psi_{\mathrm{c}}(w)\bigr)$. In the variable $x:=\lambda\varepsilon^{2}$ this equation reads
		\begin{equation}\label{eq:rod}
			L_{\lambda}(\varepsilon):=\varepsilon^{q-2}\bigl(ac_{0}+\lambda\varepsilon^{2}\bigr)
			=\Bigl(\frac{x}{\lambda}\Bigr)^{\frac{q-2}{2}}\bigl(ac_{0}+x\bigr)
			=C(\varepsilon):=p\,\delta^{2p-2}m_{0}^{-p}\bigl(\Psi_{0}+\varepsilon^{-(N+\alpha)}\Psi_{\mathrm{c},\varepsilon}\bigr).
		\end{equation}
		By \textup{(H3)}, $q>2$; hence $L_{\lambda}(0+)=0$ and $L_{\lambda}$ is continuous and strictly increasing on $(0,\varepsilon_{0})$. Put $C_{0}:=p\delta^{2p-2}m_{0}^{-p}\Psi_{0}$ and fix $\varepsilon_{1}\in(0,\varepsilon_{0}]$ with $C_{1}\varepsilon_{1}^{N-\alpha}\le\Psi_{0}$, so that $C_{0}\le C(\varepsilon)\le2C_{0}$ on $(0,\varepsilon_{1}]$. Then for every
		\[
		\lambda\ \ge\ \lambda_{0}:=\max\bigl\{1,\ 2C_{0}/\varepsilon_{1}^{q}\bigr\}
		\]
		one has $L_{\lambda}(\varepsilon_{1})\ge2C_{0}\ge C(\varepsilon_{1})$ and $L_{\lambda}(0+)=0<C_{0}$, so there is $\varepsilon_{\lambda}\in(0,\varepsilon_{1})$ with $L_{\lambda}(\varepsilon_{\lambda})=C(\varepsilon_{\lambda})$; the corresponding $w_{\lambda}:=A(\varepsilon_{\lambda})\bigl(\varphi_{+}^{\varepsilon_{\lambda}}-\varphi_{-}^{\varepsilon_{\lambda}}\bigr)$ lies in $\Nnod_{\lambda,\delta}$ and satisfies $\nrm{w_{\lambda}^{\pm}}_{2}=\delta$.

		\emph{Step 2 (the scale blows up).} Put $x_{\lambda}:=\lambda\varepsilon_{\lambda}^{2}$. Since $C_{0}\le L_{\lambda}(\varepsilon_{\lambda})\le2C_{0}$ and $ac_{0}+\lambda\varepsilon_{\lambda}^{2}\ge\lambda\varepsilon_{\lambda}^{2}$ give $\lambda\varepsilon_{\lambda}^{q}\le2C_{0}$, one has $\varepsilon_{\lambda}^{2}\le(2C_{0}/\lambda)^{2/q}$ and hence
		\[
		x_{\lambda}\ =\ \lambda\varepsilon_{\lambda}^{2}\ \le\ (2C_{0})^{2/q}\,\lambda^{\frac{q-2}{q}} .
		\]
		Conversely, if $x_{\lambda}\le M_{1}$ for some $M_{1}>0$, then $L_{\lambda}(\varepsilon_{\lambda})\le\lambda^{-\frac{q-2}{2}}M_{1}^{\frac{q-2}{2}}(ac_{0}+M_{1})\to0$ as $\lambda\to\infty$ since $q>2$, contradicting $L_{\lambda}(\varepsilon_{\lambda})\ge C_{0}$ for large $\lambda$; hence $x_{\lambda}\to\infty$.

		\emph{Step 3 (upper bound for the level).} On $\Nnod_{\lambda}$ with $b=0$, \eqref{eq:coeff} reads $J_{\lambda}(u)=\frac{p-1}{2p}\bigl(a\tau(u)+\lambda\nrm{u}_{2}^{2}\bigr)$. Since $\tau(w_{\lambda})=2\tau(w_{\lambda}^{+})$ and $\nrm{w_{\lambda}}_{2}^{2}=2\delta^{2}$,
		\[
		\Jdelta(\lambda)\ \le\ J_{\lambda}(w_{\lambda})
		=\frac{p-1}{p}\bigl(a\tau(w_{\lambda}^{+})+\lambda\delta^{2}\bigr),
		\qquad
		a\tau(w_{\lambda}^{+})=aA(\varepsilon_{\lambda})^{2}\varepsilon_{\lambda}^{N-2}\tau_{0}=\frac{a\delta^{2}c_{0}}{\varepsilon_{\lambda}^{2}}=\frac{a\delta^{2}c_{0}\lambda}{x_{\lambda}},
		\]
		that is,
		\begin{equation}\label{eq:masslimup}
			\Jdelta(\lambda)\ \le\ \frac{p-1}{p}\,\delta^{2}\lambda\Bigl(1+\frac{ac_{0}}{x_{\lambda}}\Bigr),
			\qquad \lambda\ge\lambda_{0}.
		\end{equation}

		\emph{Step 4 (conclusion).} Increasing $\lambda_{0}$ if necessary, assume $K_{\lambda,\delta}\ne\varnothing$ for every $\lambda\ge\lambda_{0}$. Let $u\in K_{\lambda,\delta}$. Since $u\in\Nnod_{\lambda,\delta}$, $\nrm{u^{\pm}}_{2}\ge\delta$, hence $\nrm{u}_{2}^{2}\ge2\delta^{2}$; on the other hand $\frac{p-1}{2p}\lambda\nrm{u}_{2}^{2}\le J_{\lambda}(u)=\Jdelta(\lambda)$, and \eqref{eq:masslimup} yields
		\[
		2\delta^{2}\ \le\ \nrm{u}_{2}^{2}\ \le\ 2\delta^{2}\Bigl(1+\frac{ac_{0}}{x_{\lambda}}\Bigr)
		\qquad\text{for every }u\in K_{\lambda,\delta},\ \lambda\ge\lambda_{0}.
		\]
		Since $x_{\lambda}\to\infty$, this proves \eqref{eq:masslim}.
	\end{proof}

	\begin{corollary}[Boundedness of the mass for \texorpdfstring{$b=0$}{b=0}]\label{cor:massbound}
		Assume \textup{(H1)--(H3)} with $M\equiv a$, fix $v\in H^{1}_{0}(\Omega)$ with $v^{\pm}\not\equiv0$ and $\delta\in(0,\min\{\underline{\delta}(v),\underline{\delta}^{-}(v)\}]$, and assume \textup{(TI)}$_{\lambda,\delta}$ for every $\lambda>\lambda_{*}$. Then for every $\lambda\in(\lambda_{*},0]$ and every $u\in K_{\lambda,\delta}$,
		\begin{equation}\label{eq:massbound}
			\nrm{u}_{2}^{2}\ \le\ \Bigl(\frac{2p\,\Jdelta(0)}{(p-1)(2R_{\Omega})^{\alpha-N}\abs{\Omega}^{2-p}}\Bigr)^{1/p}.
		\end{equation}
		The bound is sharpest for the choice \(2R_{\Omega}=\operatorname{diam}\Omega\). If moreover the mass is single-valued on \(K_{\lambda,\delta}\) for every \(\lambda>\lambda_{*}\), then $m_{\delta}$ is bounded on $(\lambda_{*},\infty)$, and $\mathfrak{M}_{\delta}=m_{\delta}((\lambda_{*},\infty))$ is a bounded interval with lower end $2\delta^{2}$ and upper end $M_{\delta}:=\sup_{\lambda>\lambda_{*}}m_{\delta}(\lambda)\ge m_{\delta}(0)>2\delta^{2}$; in particular $\mathfrak{M}_{\delta}\supset(2\delta^{2},m_{\delta}(0)]$.
	\end{corollary}

	\begin{proof}
		Since $M\equiv a$, \textup{(H4)} is automatic and the $b$-term in \eqref{eq:coer2} vanishes, so Lemma \ref{lem:T1} applies under \textup{(H1)--(H3)}; the truncation is non-empty by Proposition \ref{prop:quant} and Corollary \ref{cor:negs}, and \textup{(ND)}$_{\lambda,\delta}$ is automatic by Corollary \ref{cor:balance}. Hence $K_{\lambda,\delta}$ is non-empty for every $\lambda>\lambda_{*}$. By Lemma \ref{lem:danskin}, $\bigl(\Jdelta\bigr)'_{+}(\lambda)=\frac12\min_{u\in K_{\lambda,\delta}}\nrm{u}_{2}^{2}$ and $\bigl(\Jdelta\bigr)'_{-}(\lambda)=\frac12\max_{u\in K_{\lambda,\delta}}\nrm{u}_{2}^{2}$, and both are at least $\delta^{2}$ for every $\lambda>\lambda_{*}$, because $\nrm{u^{\pm}}_{2}\ge\delta$ on $\Nnod_{\lambda,\delta}$; hence $\Jdelta$ is strictly increasing and $\Jdelta(\lambda)\le\Jdelta(0)$ for $\lambda\in(\lambda_{*},0]$. Adding the two identities in \eqref{eq:cond2} gives $a\tau(u)+\lambda\nrm{u}_{2}^{2}=p\Psi(u)$ and hence $J_{\lambda}(u)=\frac{p-1}{2}\Psi(u)$ for every $\lambda\in\R$; by Lemma \ref{lem:unif}, $\Psi(u)\ge\frac1p(2R_{\Omega})^{\alpha-N}\abs{\Omega}^{2-p}\nrm{u}_{2}^{2p}$. Every $u\in K_{\lambda,\delta}$ with $\lambda\in(\lambda_{*},0]$ therefore satisfies
		\[
			\frac{p-1}{2p}(2R_{\Omega})^{\alpha-N}\abs{\Omega}^{2-p}\nrm{u}_{2}^{2p}
			\ \le\ J_{\lambda}(u)=\Jdelta(\lambda)\ \le\ \Jdelta(0),
		\]
		which is \eqref{eq:massbound}. If the mass is single-valued, then $m_{\delta}=2\bigl(\Jdelta\bigr)'$ is continuous on $(\lambda_{*},\infty)$ and tends to $2\delta^{2}$ as $\lambda\to\infty$ (Corollary \ref{cor:massfull} and Proposition \ref{prop:masslim}), hence is bounded on $[0,\infty)$ as well; together with \eqref{eq:massbound} this bounds $m_{\delta}$ on $(\lambda_{*},\infty)$, and $\mathfrak{M}_{\delta}=m_{\delta}((\lambda_{*},\infty))$ has lower end $\inf\mathfrak{M}_{\delta}=2\delta^{2}$ by Proposition \ref{prop:masslim}. Finally, since $0>\lambda_{*}$, \textup{(TI)}$_{0,\delta}$ applies: there is $\eta_{0}>0$ with $\nrm{u^{\pm}}_{2}\ge\delta+\eta_{0}$ for every $u\in X_{0,\delta}\supset K_{0,\delta}$, so $m_{\delta}(0)\ge2(\delta+\eta_{0})^{2}>2\delta^{2}$ and hence the upper end $M_{\delta}$ satisfies $M_{\delta}\ge m_{\delta}(0)>2\delta^{2}$.
	\end{proof}

	\begin{remark}[The Kirchhoff case]\label{rem:masslimb}
		Assume \textup{(H1)--(H4)}; the large-$\lambda$ assertions below are conditional on \(K_{\lambda,\delta}\ne\varnothing\) for all sufficiently large $\lambda$.
		(a) Let $b>0$ and $q>2(\kappa+1)$. The argument of Proposition \ref{prop:masslim} applies with one extra positive term in \eqref{eq:rod}: the left-hand side becomes $ac_{0}\varepsilon^{q-2}+b\,2^{\kappa}\delta^{2\kappa}c_{0}^{\kappa+1}\varepsilon^{q-2\kappa-2}+\lambda\varepsilon^{q}$, and the middle term tends to $0$ as $\varepsilon\to0$. Thus the same construction, with the same $\lambda_{0}$ and the same interval $(0,\varepsilon_{1})$, still yields a root $\varepsilon_{\lambda}\in(0,\varepsilon_{1})$ of the Nehari equation (the root may differ from the one at $b=0$). By \eqref{eq:coeff} the level gains the term $b\,2^{\kappa}\bigl(\frac1{\kappa+1}-\frac1p\bigr)\tau(w_{\lambda}^{+})^{\kappa+1}=o(\delta^{2}\lambda)$ --- because the middle term of \eqref{eq:rod} is $o(1)$ and $\lambda\varepsilon_{\lambda}^{q}\ge C_{0}/2$ --- so \eqref{eq:masslim} holds verbatim.
		(b) At the boundary $q=2(\kappa+1)$ the middle term is the constant $b\,2^{\kappa}\delta^{2\kappa}c_{0}^{\kappa+1}$, and a test point of mass exactly $2\delta^{2}$ need not exist. Leaving the squared mass $m_{\mathrm{bump}}\ge\delta^{2}$ of each of the two bumps free, the same computation yields, for $m_{\mathrm{bump}}:=\max\bigl\{\delta^{2},\,2(B_{0}/C_{\mathrm{b}})^{1/(p-1-\kappa)}\bigr\}$ with $B_{0}:=b\,2^{\kappa}c_{0}^{\kappa+1}$ and $C_{\mathrm{b}}:=p\Psi_{0}m_{0}^{-p}$, a solution $\varepsilon\in(0,\varepsilon_{1})$ of the Nehari equation for all large $\lambda$; then $\Jdelta(\lambda)=O(\lambda)$ by \eqref{eq:coeff}, so $\nrm{u}_{2}^{2}\le C$ on $K_{\lambda,\delta}$ --- that is, every choice $u_{\lambda}\in K_{\lambda,\delta}$ satisfies $\nrm{u_{\lambda}}_{2}^{2}\le C$, equivalently $m_{\delta}^{+}(\lambda)\le C$.
	\end{remark}

	\subsection{The end \texorpdfstring{$\lambda\to\infty$}{lambda to infinity} on star-shaped domains}

	At large frequency the inactivity condition \eqref{eq:TI} can be decided when $\Omega$ is star-shaped: the Pohozaev identity below turns the flux of a solution into a lower bound for its gradient energy, while the squeeze behind Proposition \ref{prop:masslim} makes that energy small.

	\begin{lemma}[Pohozaev identity]\label{lem:pohozaev}
		Assume \textup{(H1)--(H3)}, $M\equiv a$ ($b=0$), and let $u$ be a weak solution of \eqref{eq:eq}. Then $u\in W^{2,\sigma}(\Omega)\cap H^{1}_{0}(\Omega)\cap C^{1,\beta_0}(\overline\Omega)\cap C^{2,\beta_0}_{\mathrm{loc}}(\Omega)$ for every finite $\sigma<\infty$ and some $\beta_0\in(0,\min\{\alpha,1\})$, and, for every $x_{0}\in\R^{N}$,
		\begin{equation}\label{eq:pohozaev}
			\oint_{\partial\Omega}(x-x_{0})\cdot\nu\,|\partial_{\nu}u|^{2}\,dS
			=\frac1{ap}\Bigl[a\tau(u)(2p-q)-\lambda q\,\nrm{u}_{2}^{2}\Bigr].
		\end{equation}
	\end{lemma}

	\begin{proof}
		By Proposition \ref{prop:reg} and the smoothness of $\partial\Omega$, $u\in W^{2,\sigma}(\Omega)\cap H^{1}_{0}(\Omega)\cap C^{1}(\overline\Omega)$ for every finite $\sigma$, and since $u=0$ on $\partial\Omega$, one has $\abs{\nabla u}=\abs{\partial_{\nu}u}$ there. Put $X:=x-x_{0}$ and $f:=|u|^{p}$, so that $\operatorname{div}X=N$. Although $X\cdot\nabla u\notin H^{1}_{0}(\Omega)$ in general, it belongs to $W^{1,\sigma}(\Omega)$ and has boundary trace $(X\cdot\nu)\partial_{\nu}u$; the $W^{2,\sigma}$ regularity therefore allows us to multiply the strong form of \eqref{eq:eq} by $X\cdot\nabla u$ and integrate by parts, retaining this boundary term. For the first term, integrating by parts and using $\abs{\nabla u}=\abs{\partial_{\nu}u}$ on $\partial\Omega$,
		\[
			\int_{\Omega}(-a\Delta u)\,X\cdot\nabla u
			=-\frac{a}{2}\oint_{\partial\Omega}(X\cdot\nu)\abs{\partial_{\nu}u}^{2}\,dS-\frac{a(N-2)}{2}\tau(u),
		\]
		for the second, $\lambda\int_{\Omega}u\,X\cdot\nabla u=-\frac{\lambda N}{2}\nrm{u}_{2}^{2}$, and for the third, with $\phi(x,y):=\abs{x-y}^{\alpha-N}$, symmetrizing in $(x,y)$, using that the symmetrized first-order singularity cancels so that the combined vector field is locally integrable with distributional divergence $(N+\alpha)\phi$, and integrating by parts (no boundary terms, since $f=0$ on $\partial\Omega$),
		\[
			\int_{\Omega}\bigl(\Ialpha*f\bigr)\abs{u}^{p-2}u\,X\cdot\nabla u
			=\frac1{2p}\iint\phi\,(X(x)\cdot\nabla_{x}+X(y)\cdot\nabla_{y})\bigl(f(x)f(y)\bigr)
			=-\frac{N+\alpha}{2}\Psi(u),
		\]
		because $\operatorname{div}_{x}X=\operatorname{div}_{y}X=N$ and $(X(x)\cdot\nabla_{x}+X(y)\cdot\nabla_{y})\phi=(x-y)\cdot\nabla_{x}\phi=(\alpha-N)\phi$. Inserted into the tested equation, this gives
		\[
			-\frac a2\oint_{\partial\Omega}(X\cdot\nu)\abs{\partial_{\nu}u}^{2}dS
			-\frac{a(N-2)}{2}\tau(u)-\frac{\lambda N}{2}\nrm{u}_{2}^{2}+\frac{N+\alpha}{2}\Psi(u)=0 .
		\]
		Using the Nehari identity $p\Psi(u)=a\tau(u)+\lambda\nrm{u}_{2}^{2}$ and $q=Np-N-\alpha$, the coefficients simplify as
		\[
			-a(N-2)+\frac{a(N+\alpha)}{p}=a\,\frac{2p-q}{p},\qquad
			-\lambda N+\frac{\lambda(N+\alpha)}{p}=-\frac{\lambda q}{p},
		\]
		so that \eqref{eq:pohozaev} follows.
	\end{proof}

	\begin{proposition}[Nonexistence at large frequency on star-shaped domains]\label{prop:star}
		Assume \textup{(H1)--(H3)}, $M\equiv a$ ($b=0$), and let $\Omega$ be star-shaped with respect to some $x_{0}\in\R^{N}$, i.e.\ $(x-x_{0})\cdot\nu\ge0$ on $\partial\Omega$. Then for every $\delta>0$ there is $\lambda_{1}=\lambda_{1}(\delta)>0$ such that for every $\lambda\ge\lambda_{1}$, $X_{\lambda,\delta}$ contains no weak solution of \eqref{eq:eq}.
	\end{proposition}

	\begin{proof}
		\emph{Step 1 (squeeze of the sublevel set).} Let $\delta>0$ and $\lambda\ge\lambda_{0}$, with $\lambda_{0}$ as in Step 1 of the proof of Proposition \ref{prop:masslim}; then the test point $w_{\lambda}\in\Nnod_{\lambda,\delta}$ with $\nrm{w_{\lambda}^{\pm}}_{2}=\delta$ exists, and Step 3 of that proof gives
		\[
			J_{\lambda}(w_{\lambda})=\frac{p-1}{p}\delta^{2}\lambda\Bigl(1+\frac{ac_{0}}{x_{\lambda}}\Bigr),
			\qquad
			\Jdelta(\lambda)\le J_{\lambda}(w_{\lambda}).
		\]
		For $u\in X_{\lambda,\delta}$ one has $J_{\lambda}(u)\le\Jdelta(\lambda)+1\le J_{\lambda}(w_{\lambda})+1$, and on $\Nnod_{\lambda}$ with $b=0$ the identity \eqref{eq:coeff} reads $J_{\lambda}(u)=\frac{p-1}{2p}\bigl(a\tau(u)+\lambda\nrm{u}_{2}^{2}\bigr)$; hence
		\begin{equation}\label{eq:squeeze}
			a\tau(u)+\lambda\nrm{u}_{2}^{2}\ \le\ 2\delta^{2}\lambda\bigl(1+ac_{0}/x_{\lambda}\bigr)+\frac{2p}{p-1}
			\qquad\text{for every }u\in X_{\lambda,\delta}.
		\end{equation}
		Since $\nrm{u^{\pm}}_{2}\ge\delta$ on $X_{\lambda,\delta}$, one has $\nrm{u}_{2}^{2}\ge2\delta^{2}$; using $\lambda\nrm{u}_{2}^{2}\ge2\delta^{2}\lambda$ to cancel the term $2\delta^{2}\lambda$ on the right-hand side of \eqref{eq:squeeze} yields
		\begin{equation}\label{eq:squeezetau}
			a\tau(u)\ \le\ \frac{2ac_{0}\delta^{2}\lambda}{x_{\lambda}}+\frac{2p}{p-1}=:\chi(\lambda)\,\lambda,
			\qquad
			\chi(\lambda)\to0\quad(\lambda\to\infty),
		\end{equation}
		because $x_{\lambda}\to\infty$ by Step 2 of the proof of Proposition \ref{prop:masslim}.

		\emph{Step 2 (Pohozaev lower bound at a solution).} Let $u\in X_{\lambda,\delta}$ be a weak solution. By Lemma \ref{lem:pohozaev} and the star-shapedness of $\Omega$ with respect to $x_{0}$, the left-hand side of \eqref{eq:pohozaev} is $\ge0$, so $a\tau(u)(2p-q)\ge\lambda q\nrm{u}_{2}^{2}$. By \textup{(H3)}, $2p-q=N+\alpha-p(N-2)>0$; hence, with $c_{q}:=q/(2p-q)>0$ and $\nrm{u}_{2}^{2}\ge2\delta^{2}$,
		\begin{equation}\label{eq:starx}
			a\tau(u)\ \ge\ c_{q}\lambda\nrm{u}_{2}^{2}\ \ge\ 2c_{q}\delta^{2}\lambda .
		\end{equation}

		\emph{Step 3 (conclusion).} Choose $\lambda_{1}\ge\lambda_{0}$ so large that $\chi(\lambda)<2c_{q}\delta^{2}$ for $\lambda\ge\lambda_{1}$. Then \eqref{eq:squeezetau} and \eqref{eq:starx} are incompatible, which proves the claim.
	\end{proof}

		\begin{remark}[General domains: flux identities and the remaining estimate]\label{rem:flux}
		(a) \emph{Flux identities.} Let $\Omega$ be an arbitrary bounded smooth domain, $M\equiv a$, and let $u$ be a weak solution of \eqref{eq:eq}. By Proposition \ref{prop:reg} and the smoothness of $\partial\Omega$, the test functions below are admissible in the same sense as in the proof of Lemma \ref{lem:pohozaev}: the strong form is multiplied by $\partial_{k}u$ or $x_{i}\partial_{j}u$, and the resulting boundary traces are retained. Testing \eqref{eq:eq} with $\partial_{k}u$ gives $\oint_{\partial\Omega}\nu_{k}\abs{\partial_{\nu}u}^{2}\,dS=0$, and testing with $x_{i}\partial_{j}u$ gives, with $f:=|u|^{p}$, $\Pi_{ij}:=\int_{\partial\Omega}x_{i}\nu_{j}\abs{\partial_{\nu}u}^{2}\,dS$ and $T_{ij}:=\iint f(x)f(y)(x_{i}-y_{i})(x_{j}-y_{j})\abs{x-y}^{\alpha-N-2}$,
		\begin{equation}\label{eq:tensor}
			a\int_{\Omega}\partial_{i}u\,\partial_{j}u-\frac a2\delta_{ij}\tau(u)-\frac\lambda2\delta_{ij}\nrm{u}_{2}^{2}
			-\frac a2\Pi_{ij}+\delta_{ij}\Psi(u)-\frac{N-\alpha}{2p}T_{ij}=0 .
		\end{equation}
		The antisymmetric part of \eqref{eq:tensor} shows that $\Pi$ is symmetric, and its trace equals the left-hand side of \eqref{eq:pohozaev} at $x_{0}=0$ (by the zero net flux just obtained, this is independent of $x_{0}$), hence the right-hand side as well. Thus $d\mu:=\abs{\partial_{\nu}u}^{2}dS$ on $\partial\Omega$ has zero net flux $\int\nu\,d\mu=0$, symmetric moment tensor $\Pi$, and trace given by \eqref{eq:pohozaev}; for $u\in X_{\lambda,\delta}$ this trace is negative once $\chi(\lambda)(2p-q)<2q\delta^{2}$. These constraints allow non-star-shaped domains: on an annulus $\{a_{0}<\abs{x}<1\}$ with $d\mu$ carried uniformly by the inner sphere $\abs{x}=a_{0}$, one has $\int\nu\,d\mu=0$, $\Pi=-\frac{a_{0}}{N}\bigl(\int_{\partial\Omega}d\mu\bigr)I$ and $\operatorname{tr}\Pi<0$. Hence the Pohozaev identities alone cannot extend Proposition \ref{prop:star} to general $\Omega$, and the general-domain statement may be false.

		(b) \emph{Reduction.} Suppose $u\in X_{\lambda,\delta}$ is a weak solution and $\lambda$ is so large that $\chi(\lambda)(2p-q)<2q\delta^{2}$. Choose $x_{0}\in\overline{\Omega}$. Since the numerator $\lambda q\nrm{u}_{2}^{2}-a\tau(u)(2p-q)$ is then positive by \eqref{eq:squeezetau} and $\nrm{u}_{2}^{2}\ge2\delta^{2}$, \eqref{eq:pohozaev} yields
		\[
			\oint_{\partial\Omega}\abs{\partial_{\nu}u}^{2}\,dS
			\ \ge\ \frac{1}{\operatorname{diam}\Omega}\Bigl|\oint_{\partial\Omega}(x-x_{0})\cdot\nu\,\abs{\partial_{\nu}u}^{2}dS\Bigr|
			=\frac{\lambda q\nrm{u}_{2}^{2}-a\tau(u)(2p-q)}{ap\operatorname{diam}\Omega},
		\]
		and by \eqref{eq:squeeze} and \eqref{eq:squeezetau} the last member is $\frac{2q\delta^{2}}{ap\operatorname{diam}\Omega}\,\lambda\,(1+o(1))$. The trace inequality
		\[
			\oint_{\partial\Omega}\abs{\partial_{\nu}u}^{2}dS\le C\nrm{u}_{H^{1}(\Omega)}\nrm{u}_{H^{2}(\Omega)}\le C\nrm{u}_{H^{1}}\nrm{\Delta u}_{2}
		\]
		together with \eqref{eq:squeeze}--\eqref{eq:squeezetau} gives $\nrm{u}_{H^{1}}\le C\delta\lambda^{1/q}$ once $x_{\lambda}:=\lambda\varepsilon_{\lambda}^{2}\ge c\lambda^{(q-2)/q}$; for the root $\varepsilon_{\lambda}$ of \eqref{eq:rod} in the proof of Proposition \ref{prop:masslim}, the bound $L_{\lambda}(\varepsilon_{\lambda})=\varepsilon_{\lambda}^{q-2}ac_{0}+\lambda\varepsilon_{\lambda}^{q}\in[C_{0},2C_{0}]$ and the alternative $\varepsilon_{\lambda}^{q-2}ac_{0}\ge C_{0}/2$ or $\lambda\varepsilon_{\lambda}^{q}\ge C_{0}/2$ indeed imply $x_{\lambda}\ge c\lambda^{(q-2)/q}$. Thus every such solution satisfies $\nrm{\Delta u}_{2}\ge c\delta\lambda^{1-1/q}$.

		Put $\mathcal Q(u):=(\Ialpha*|u|^{p})|u|^{p-2}u$. Since $\nrm{\lambda u-\mathcal Q(u)}_{2}^{2}=\int_{\Omega}\abs{\mathcal Q(u)}^{2}-\lambda^{2}\nrm{u}_{2}^{2}-2a\lambda\tau(u)$ by the Nehari identity $p\Psi(u)=a\tau(u)+\lambda\nrm{u}_{2}^{2}$, a matching upper bound
		\begin{equation}\label{eq:missing}
			\int_{\Omega}\abs{\mathcal Q(u)}^{2}\ \le\ \lambda^{2}\nrm{u}_{2}^{2}+2a\lambda\tau(u)+o\bigl(\lambda^{2-2/q}\bigr)
		\end{equation}
		would give $\nrm{\Delta u}_{2}=o(\lambda^{1-1/q})$, hence $\oint_{\partial\Omega}\abs{\partial_{\nu}u}^{2}dS=o(\lambda)$, contradicting the lower bound.
	\end{remark}

	\subsection{The conclusions for \texorpdfstring{$b=0$}{b=0}} Theorem \ref{thm:interval} is proved here, valid for any modulus; at $b=0$ its hypothesis \eqref{eq:NDminus} is automatic, and Corollary \ref{cor:bfull} records the corresponding interval.

	\begin{proof}[Proof of Theorem \ref{thm:interval}]
		Non-emptiness for every $\lambda>\lambda_{*}$ is Corollary \ref{cor:negs}\textup{(2)}. Part (1) is Lemma \ref{lem:danskin}, together with the compactness of $K_{\lambda,\delta}$ from Lemma \ref{lem:T1}; parts (2) and (3) are Proposition \ref{prop:interval}.
	\end{proof}

			\begin{proof}[Proof of Corollary \ref{cor:bfull}]
		(1) Corollary \ref{cor:balance} supplies \textup{(ND)}$_{\lambda,\delta}$ automatically, so Theorem \ref{thm:exist} applies for every $\delta<\hat\delta(\lambda;v)$ and gives the required sign-changing solution with $J_{\lambda}(u)=\Jdelta(\lambda)$ and the stated regularity.

		(2) Choose a slightly larger compact interval $\widetilde K=[\lambda_{-},\lambda_{+}]\subset(\lambda_{*},\infty)$ containing $K$ in its interior; all assertions being local in $\lambda$, we work on $\widetilde K$ and restrict the mass argument to $K$ at the end. On $\widetilde K$, $\lambda\mapsto R(\lambda)$ is continuous and positive, and any point $u_{0}(\lambda)$ as constructed in the proof of Proposition \ref{prop:quant} (extended to $\lambda<0$ as in the proof of Corollary \ref{cor:negs}) satisfies $\Jdelta(\lambda)\le J_{\lambda}(u_{0}(\lambda))$ for $\delta\le\min\{\underline{\delta}(v),\underline{\delta}^{-}(v)\}$; such points are of the form $u_{s,t}$ with $(s,t)\in[0,R(\lambda)]^{2}$, so $J_{\lambda}(u_{0}(\lambda))$ is bounded uniformly on $\widetilde K$ for any choice. Set $C_{\widetilde K}:=1+\sup_{\lambda\in\widetilde K}J_{\lambda}(u_{0}(\lambda))<\infty$ and $\mathcal T_{\widetilde K}:=C_{\widetilde K}/\gamma_{0}(\lambda_{-})$. Every $u\in X_{\lambda,\delta}$ with $\lambda\in\widetilde K$ then satisfies
		\[
			\gamma_{0}(\lambda_{-})\,\tau(u)\ \le\ \gamma_{0}(\lambda)\,\tau(u)\ \le\ J_{\lambda}(u)\ \le\ \Jdelta(\lambda)+1\ \le\ C_{\widetilde K},
		\]
		hence $\tau(u)\le\mathcal T_{\widetilde K}$. Put $\rho_{\widetilde K}:=\min_{\lambda\in\widetilde K}\widehat{\rho}(\lambda,\mathcal T_{\widetilde K})>0$ and $\delta_{K}:=\min\{\underline{\delta}(v),\underline{\delta}^{-}(v),\sqrt{\rho_{\widetilde K}}\}$. By Lemma \ref{lem:rho0}, every $u\in\Nnod_{\lambda}$ with $\lambda\in\widetilde K$ and $\tau(u)\le\mathcal T_{\widetilde K}$ satisfies $\nrm{u^{\pm}}_{2}^{2}\ge\rho_{\widetilde K}$. Therefore, for $\delta<\delta_{K}$, such $u$ lie in $\Nnod_{\lambda,\delta}$ and every $u\in X_{\lambda,\delta}$ has $\nrm{u^{\pm}}_{2}\ge\sqrt{\rho_{\widetilde K}}=\delta+(\sqrt{\rho_{\widetilde K}}-\delta)$, which is \textup{(TI)}$_{\lambda,\delta}$ with gap $\eta_{\widetilde K}:=\sqrt{\rho_{\widetilde K}}-\delta>0$. A minimizing sequence for $j(\lambda)$ eventually satisfies $J_{\lambda}(u_{n})\le C_{\widetilde K}$, hence lies in $\Nnod_{\lambda,\delta}$; thus $\Jdelta(\lambda)=j(\lambda)$. The choice $\delta<\delta_{K}$ also meets the smallness requirement $\delta\le\delta_{*}(\lambda;v)$ of Lemma \ref{lem:T1} (for $\lambda<0$ by $\underline{\delta}^{-}(v)\le\delta_{*}(\lambda;v)$, Corollary \ref{cor:negs}); \textup{(ND)}$_{\lambda,\delta}$ is automatic by Corollary \ref{cor:balance}, so $K_{\lambda,\delta}\ne\varnothing$. Moreover $K_{\lambda,\delta}=K_{\lambda}$: the inclusion $K_{\lambda,\delta}\subset K_{\lambda}$ follows from $\Nnod_{\lambda,\delta}\subset\Nnod_{\lambda}$ and $\Jdelta=j$, while for $u\in K_{\lambda}$ one has $J_{\lambda}(u)=j(\lambda)=\Jdelta(\lambda)\le C_{\widetilde K}-1$, so $\tau(u)\le\mathcal T_{\widetilde K}$ and $u\in\Nnod_{\lambda,\delta}$, hence $u\in K_{\lambda,\delta}$. Every $u\in K_{\lambda,\delta}$ lies in the interior of the constraint and satisfies \textup{(ND)}$_{\lambda,\delta}$, so Lemma \ref{lem:manifold} gives $J_{\lambda}'(u)=0$; thus it is a sign-changing weak solution.

		Assume now that the mass is single-valued on every $K_{\lambda}$, $\lambda\in K$. By Lemma \ref{lem:danskin} and single-valuedness, the one-sided derivatives of $\Jdelta$ coincide on the interior of $\widetilde K$, so $\Jdelta$ is differentiable there with $\bigl(\Jdelta\bigr)'=\frac12m_{\delta}$. To see that $m_{\delta}$ is continuous on $K$, let $\lambda_{j}\to\lambda_{0}\in K$ and choose $u_{j}\in K_{\lambda_{j},\delta}$. The compactness argument in the proof of Corollary \ref{cor:massfull}, applied on $\widetilde K$ (with the uniform gap $\eta_{\widetilde K}$ and \textup{(ND)}$_{\lambda,\delta}$), yields a subsequence converging strongly to some $u\in K_{\lambda_{0},\delta}$; by single-valuedness at $\lambda_{0}$, $\nrm{u}_{2}^{2}=m_{\delta}(\lambda_{0})$, and applying this to every subsequence gives $m_{\delta}(\lambda_{j})\to m_{\delta}(\lambda_{0})$. Thus $m_{\delta}(K)$ is an interval (possibly degenerate), and every $c\in m_{\delta}(K)$ is $\nrm{u}_{2}^{2}$ for some $u\in K_{\lambda}$, $\lambda\in K$, i.e.\ for a sign-changing normalized solution.

		(3) This is Proposition \ref{prop:star}.
	\end{proof}

	\subsection{Exactness of the truncation below the checkable threshold}

	Write $j(\lambda):=\inf_{\Nnod_{\lambda}}J_{\lambda}$ and $K_{\lambda}:=\{u\in\Nnod_{\lambda}:\ J_{\lambda}(u)=j(\lambda)\}$ for the nodal level and minimizing set without truncation, and call a sign-changing solution $u$ of \eqref{eq:eq} a \emph{least-energy sign-changing solution} at frequency $\lambda$ if $J_{\lambda}(u)=j(\lambda)$. For $M\equiv a$ and below the checkable threshold $\hat\delta(\lambda;v)$ of \eqref{eq:deltas}, the truncation is a device without loss: it removes neither the least-energy solutions nor creates spurious ones.

	\begin{proposition}[Exactness of the truncation]\label{prop:exact}
		Assume \textup{(H1)--(H3)} with $M\equiv a$, let $\lambda>\lambda_{*}$, and fix $v$ with $v^{\pm}\not\equiv0$. Then:
		\begin{enumerate}
			\item for every $\delta>0$, if $u$ is a least-energy sign-changing solution at frequency $\lambda$, then $\tau(u)\le j(\lambda)/\gamma_{0}(\lambda)$ and $\nrm{u^{\pm}}_{2}^{2}\ge\widehat{\rho}(\lambda,j(\lambda)/\gamma_{0}(\lambda))>0$; hence, if $\delta^{2}<\widehat{\rho}(\lambda,j(\lambda)/\gamma_{0}(\lambda))$, then $u\in\Nnod_{\lambda,\delta}$, $\Jdelta(\lambda)=j(\lambda)$, and $u$ is a truncated ground state;
			\item let $\delta>0$ be such that $\Nnod_{\lambda,\delta}\ne\varnothing$ (equivalently $\Jdelta(\lambda)<\infty$; this holds e.g.\ for $\delta\le\delta_{*}(\lambda;v)$), and put $\mathcal T_{\delta}(\lambda):=(\Jdelta(\lambda)+1)/\gamma_{0}(\lambda)$; if $\delta^{2}<\widehat{\rho}(\lambda,\mathcal T_{\delta}(\lambda))$, then $\Jdelta(\lambda)=j(\lambda)$. If moreover $\delta<\hat\delta(\lambda;v)$ as in \eqref{eq:deltas}, then $K_{\lambda,\delta}=K_{\lambda}$: every truncated ground state is a least-energy sign-changing solution at frequency $\lambda$, and such solutions exist for every $\delta<\hat\delta(\lambda;v)$.
		\end{enumerate}
	\end{proposition}

	\begin{proof}
		(1) Recall $j(\lambda)>0$ by \eqref{eq:coer2} and \eqref{eq:gn}. A sign-changing solution of \eqref{eq:eq} belongs to $\Nnod_{\lambda}$, so \eqref{eq:coer2} gives $\gamma_{0}(\lambda)\tau(u)\le J_{\lambda}(u)=j(\lambda)$, and Lemma \ref{lem:rho0} gives the lower bound on $\nrm{u^{\pm}}_{2}^{2}$. If $\delta^{2}$ is below it, then $u\in\Nnod_{\lambda,\delta}$, so $j(\lambda)\le\Jdelta(\lambda)\le J_{\lambda}(u)=j(\lambda)$, and $u$ is a minimizer both on $\Nnod_{\lambda}$ and on $\Nnod_{\lambda,\delta}$.

		(2) Let $(u_{n})\subset\Nnod_{\lambda}$ be a minimizing sequence for $j(\lambda)$. Since $\Nnod_{\lambda,\delta}\subset\Nnod_{\lambda}$, one has $j(\lambda)\le\Jdelta(\lambda)$. For $n$ large, $J_{\lambda}(u_{n})\le j(\lambda)+1\le\Jdelta(\lambda)+1=\gamma_{0}(\lambda)\mathcal T_{\delta}(\lambda)$, so \eqref{eq:coer2} gives $\tau(u_{n})\le\mathcal T_{\delta}(\lambda)$; by the monotonicity of $\widehat{\rho}(\lambda,\cdot)$ from Lemma \ref{lem:rho0}, $\nrm{u_{n}^{\pm}}_{2}^{2}\ge\widehat{\rho}(\lambda,\mathcal T_{\delta}(\lambda))>\delta^{2}$, so $u_{n}\in\Nnod_{\lambda,\delta}$ eventually, and $\Jdelta(\lambda)\le\lim J_{\lambda}(u_{n})=j(\lambda)$. Thus $\Jdelta(\lambda)=j(\lambda)$.

		Let finally $\delta<\hat\delta(\lambda;v)$, so that $\delta^{2}<\widehat{\rho}(\lambda,\bar{\mathcal T}(\lambda))$. By $\delta<\hat\delta\le\delta_{*}$ and the construction of $u_{0}$ in the proof of Proposition \ref{prop:quant} (Step 2; for $\lambda<0$, Corollary \ref{cor:negs}\textup{(1)}), $u_{0}\in\Nnod_{\lambda,\delta}$, hence $\Jdelta(\lambda)\le J_{\lambda}(u_{0})$ and $\mathcal T_{\delta}(\lambda)\le\bar{\mathcal T}(\lambda)$; the monotonicity of $\widehat{\rho}(\lambda,\cdot)$ gives $\delta^{2}<\widehat{\rho}(\lambda,\mathcal T_{\delta}(\lambda))$ and hence $\Jdelta(\lambda)=j(\lambda)$. Let $u\in K_{\lambda,\delta}$; then $u\in X_{\lambda,\delta}$, where $\tau\le\bar{\mathcal T}(\lambda)$ by \eqref{eq:coer2}, so Lemma \ref{lem:rho0} gives $\nrm{u^{\pm}}_{2}^{2}\ge\widehat{\rho}(\lambda,\bar{\mathcal T}(\lambda))>\delta^{2}$: the constraint is inactive at $u$ and $u$ is a local minimizer of $J_{\lambda}$ on $\Nnod_{\lambda,\delta}$ with $\nrm{u^{\pm}}_{2}>\delta$. By Corollary \ref{cor:balance} the matrix $\mathcal M(u)$ is negative definite, so Lemma \ref{lem:manifold} gives $J_{\lambda}'(u)=0$. Thus $u$ is a sign-changing solution with $J_{\lambda}(u)=\Jdelta(\lambda)=j(\lambda)$.

		By $\delta<\hat\delta\le\delta_{*}$ and Corollary \ref{cor:balance}, Theorem \ref{thm:exist} applies and gives $K_{\lambda,\delta}\ne\varnothing$. Finally $K_{\lambda,\delta}=K_{\lambda}$: the inclusion $K_{\lambda,\delta}\subset K_{\lambda}$ has just been proved, while every $u\in K_{\lambda}$ is a sign-changing weak solution by Lemma \ref{lem:manifold} (its hypothesis is met by Corollary \ref{cor:balance}), and $j(\lambda)\le J_{\lambda}(u_{0})<J_{\lambda}(u_{0})+1$ gives $\delta^{2}<\widehat{\rho}(\lambda,\bar{\mathcal T}(\lambda))\le\widehat{\rho}(\lambda,j(\lambda)/\gamma_{0}(\lambda))$, so (1) yields $u\in K_{\lambda,\delta}$.
	\end{proof}

	\subsection{The case \texorpdfstring{$\lambda<0$}{lambda<0}}
	\begin{proposition}[Bounded below and mass escape at \texorpdfstring{$\lambda<0$}{lambda<0}]\label{prop:muneg}
		If $b>0$, then for every $\lambda\in\R$ and $u\in\Nnod_{\lambda}$,
		\begin{equation}\label{eq:lowerall}
			J_{\lambda}(u)\ \ge\ -C\,|\lambda|^{\frac{\kappa+1}{\kappa}},
		\end{equation}
		with $C=C(a,b,\lambda_{1},N,\alpha,p,\kappa,\Omega)$. If $b=0$, then $J_{\lambda}(u)=\frac{p-1}{2}\Psi(u)>0$ on $\Nnod_{\lambda}$ for \emph{every} $\lambda\in\R$.
		For $\lambda<0$ and $E\ge0$, every $u\in\Nnod_{\lambda}$ with $J_{\lambda}(u)\ge-E$ satisfies
		\begin{equation}\label{eq:escape2}
			\frac a2\Bigl(1-\frac1p\Bigr)\tau(u)+\frac b2\Bigl(\frac1{\kappa+1}-\frac1p\Bigr)\tau(u)^{\kappa+1}+E\ \ge\ \frac{|\lambda|}{2}\Bigl(1-\frac1p\Bigr)\nrm{u}_{2}^{2}.
		\end{equation}
	\end{proposition}

	\begin{proof}
		For $b>0$, by \eqref{eq:coeff} and Poincar\'e's inequality,
		\[
		J_{\lambda}(u)\ge \frac b2\Bigl(\frac1{\kappa+1}-\frac1p\Bigr)\tau^{\kappa+1}
		+\Bigl(1-\frac1p\Bigr)\Bigl(\frac a2-\frac{|\lambda|}{2\lambda_{1}}\Bigr)\tau
		\]
		\[
		\ge -c_\kappa
		\Bigl[\frac b2\Bigl(\frac1{\kappa+1}-\frac1p\Bigr)\Bigr]^{-\frac1\kappa}
		\Bigl(1-\frac1p\Bigr)^{\frac{\kappa+1}{\kappa}}
		\Bigl(\frac{|\lambda|}{2\lambda_{1}}-\frac a2\Bigr)_+^{\frac{\kappa+1}{\kappa}},
		\]
		which is \eqref{eq:lowerall}, with $c_\kappa$ depending only on $\kappa$ (and $1-\frac1p>0$ by \textup{(H4)}). For $b=0$, \eqref{eq:cond2} gives $a\tau+\lambda\nrm{u}_{2}^{2}=p\Psi(u)>0$, hence $J_{\lambda}(u)=\frac{p-1}{2}\Psi(u)>0$. Solving \eqref{eq:coeff} for the mass term gives
		\[
		\frac{|\lambda|}{2}\Bigl(1-\frac1p\Bigr)\nrm{u}_{2}^{2}
		=\frac a2\Bigl(1-\frac1p\Bigr)\tau
		+\frac b2\Bigl(\frac1{\kappa+1}-\frac1p\Bigr)\tau^{\kappa+1}-J_{\lambda}(u);
		\]
		bounding the two positive terms of the right-hand side and using $J_{\lambda}(u)\ge-E$ gives \eqref{eq:escape2}. Mass can escape only together with $\tau$: the two are of the same order only in the regime $b\tau\ll a$, where \eqref{eq:escape2} reads $m\lesssim|\lambda|^{-1}\tau$.
	\end{proof}

	\begin{proposition}[The nodal level for $M\equiv a$ below $\lambda_{*}$]\label{prop:b0below}
	Assume \textup{(H1)--(H3)} and $M\equiv a$, and let $\lambda_{2}(\Omega)$ be the second Dirichlet eigenvalue of $-\Delta$ on $H^{1}_{0}(\Omega)$. Put $\lambda_{**}:=-a\lambda_{2}(\Omega)<\lambda_{*}$. Then $\Nnod_{\lambda}\ne\varnothing$ for every $\lambda\in\R$, and
	\begin{enumerate}[label=\textup{(\roman*)},leftmargin=2.4em,itemsep=1pt]
	\item $j(\lambda)=0$ for every $\lambda\le\lambda_{**}$, the infimum not being attained; every sequence $(u_{n})\subset\Nnod_{\lambda}$ with $J_{\lambda}(u_{n})\to0$ satisfies $\nrm{u_{n}}_{2}\to0$ and $\tau(u_{n})\to0$;
	\item $j(\lambda)>0$ for every $\lambda\in(\lambda_{**},0)$.
	\end{enumerate}
	Together with \eqref{eq:coer2} and \eqref{eq:gn}, which give $j(\lambda)>0$ for $\lambda>\lambda_{*}$, this shows that for $M\equiv a$ one has $j(\lambda)=0$ if and only if $\lambda\le\lambda_{**}$.
	\end{proposition}

	\begin{proof}
	By \eqref{eq:coeff} with $b=0$ and \eqref{eq:cond2}, every $u\in\Nnod_{\lambda}$ satisfies $a\tau(u)+\lambda\nrm{u}_{2}^{2}=p\Psi(u)>0$, hence
	\[
	J_{\lambda}(u)=\frac{p-1}{2p}\bigl(a\tau(u)+\lambda\nrm{u}_{2}^{2}\bigr)=\frac{p-1}{2}\Psi(u)>0 .
	\]
	\emph{Non-emptiness.} Let $B_{1},B_{2}\subset\Omega$ be disjoint balls of radius $r$, let $w\in H^{1}_{0}(B_{1})$ be a fixed bump rescaled to radius $r$, and let $w'$ be its translate onto $B_{2}$. Since $\tau(w)\asymp r^{N-2}$ and $\nrm{w}_{2}^{2}\asymp r^{N}$ with $N\ge3$, we have $a\tau(w)+\lambda\nrm{w}_{2}^{2}>0$ for $r$ small. With $s>0$ defined by
	\[
	s^{2p-2}=\frac{a\tau(w)+\lambda\nrm{w}_{2}^{2}}{p\bigl(\Psi(w)+\Psi(w,w')\bigr)},
	\]
	the function $u:=s(w-w')$ satisfies $G_{+}(u)=G_{-}(u)=0$ by the symmetry of the two congruent disjoint bumps, so that $\Nnod_{\lambda}\ne\varnothing$.

	\emph{(i)} Let $\lambda\le\lambda_{**}$ and put $\rho:=|\lambda|/a\ge\lambda_{2}(\Omega)$. Let $\varphi_{2}$ be a second Dirichlet eigenfunction and let $\Omega_{\pm}$ be its nodal domains; then $\lambda_{1}(\Omega_{\pm})=\lambda_{2}(\Omega)$, because $\varphi_{2}|_{\Omega_{\pm}}$ is a Dirichlet eigenfunction of constant sign there. The Rayleigh quotient on $H^{1}_{0}(\Omega_{\pm})\setminus\{0\}$ is continuous on a connected set, attains there its minimum $\lambda_{1}(\Omega_{\pm})\le\rho$ and is unbounded, hence takes every value in $(\rho,\infty)$: choose $v_{n}^{\pm}\in H^{1}_{0}(\Omega_{\pm})$ with $\nrm{v_{n}^{\pm}}_{2}=1$ and $\tau(v_{n}^{\pm})=:\rho+\varepsilon_{n}$, $\varepsilon_{n}\downarrow0$, and put $A_{n}:=a\varepsilon_{n}>0$. On the closed quadrant put
	\[
	F_{n}(s,t):=J_{\lambda}(sv_{n}^{+}-tv_{n}^{-})
	=\frac{A_{n}}{2}(s^{2}+t^{2})-\frac12\Bigl(s^{2p}\Psi(v_{n}^{+})+t^{2p}\Psi(v_{n}^{-})+2s^{p}t^{p}\Psi_{\mathrm{c}}(v_{n}^{+},v_{n}^{-})\Bigr),
	\]
	where the cross term appears because the supports of $v_{n}^{\pm}$ are disjoint. Since $\Psi(v_{n}^{\pm})\ge (2R_{\Omega})^{\alpha-N}|\Omega|^{2-p}/p>0$ by Lemma \ref{lem:unif} and $A_{n}\to0$, $F_{n}\to-\infty$ along every ray. On the axes $F_{n}$ attains its maximum $\frac{p-1}{2p}A_{n}^{\frac{p}{p-1}}\bigl(p\Psi(v_{n}^{\pm})\bigr)^{-\frac{1}{p-1}}$ at $s_{\pm}:=\bigl(A_{n}/(p\Psi(v_{n}^{\pm}))\bigr)^{\frac{1}{2p-2}}$, and
	\[
	F_{n}(s_{+},t)-F_{n}(s_{+},0)=\frac{A_{n}}{2}t^{2}-\frac12t^{2p}\Psi(v_{n}^{-})-s_{+}^{p}t^{p}\Psi_{\mathrm{c}}(v_{n}^{+},v_{n}^{-})>0
	\]
	for small $t>0$, because $p>2$; exchanging $+$ and $-$ accordingly, the supremum of $F_{n}$ exceeds both axis maxima and is attained at an interior point $(s_{n},t_{n})$, $s_{n},t_{n}>0$. There $\partial_{s}F_{n}=\partial_{t}F_{n}=0$, that is $G_{\pm}(u_{n})=0$ for $u_{n}:=s_{n}v_{n}^{+}-t_{n}v_{n}^{-}\in\Nnod_{\lambda}$; moreover $A_{n}s_{n}^{2}=p\bigl(s_{n}^{2p}\Psi(v_{n}^{+})+s_{n}^{p}t_{n}^{p}\Psi_{\mathrm{c}}\bigr)\ge p\,s_{n}^{2p}\Psi(v_{n}^{+})$ gives $s_{n}^{2}\le C A_{n}^{\frac{1}{p-1}}$, and similarly for $t_{n}$. At the critical point $A_{n}(s_{n}^{2}+t_{n}^{2})=p\Psi(u_{n})$, whence
	\[
	J_{\lambda}(u_{n})=\frac{p-1}{2p}A_{n}\bigl(s_{n}^{2}+t_{n}^{2}\bigr)\ \le\ C A_{n}^{\frac{p}{p-1}}\ \longrightarrow\ 0 .
	\]
	Thus $j(\lambda)=0$, and the infimum is not attained since $J_{\lambda}>0$ on $\Nnod_{\lambda}$. If $J_{\lambda}(u_{n})\to0$ for $u_{n}\in\Nnod_{\lambda}$, then $\Psi(u_{n})=\frac{2}{p-1}J_{\lambda}(u_{n})\to0$, so $\nrm{u_{n}}_{2}\to0$ by the lower bound of Lemma \ref{lem:unif}, and then $a\tau(u_{n})=p\Psi(u_{n})+|\lambda|\nrm{u_{n}}_{2}^{2}\to0$.

	\emph{(ii)} Let $\lambda_{**}<\lambda<0$, so that $\rho<\lambda_{2}(\Omega)$, and let $(u_{n})\subset\Nnod_{\lambda}$ with $J_{\lambda}(u_{n})\to0$. Put
	\[
	Q_{n}^{\pm}:=a\tau(u_{n}^{\pm})+\lambda\nrm{u_{n}^{\pm}}_{2}^{2}=p\bigl(\Psi(u_{n}^{\pm})+\Psi_{\mathrm{c}}(u_{n})\bigr)\ \ge0 ;
	\]
	by the identity above $J_{\lambda}(u_{n})=\frac{p-1}{2p}\bigl(Q_{n}^{+}+Q_{n}^{-}\bigr)$, so $Q_{n}^{\pm}\to0$, and $Q_{n}^{+}>0$. The functions $u_{n}^{\pm}$ have disjoint supports and are both nonzero, and $\tau$ and $\nrm{\cdot}_{2}^{2}$ add on disjoint supports, so the Rayleigh quotient of every nonzero element of $\mathrm{span}\{u_{n}^{+},u_{n}^{-}\}$ is at most $\max\{\tau(u_{n}^{+})/\nrm{u_{n}^{+}}_{2}^{2},\,\tau(u_{n}^{-})/\nrm{u_{n}^{-}}_{2}^{2}\}$; by the min-max characterisation of $\lambda_{2}(\Omega)$ we may pass to a subsequence with $\tau(u_{n}^{+})/\nrm{u_{n}^{+}}_{2}^{2}\ge\lambda_{2}(\Omega)$. Then
	\[
	Q_{n}^{+}=a\tau(u_{n}^{+})-a\rho\nrm{u_{n}^{+}}_{2}^{2}\ \ge\ a(\lambda_{2}-\rho)\nrm{u_{n}^{+}}_{2}^{2}>0,
	\]
	hence $\nrm{u_{n}^{+}}_{2}^{2}\le C Q_{n}^{+}$ and $a\tau(u_{n}^{+})=Q_{n}^{+}+a\rho\nrm{u_{n}^{+}}_{2}^{2}\le C Q_{n}^{+}$, so that $\nrm{u_{n}^{+}}_{H^{1}}^{2}\le C Q_{n}^{+}$. By \eqref{eq:gn}, $\Psi(u_{n}^{+})\le C_{\star}\nrm{u_{n}^{+}}_{2}^{2\vartheta}\tau(u_{n}^{+})^{p-\vartheta}\le C(Q_{n}^{+})^{p}$, whereas $\Psi(u_{n}^{-})\le\Psi(u_{n})=\frac{2}{p-1}J_{\lambda}(u_{n})\to0$. Since $\Psi_{\mathrm{c}}\le\bigl(\Psi(u_{n}^{+})\Psi(u_{n}^{-})\bigr)^{1/2}$ by the Choquard Cauchy--Schwarz inequality, the identity $Q_{n}^{+}=p\bigl(\Psi(u_{n}^{+})+\Psi_{\mathrm{c}}\bigr)$ gives
	\[
	\frac{1}{p}\bigl(Q_{n}^{+}\bigr)^{1-\frac p2}\ \le\ C\bigl(Q_{n}^{+}\bigr)^{\frac p2}+C\,J_{\lambda}(u_{n})^{\frac12}\ \longrightarrow\ 0,
	\]
	which is impossible because $p>2$ and $Q_{n}^{+}\to0^{+}$. Hence $j(\lambda)>0$.

	Finally, for $\lambda>\lambda_{*}$ the coercivity \eqref{eq:coer2} and \eqref{eq:gn} give $\gamma_{0}(\lambda)\tau(u)\le J_{\lambda}(u)=\frac{p-1}{2}\Psi(u)\le C\tau(u)^{p}$ on $\Nnod_{\lambda}$, hence $\inf_{\Nnod_{\lambda}}\tau>0$ and $j(\lambda)>0$.
	\end{proof}

	\section{The Kirchhoff case}\label{sec:kirchhoff}

	Here $M(\tau)=a+b\tau^{\kappa}$ with $b>0$, and the scaling structure available for $M\equiv a$ is lost: along the amplitude scaling a third power $s^{2\kappa+2}$ enters $G_{\pm}(su)$, so that $s\mapsto s^{-2}G_{\pm}(su)$ is no longer monotone, the action approach of \cite{CDGS} is not available, and \eqref{eq:NDminus} is no longer automatic. Three devices compensate for this loss: the coercivity furnished by \textup{(H4)}, which is also what confines $p$ to the admissible window of \S\ref{sec:intro}; the closed truncation at level $\delta$, with the explicit thresholds of \S\ref{sec:nehariset}; and the odd-class reduction, in which the two Nehari conditions collapse into a single one. We collect them first, then the odd-class scaling and its unconditional mass interval, and the proof of the mass-positivity dichotomy and of the scaling of the lower endpoint, and close with the two main theorems for $b>0$.

	\noindent

	\textbf{Non-degeneracy in the literature.} For the Choquard equation non-degeneracy is known only for \emph{positive} solutions: \cite{HuangLiu} give their classification and non-degeneracy, \cite{ChoquardNondeg} prove uniqueness and non-degeneracy of the positive solutions, with radial Morse index one, \cite{DengLuo} prove uniqueness and non-degeneracy in the critical Kirchhoff case by spherical-harmonic decomposition, and \cite{FallWeth} develop a general theory for fractional semilinear equations. For \emph{sign-changing} solutions the Choquard literature stops at existence: \cite{GhimentiVanSchaftingen} minimise over the nodal Nehari set and leave the non-degeneracy of the linearisation open, and neither the fixed-frequency nor the normalized results \cite{ChenZhou2022,WangChang,YaoMu2017} address it. In the local case the linearised equation is an ordinary differential equation and the analysis of radial nodal solutions in annuli rests on that structure (zero counting, Morse index estimates; \cite{AmadoriGladialiGrossi}); nonlocally that structure is absent, and what replaces it are the checkable sufficient conditions of this section and Corollary \ref{cor:nondeg} (separation of the two sign regions), the automatic cases being Corollary \ref{cor:balance}, Proposition \ref{prop:ndregime} and Theorem \ref{thm:oddnotrunc}; throughout, non-degeneracy for the nodal problem refers to the matrix $\mathcal M(u)$ of \eqref{eq:matM2}, not to the linearisation.

	\subsection{Non-degeneracy criteria}
	\begin{corollary}[\texorpdfstring{$b>0$}{b>0}: a checkable sufficient condition]\label{cor:balanceb}
		Assume \textup{(H1)--(H4)}. Let $\lambda>\lambda_{*}$, let $u\in\Nnod_{\lambda}$ (so that both Nehari conditions hold), and suppose that
		\begin{equation}\label{eq:balanceb}
			2M'(\tau)\,\tau_{\pm}^{2}\ \le\ p(p-2)\,\Psi_{\mathrm{c}}\qquad\text{for both signs.}
		\end{equation}
		Then
		\begin{equation}
			\det\mathcal M(u)\ \ge\ p^{2}(p-2)(3p-2)\,\Psi_{\mathrm{c}}^{2}\ >\ 0 .
		\end{equation}
		Both diagonal entries are negative, so that $\mathcal M(u)$ is negative definite.
	\end{corollary}

	\begin{proof}
		Write $\mathcal M_{11}=-p\widetilde X$ with
		\[
		\widetilde X=2(p-1)\Psi(u^{+})+(p-2)\Psi_{\mathrm{c}}-\frac{2M'(\tau)\tau_{+}^{2}}{p},
		\]
		and similarly $\mathcal M_{22}=-p\widetilde Y$; this is the computation of Corollary \ref{cor:balance} with the
		Kirchhoff term retained. By \eqref{eq:balanceb}, $\frac{2M'\tau_{\pm}^{2}}{p}\le(p-2)\Psi_{\mathrm{c}}$, hence
		\[
		\widetilde X\ \ge\ 2(p-1)\Psi(u^{+}),\quad \widetilde Y\ \ge\ 2(p-1)\Psi(u^{-}).
		\]
		Moreover \eqref{eq:balanceb} gives, after summing the two inequalities and using $2\tau_{+}\tau_{-}\le\tau_{+}^{2}+\tau_{-}^{2}$,
		\[
		2M'(\tau)\tau_{+}\tau_{-}\ \le\ p(p-2)\Psi_{\mathrm{c}}\ <\ p^{2}\Psi_{\mathrm{c}},
		\]
		so that $p^{2}\Psi_{\mathrm{c}}-2M'\tau_{+}\tau_{-}>0$ and therefore
		\[
		\mathcal M_{12}^{2}=\bigl(2M'(\tau)\tau_{+}\tau_{-}-p^{2}\Psi_{\mathrm{c}}\bigr)^{2}\ \le\ p^{4}\Psi_{\mathrm{c}}^{2}.
		\]
		Combining these estimates with the Choquard Cauchy--Schwarz inequality
		$\Psi(u^{+})\Psi(u^{-})\ge\Psi_{\mathrm{c}}^{2}$,
		\[
		\det\mathcal M=p^{2}\widetilde X\widetilde Y-\mathcal M_{12}^{2}\ \ge\ 4p^{2}(p-1)^{2}\Psi(u^{+})\Psi(u^{-})-p^{4}\Psi_{\mathrm{c}}^{2}
		\ \ge\ p^{2}\bigl[4(p-1)^{2}-p^{2}\bigr]\Psi_{\mathrm{c}}^{2},
		\]
		and $4(p-1)^{2}-p^{2}=(p-2)(3p-2)>0$ because $p>2$.
	\end{proof}

	\begin{lemma}[Affine dependence on the overlap]\label{lem:afflower}
		Assume \textup{(H1)--(H4)}, let $\lambda>\lambda_{*}$ and $u\in\Nnod_{\lambda}$. Put $\tau_{\pm}:=\nrm{\nabla u^{\pm}}_{2}^{2}$, $k:=M'(\tau)$, $W_{\pm}:=M(\tau)\tau_{\pm}+\lambda\nrm{u^{\pm}}_{2}^{2}$, and set
		\[
		A_{\pm}:=\frac{W_{\pm}}{p},\quad\text{so that}\quad A_{\pm}-\Psi_{\mathrm{c}}=\Psi(u^{\pm})\ \text{by the Nehari conditions}.
		\]
		Then
		\begin{equation}\label{eq:afflower}
			\det\mathcal M(u)\ >\ 2pA_{+}A_{-}\Bigl\{p(p-1)(p-2)-2(p-1)k\Bigl(\frac{\tau_{+}^{2}}{A_{+}}+\frac{\tau_{-}^{2}}{A_{-}}\Bigr)+\frac{pk\tau^{2}}{A_{+}+A_{-}}\Bigr\}.
		\end{equation}
	\end{lemma}

	\begin{proof}
		Expanding \eqref{eq:detM} with $\mathsf{a}_{\pm}$ and $\eta$ as above gives
		\[
		\det\mathcal M=\mathsf{a}_{+}\mathsf{a}_{-}-\eta^{2}+p^{2}\Psi_{\mathrm{c}}\bigl(\mathsf{a}_{+}+\mathsf{a}_{-}+2\eta\bigr),
		\]
		because the two quadratic terms $p^{4}\Psi_{\mathrm{c}}^{2}$ cancel. Now $\mathsf{a}_{\pm}=2k\tau_{\pm}^{2}+2(1-p)pA_{\pm}$ and $\eta=2k\tau_{+}\tau_{-}$, hence
		\[
		\mathsf{a}_{+}\mathsf{a}_{-}-\eta^{2}=4p(p-1)\bigl[p(p-1)A_{+}A_{-}-k\bigl(\tau_{+}^{2}A_{-}+\tau_{-}^{2}A_{+}\bigr)\bigr],
		\]
		and $\mathsf{a}_{+}+\mathsf{a}_{-}+2\eta=2k\tau^{2}+2(1-p)p(A_{+}+A_{-})$.

		\emph{Sign of the slope.} Since $A_{+}+A_{-}=(W_{+}+W_{-})/p\ge M_{\lambda}\tau/p$ with $M_{\lambda}=a+b\tau^{\kappa}+\min\{\lambda,0\}/\lambda_{1}$, and since $k\tau^{2}=\kappa b\tau^{\kappa+1}$,
		\[
		k\tau^{2}=\kappa b\tau^{\kappa}\cdot\tau\ \le\ \kappa M_{\lambda}\tau\ <\ (p-1)M_{\lambda}\tau\ \le\ p(p-1)(A_{+}+A_{-}),
		\]
		where the second inequality is \textup{(H4)} together with $b\tau^{\kappa}<M_{\lambda}$ (strict, because $a+\min\{\lambda,0\}/\lambda_{1}>0$ for $\lambda>\lambda_{*}$ and $a>0$). Hence the coefficient of $\Psi_{\mathrm{c}}$ in this expansion is negative.

		\emph{Strict Choquard slack.} For fixed $\tau_{\pm}$ and $\nrm{u^{\pm}}_{2}$ the quantities $A_{\pm}$ are fixed, and the expansion above is an affine function of $\Psi_{\mathrm{c}}$ with negative slope. By the Choquard Cauchy--Schwarz inequality, $\Psi_{\mathrm{c}}^{2}\le\Psi(u^{+})\Psi(u^{-})=(A_{+}-\Psi_{\mathrm{c}})(A_{-}-\Psi_{\mathrm{c}})$, which is equivalent to $\Psi_{\mathrm{c}}\le A_{+}A_{-}/(A_{+}+A_{-})$, and equality forces $\abs{u^{+}}^{p}$ and $\abs{u^{-}}^{p}$ to be proportional, hence (the two supports being disjoint and both parts nonzero) is impossible. Therefore $\Psi_{\mathrm{c}}<A_{+}A_{-}/(A_{+}+A_{-})$ and $\det\mathcal M(u)>\det\mathcal M$ evaluated at $\Psi_{\mathrm{c}}=A_{+}A_{-}/(A_{+}+A_{-})$. Substituting this value in the expansion above and collecting terms gives
		\[
		2p^{2}(p-1)(p-2)A_{+}A_{-}-4p(p-1)kA_{+}A_{-}\Bigl(\frac{\tau_{+}^{2}}{A_{+}}+\frac{\tau_{-}^{2}}{A_{-}}\Bigr)
		+2p^{2}k\tau^{2}\frac{A_{+}A_{-}}{A_{+}+A_{-}},
		\]
		which is \eqref{eq:afflower}.
	\end{proof}

	\begin{proposition}[A general sign-changing \texorpdfstring{$u$}{u}: three regimes with no assumption]\label{prop:ndregime}
		Assume \textup{(H1)--(H4)} and let $u\in\Nnod_{\lambda}$.
		\begin{enumerate}
			\item If $\lambda=0$, then
			\begin{equation}\label{eq:ndlam0}
				\det\mathcal M(u)\ >\ 2(p-2)M(\tau)\,\tau_{+}\tau_{-}\bigl[(p-1)a+(p-1-\kappa)b\tau^{\kappa}\bigr]\ >\ 0 .
			\end{equation}
			\item If $\lambda>\lambda_{*}$ and $p>2\kappa+2$, then
			\begin{equation}\label{eq:ndlargep}
				\det\mathcal M(u)\ >\ 2p^{2}(p-1)(p-2-2\kappa)\,\Psi(u^{+})\Psi(u^{-})\ >\ 0 .
			\end{equation}
			\item If $\lambda\ge0$ and
			\begin{equation}\label{eq:ndband}
				\kappa p\ \ge\ (p-1)(2\kappa+2-p)\bigl(1+\Lambda_{0}\bigr),
				\quad \Lambda_{0}:=\frac{\lambda}{\lambda_{1}(\Omega)\,a},
			\end{equation}
			then
			\begin{equation}\label{eq:ndbanddet}
				\det\mathcal M(u)\ >\ 2p^{2}A_{+}A_{-}\bigl[(p-1)(p-2)-\kappa\,g(\Lambda_{0})\bigr]\ >\ 0,
				\quad g(\Lambda):=2(p-1)-\frac{p}{1+\Lambda}.
			\end{equation}
			For $p>2\kappa+2$ condition \eqref{eq:ndband} is automatic; in the band $\kappa+1<p<2\kappa+2$ it is equivalent to the bound
			\begin{equation}\label{eq:ndbandlam}
				\lambda\ \le\ \lambda_{1}(\Omega)\,a\,\frac{(p-2)(p-1-\kappa)}{(p-1)(2\kappa+2-p)}
			\end{equation}
			on the frequency alone.
		\end{enumerate}
		Moreover $\mathcal M(u)$ is negative definite in all three regimes, uniformly on every truncation, with the uniform diagonal bounds of Step \textup{(5)} of the proof; by Lemma \ref{lem:unifnd}, $\textup{(ND)}_{\lambda,\delta}$ of \eqref{eq:NDminus} therefore holds in regimes \textup{(1)} and \textup{(2)}, and in regime \textup{(3)} under the additional frequency bound \eqref{eq:ndbandneg}, i.e.\ $\lambda<\lambda_{1}(\Omega)a(p-2)/p$.
	\end{proposition}

	\begin{proof}
		Write $\mathcal F(u)$ for the brace in \eqref{eq:afflower}:
		\[
		\mathcal F(u):=p(p-1)(p-2)-2(p-1)k\Bigl(\frac{\tau_{+}^{2}}{A_{+}}+\frac{\tau_{-}^{2}}{A_{-}}\Bigr)+\frac{pk\tau^{2}}{A_{+}+A_{-}}.
		\]

		\emph{(1) The frequency $\lambda=0$.} Here $W_{\pm}=M(\tau)\tau_{\pm}$, so $A_{\pm}=M\tau_{\pm}/p$, $\tau_{+}^{2}/A_{+}+\tau_{-}^{2}/A_{-}=p\tau/M$ and $p\tau^{2}/(A_{+}+A_{-})=p^{2}\tau/M$ \emph{exactly}. Hence, using $2(p-1)-p=p-2$ and $k\tau=\kappa b\tau^{\kappa}$,
		\[
		\mathcal F(u)=p(p-1)(p-2)-\frac{pk\tau\,(p-2)}{M}=\frac{p(p-2)}{M}\bigl[(p-1)a+(p-1-\kappa)b\tau^{\kappa}\bigr]\ >\ 0
		\]
		by \textup{(H4)}. Inserting $A_{+}A_{-}=M^{2}\tau_{+}\tau_{-}/p^{2}$ into \eqref{eq:afflower} gives \eqref{eq:ndlam0}.

		\emph{(2) Large $p$.} By \eqref{eq:afflower} and $Q\le p\tau/M_{\lambda}$, where $Q:=\tau_{+}^{2}/A_{+}+\tau_{-}^{2}/A_{-}$ (as $A_{\pm}\ge M_{\lambda}\tau_{\pm}/p$, by Poincar\'e when $\lambda<0$), dropping the positive last term of $\mathcal F(u)$ gives
		\[
		\mathcal F(u)\ \ge\ p(p-1)(p-2)-2(p-1)\,\kappa b\tau^{\kappa-1}\,\frac{p\tau}{M_{\lambda}}
		=p(p-1)\Bigl[(p-2)-2\kappa\,\frac{b\tau^{\kappa}}{M_{\lambda}}\Bigr]\ \ge\ p(p-1)(p-2-2\kappa),
		\]
		since $b\tau^{\kappa}<M_{\lambda}$; this is positive exactly when $p>2\kappa+2$. Inserting into \eqref{eq:afflower} and using $A_{\pm}\ge\Psi(u^{\pm})$ gives \eqref{eq:ndlargep}.

		\emph{(3) The band.} Keep $s=\tau_{+}/\tau$ and put
		\[
		\omega_{\pm}:=\frac{\lambda\nrm{u^{\pm}}_{2}^{2}}{M(\tau)\tau_{\pm}}\ \ge0,
		\quad
		\bar\omega:=s\omega_{+}+(1-s)\omega_{-}=\frac{\lambda\nrm{u}_{2}^{2}}{M(\tau)\tau},
		\quad
		t:=\frac{b\tau^{\kappa}}{M(\tau)}\in[0,1),
		\]
		and $\Sigma:=\dfrac{s}{1+\omega_{+}}+\dfrac{1-s}{1+\omega_{-}}$.
		Since $A_{\pm}=\frac{M\tau_{\pm}}{p}(1+\omega_{\pm})$ and $\tau_{+}+\tau_{-}=\tau$,
		\[
		Q=\frac{p\tau}{M}\Sigma,
		\quad
		A_{+}+A_{-}=\frac{M\tau}{p}(1+\bar\omega),
		\]
		and, since $k\tau=\kappa b\tau^{\kappa}=\kappa tM$,
		\[
		kQ=p\kappa t\,\Sigma,
		\quad
		\frac{pk\tau^{2}}{A_{+}+A_{-}}=\frac{p^{2}\kappa t}{1+\bar\omega}.
		\]
		Hence the brace in \eqref{eq:afflower} equals
		\[
		\mathcal F(u)=p\Bigl\{(p-1)(p-2)-\kappa t\,\Xi\Bigr\},
		\quad
		\Xi:=2(p-1)\Sigma-\frac{p}{1+\bar\omega}.
		\]
		Put $\tilde\delta:=(1+\bar\omega)\Sigma-1\ge0$, the inequality being the convexity of $x\mapsto1/(1+x)$ combined with $1+\bar\omega=s(1+\omega_{+})+(1-s)(1+\omega_{-})$. Since
		\[
		(1+\bar\omega)\Sigma=s^{2}+(1-s)^{2}+s(1-s)\Bigl[\frac{1+\omega_{-}}{1+\omega_{+}}+\frac{1+\omega_{+}}{1+\omega_{-}}\Bigr]
		=1+\frac{s(1-s)(\omega_{+}-\omega_{-})^{2}}{(1+\omega_{+})(1+\omega_{-})},
		\]
		we have
		\begin{equation}\label{eq:banddelta}
			\tilde\delta=\frac{s(1-s)(\omega_{+}-\omega_{-})^{2}}{(1+\omega_{+})(1+\omega_{-})},
			\quad\text{and}\quad
			\Xi=\frac{p-2+2(p-1)\tilde\delta}{1+\bar\omega}.
		\end{equation}
		We claim that
		\begin{equation}\label{eq:banddeltale}
			\tilde\delta\ \le\ \bar\omega .
		\end{equation}
		Indeed, after clearing denominators \eqref{eq:banddeltale} is equivalent to $P(s)\ge0$ on $[0,1]$, where
		\[
		P(s):=\bigl(s\omega_{+}+(1-s)\omega_{-}\bigr)(1+\omega_{+})(1+\omega_{-})-s(1-s)(\omega_{+}-\omega_{-})^{2},
		\]
		$P'(s)=(\omega_{+}-\omega_{-})\bigl[(1+\omega_{+})(1+\omega_{-})-(1-2s)(\omega_{+}-\omega_{-})\bigr]$, and the bracket exceeds $1+2\min\{\omega_{+},\omega_{-}\}+\omega_{+}\omega_{-}>0$ on $[0,1]$; hence $P'$ has the constant sign of $\omega_{+}-\omega_{-}$ and $\min_{[0,1]}P=\min\{P(0),P(1)\}\ge0$. By \eqref{eq:banddelta} and \eqref{eq:banddeltale}, and since $g$ is increasing with $g(0)=p-2>0$,
		\[
		\Xi\ \le\ \frac{p-2+2(p-1)\bar\omega}{1+\bar\omega}=g(\bar\omega)\ \le\ g(\Lambda),
		\quad
		\Lambda:=\frac{\lambda}{\lambda_{1}(\Omega)M(\tau)},
		\]
		the last step because $\bar\omega=\lambda\nrm{u}_{2}^{2}/(M\tau)\le\lambda/(\lambda_{1}M)$ by Poincar\'e. As $M\ge a$ and $\lambda\ge0$, $\Lambda\le\Lambda_{0}$; as $t<1$,
		\[
		\mathcal F(u)\ \ge\ p\bigl[(p-1)(p-2)-\kappa\,t\,g(\Lambda_{0})\bigr]\ >\ p\bigl[(p-1)(p-2)-\kappa\,g(\Lambda_{0})\bigr],
		\]
		and the right-hand side is positive by \eqref{eq:ndband}, since
		\[
		\kappa\,g(\Lambda_{0})\le(p-1)(p-2)
		\iff \frac{\kappa p}{1+\Lambda_{0}}\ge(p-1)(2\kappa+2-p).
		\]
		This is \eqref{eq:ndbanddet}, and \eqref{eq:ndbandlam} is \eqref{eq:ndband} rewritten, using $\kappa p-(p-1)(2\kappa+2-p)=(p-2)(p-1-\kappa)$.
		\emph{(4) Uniformity on the truncation.} By Lemma \ref{lem:unif}, $\Psi(u^{\pm})\ge\frac1p(2R_{\Omega})^{\alpha-N}\abs{\Omega}^{2-p}\delta^{2p}$ on $\Nnod_{\lambda,\delta}$, so \eqref{eq:ndlargep} implies
		\begin{equation}
			\inf_{u\in\Nnod_{\lambda,\delta}}\det\mathcal M(u)\ \ge\ 2(p-1)(p-2-2\kappa)(2R_{\Omega})^{2(\alpha-N)}\abs{\Omega}^{2(2-p)}\,\delta^{4p}\ >\ 0,
		\end{equation}
		and at $\lambda=0$, \eqref{eq:ndlam0} combined with $M\ge a$, \textup{(H4)} and Poincar\'e gives
		$\det\mathcal M(u)>2(p-1)(p-2)a^{2}\lambda_{1}^{2}\delta^{4}>0$ on $\Nnod_{0,\delta}$;
		likewise, under \eqref{eq:ndband}, \eqref{eq:ndbanddet} gives
		$\det\mathcal M(u)>2p^{2}c_{\delta}^{2}\bigl[(p-1)(p-2)-\kappa g(\Lambda_{0})\bigr]>0$
		with $c_{\delta}:=\frac1p(2R_{\Omega})^{\alpha-N}\abs{\Omega}^{2-p}\delta^{2p}$.

		\emph{(5) Negative diagonal entries and \textup{(ND)}$_{\lambda,\delta}$.} The Choquard Cauchy--Schwarz estimate in the proof of Lemma \ref{lem:afflower} gives $\Psi_{\mathrm{c}}\le A_{+}A_{-}/(A_{+}+A_{-})$. By \eqref{eq:matM2}, with $k:=M'(\tau)=\kappa b\tau^{\kappa-1}$ and $W_{\pm}=pA_{\pm}$,
		$\mathcal M_{11}=2k\tau_{+}^{2}-2p(p-1)A_{+}+p^{2}\Psi_{\mathrm{c}}$, so this bound gives
		\begin{equation}
			\mathcal M_{11}\ \le\ pA_{+}\Bigl\{\frac{2k\tau_{+}^{2}}{pA_{+}}-2(p-1)+\frac{pA_{-}}{A_{+}+A_{-}}\Bigr\},
		\end{equation}
		and symmetrically for $\mathcal M_{22}$. We bound the brace in the three regimes; recall $A_{\pm}\ge\Psi(u^{\pm})\ge c_{\delta}$ on $\Nnod_{\lambda,\delta}$ by Lemma \ref{lem:unif}, with $c_{\delta}$ as in (4).

		\emph{Regime \textup{(1)}: $\lambda=0$.} Here $\omega_{\pm}=0$ and $A_{\pm}=M\tau_{\pm}/p$, so with $s,t$ as in (3) the brace equals $2\kappa ts-2(p-1)+p(1-s)=-(p-2)-s(p-2\kappa t)$, affine in $s$ with endpoint values $-(p-2)$ and $-2(p-1)+2\kappa t$; since $t<1$, it is at most $-\min\{p-2,\,2(p-\kappa-1)\}<0$ (both entries positive by $p>\kappa+1\ge2$ and \textup{(H4)}). Hence $\mathcal M_{11},\mathcal M_{22}\le-pc_{\delta}\min\{p-2,\,2(p-\kappa-1)\}$.

		\emph{Regime \textup{(2)}: $p>2\kappa+2$, $\lambda>\lambda_{*}$.} By the Choquard bound above, $p^{2}\Psi_{\mathrm{c}}\le pW_{+}$, so $\mathcal M_{11}\le2k\tau_{+}^{2}-(p-2)W_{+}$. Now $W_{+}\ge M_{\lambda}\tau_{+}$ (directly for $\lambda\ge0$; by Poincar\'e, $W_{+}=M\tau_{+}+\lambda\nrm{u^{+}}_{2}^{2}\ge(M-\abs{\lambda}/\lambda_{1})\tau_{+}$, for $\lambda<0$) and $2k\tau_{+}^{2}=2\kappa(M-a)\tau_{+}(\tau_{+}/\tau)\le2\kappa(M-a)\tau_{+}$, whence
\[
\begin{aligned}
\mathcal M_{11}\ &\le\ -\tau_{+}\bigl[(p-2)M_{\lambda}-2\kappa(M-a)\bigr]\\
&\le\ -\tau_{+}(p-2-2\kappa)a_{\lambda}
\ \le\ -\lambda_{1}\delta^{2}(p-2-2\kappa)a_{\lambda}\ <\ 0,
\end{aligned}
\]
the middle step being an elementary two-case check ($\lambda\ge0$ and $\lambda<0$) from $M_{\lambda}\le M$ and $a_{\lambda}\le M$; the last step uses $\tau_{+}\ge\lambda_{1}\nrm{u^{+}}_{2}^{2}\ge\lambda_{1}\delta^{2}$ and $a_{\lambda}>0$; symmetrically for $\mathcal M_{22}$.

		\emph{Regime \textup{(3)}: the band, $\lambda\ge0$.} Here $\omega_{\pm}\le\Lambda_{0}$ by Poincar\'e and $M\ge a$. With $\beta_{\pm}:=\tau_{\pm}(1+\omega_{\pm})$ one has $A_{\pm}=M\beta_{\pm}/p$, $\beta_{+}+\beta_{-}\ge\tau$, so $2k\tau_{+}^{2}/(pA_{+})\le2\kappa ts$ and $pA_{-}/(A_{+}+A_{-})=p\beta_{-}/(\beta_{+}+\beta_{-})\le p(1-s)(1+\Lambda_{0})$; the brace is at most $2\kappa ts-2(p-1)+p(1-s)(1+\Lambda_{0})$, affine in $s$ with endpoint values $2\kappa t-2(p-1)$ and $p(1+\Lambda_{0})-2(p-1)$. Under the additional frequency bound
		\begin{equation}\label{eq:ndbandneg}
			\lambda\ <\ \lambda_{1}(\Omega)\,a\,\frac{p-2}{p}
		\end{equation}
		one has $p(1+\Lambda_{0})<2(p-1)$, while $2\kappa t-2(p-1)<-2(p-1-\kappa)<0$; the brace is therefore at most $-\min\{2(p-1-\kappa),\,2(p-1)-p(1+\Lambda_{0})\}<0$, and $\mathcal M_{11},\mathcal M_{22}\le-pc_{\delta}\min\{2(p-1-\kappa),\,2(p-1)-p(1+\Lambda_{0})\}$.

		In all three regimes the diagonal entries are uniformly negative on $\Nnod_{\lambda,\delta}$; with the determinant bounds of (4) and the coercivity bound $\tau\le\bar{\mathcal T}(\lambda)$ on $X_{\lambda,\delta}$, Lemma \ref{lem:unifnd} gives \textup{(ND)}$_{\lambda,\delta}$ --- in regimes (1) and (2) unconditionally, in regime (3) under \eqref{eq:ndbandneg}.
	\end{proof}

	\begin{corollary}[No truncation in the automatic regimes]\label{cor:notrunc}
		Assume \textup{(H1)--(H4)} and $b>0$. Let $\mathcal J=(\lambda_{*},\infty)$ if $p>2\kappa+2$, and let $\mathcal J$ be the set of $\lambda>\lambda_{*}$ with $\lambda\ge0$ satisfying \eqref{eq:ndband} and \eqref{eq:ndbandneg} if $\kappa+1<p\le2\kappa+2$. With the convention of \S\ref{sec:set} ($\delta=0$ means no truncation), for every $\lambda\in\mathcal J$, with $\delta=0$, the conclusions of Theorems \ref{thm:exist} and \ref{thm:interval} hold without any \textup{(ND)} assumption and without the inactivity condition, with $\Nnod_{\lambda,\delta}$, $\Jdelta(\lambda)$, $K_{\lambda,\delta}$ and $\mathfrak M_{\delta}$ replaced by $\Nnod_{\lambda}$, $j(\lambda)$, $K_{\lambda}$ and $\mathfrak M:=\{\nrm{u}_{2}^{2}:\ u\in K_{\lambda},\ \lambda\in\mathcal J\}$. In particular, the fixed-frequency conclusion holds at $\lambda=0$ for all $b>0$ and $\kappa+1<p\le2\kappa+2$; the mass-interval part in the band range is understood on any compact subinterval of its interior. The band range above is a sufficient automatic interval; it leaves $\lambda\in(\lambda_{*},0)$ uncovered.
	\end{corollary}

	\begin{proof}
		Since all assertions are local in $\lambda$, fix a compact interval $\mathcal I$ contained in the frequency range $\mathcal J$ of the corollary. By \eqref{eq:coer2} and the explicit test point of Proposition \ref{prop:quant} (extended to negative frequencies as in the proof of Corollary \ref{cor:negs}), $j(\lambda)\le J_{\lambda}(u_{0}(\lambda))$ is bounded above on $\mathcal I$ and $\gamma_{0}(\lambda)\ge\gamma_{0}(\min\mathcal I)>0$. Hence there is $\mathcal T_{\mathcal I}>0$ such that every $u\in\Nnod_{\lambda}$ with $\lambda\in\mathcal I$ and $J_{\lambda}(u)\le j(\lambda)+1$ satisfies $\tau(u)\le\mathcal T_{\mathcal I}$. Lemma \ref{lem:rho0} gives
		\[
			\nrm{u^{\pm}}_{2}^{2}\ \ge\ \widehat{\rho}_{\mathcal I}:=\min_{\lambda\in\mathcal I}\widehat{\rho}(\lambda,\mathcal T_{\mathcal I})\ >\ 0
		\]
		for all such $u$, the minimum occurring at $\min\mathcal I$ because $\widehat{\rho}(\lambda,\mathcal T_{\mathcal I})$ is non-decreasing in $\lambda$. On this sublevel set $\tau(u)\le\mathcal T_{\mathcal I}$, so in regime \textup{(3)} of Proposition \ref{prop:ndregime} the quantity $t=b\tau^\kappa/M(\tau)$ satisfies
		\[
			t\ \le\ t_{\mathcal I}:=\frac{b\mathcal T_{\mathcal I}^\kappa}{a+b\mathcal T_{\mathcal I}^\kappa}\ <\ 1 .
		\]
		Replacing the lower bound $\delta$ by $\widehat{\rho}_{\mathcal I}^{1/2}$ in parts \textup{(4)} and \textup{(5)} of the proof of Proposition \ref{prop:ndregime}, using \eqref{eq:ndlargep} in regime \textup{(2)} of that proposition, and in regime \textup{(3)} inserting $t\le t_{\mathcal I}$ into $\mathcal F(u)\ge p[(p-1)(p-2)-\kappa t g(\Lambda_{0})]$ from part \textup{(3)} of that proof, we obtain
		\[
			\det\mathcal M(u)\ \ge\ 2p^{2}c_{\mathcal I}^{2}\bigl[(p-1)(p-2)-\kappa t_{\mathcal I}g(\Lambda_{0})\bigr]
			\ \ge\ 2p^{2}c_{\mathcal I}^{2}(1-t_{\mathcal I})(p-1)(p-2)\ >\ 0,
		\]
		where $c_{\mathcal I}>0$ is the uniform lower bound for $\Psi(u^{\pm})$ supplied by Lemma \ref{lem:unif}, and we used \eqref{eq:ndband}; the same replacement in the diagonal estimate of part \textup{(5)} under \eqref{eq:ndbandneg} gives $\mathcal M_{11}(u),\mathcal M_{22}(u)\le-d_{\mathcal I}<0$. Hence $\det\mathcal M(u)\ge\sigma_{\mathcal I}>0$ and $\mathcal M_{11}(u),\mathcal M_{22}(u)\le-d_{\mathcal I}<0$ uniformly on this sublevel set, so Lemma \ref{lem:unifnd} yields $\mathcal M(u)\le-\gamma_{\mathcal I}I$.

		With this uniform negative definiteness and the nodal gap $\widehat{\rho}_{\mathcal I}^{1/2}$, the proofs of Lemma \ref{lem:T1} and of Theorem \ref{thm:exist} apply verbatim with $\delta=0$: on the sublevel set the condition $\nrm{u^{\pm}}_{2}\ge\widehat{\rho}_{\mathcal I}^{1/2}>0$ replaces $\nrm{u^{\pm}}_{2}\ge\delta$, so this sublevel set is closed in $H^{1}_{0}(\Omega)$ (the functionals $G_{\pm}$ are continuous and the bound $\nrm{u^{\pm}}_{2}\ge\widehat{\rho}_{\mathcal I}^{1/2}$ is preserved under strong limits); Ekeland's principle and Lemma \ref{lem:descent} (with $\eta_{\star}=\widehat{\rho}_{\mathcal I}^{1/2}$) produce a Palais--Smale sequence, Lemma \ref{lem:psicomp} upgrades weak convergence to strong convergence, and Lemma \ref{lem:manifold} yields $J_{\lambda}'(u)=0$ at the minimizer. This proves the fixed-frequency assertion and gives $K_{\lambda,0}=K_{\lambda}$.

		Similarly, the proofs of Lemma \ref{lem:danskin}, Proposition \ref{prop:interval} and Corollary \ref{cor:massfull} use the truncation only through the positive lower bound on $\nrm{u^{\pm}}_{2}$ on sublevel sets and the uniform negative definiteness there, both of which are now available with $\widehat{\rho}_{\mathcal I}^{1/2}$ in place of $\delta$; moreover Lemma \ref{lem:corr} applies at every $u\in K_{\lambda}$ with the gap $\widehat{\rho}_{\mathcal I}^{1/2}$ and the determinant bound $\sigma_{\mathcal I}$. Hence those arguments go through verbatim with $\delta=0$ and yield the conclusions of Theorem \ref{thm:interval} on $\mathcal I$. Since $\mathcal I$ is arbitrary, the assertion follows.
	\end{proof}

	\subsection{The odd class}
	\begin{lemma}[The odd class: a single Nehari equation]\label{lem:oddone}
		Assume \textup{(H1)--(H4)}. Let $\Omega$ be invariant under a coordinate reflection $\mathcal R$, and let $u\in H^{1}_{0}(\Omega)$ be odd, $u\circ\mathcal R=-u$, with $u^{\pm}\not\equiv0$. Then $G_{-}(u)=G_{+}(u)$; consequently the two Nehari conditions have the same zero set on the odd subspace, and the nodal Nehari set is described there by the \emph{single} equation $G_{+}=0$. Moreover, with $\tau_{\pm}:=\tau(u^{\pm})$ and $W:=M(\tau)\tau_{+}+\lambda\nrm{u^{+}}_{2}^{2}$,
		\[
		\ip{G_{+}'(u)}{u}=G_{+}'(u)[u^{+}]-G_{+}'(u)[u^{-}]=\mathsf a_{+}+\eta=2\bigl[2M'(\tau)\tau_{+}^{2}+(1-p)W\bigr]\ <\ 0,
		\]
		for every sign-changing odd $u$ and $\lambda>\lambda_{*}$; the $\delta$-free quantitative version is given in Theorem \ref{thm:oddnotrunc}\textup{(3)}.
	\end{lemma}

	\begin{proof}
		For odd $u$ one has $u^{+}\circ\mathcal R=u^{-}$ and $u^{-}\circ\mathcal R=u^{+}$, while $\tau$, $\nrm{\cdot}_{2}$ and $\Psi$ are invariant under $u\mapsto u\circ\mathcal R$ and $J_{\lambda}$ is even in $u$; hence $J_{\lambda}'(u\circ\mathcal R)[h\circ\mathcal R]=J_{\lambda}'(u)[h]$ and $J_{\lambda}'(-u)=-J_{\lambda}'(u)$. Applied with $h=-u^{-}$ this gives
		\[
		G_{-}(u)=J_{\lambda}'(u)[-u^{-}]=J_{\lambda}'(-u)[-u^{-}\circ\mathcal R]=J_{\lambda}'(u)[u^{+}]=G_{+}(u),
		\]
		so on the odd subspace the two Nehari conditions coincide and their common zero set is $\{G_{+}=0\}$.

		Since $\mathcal M(u)$ is the derivative of the Nehari map in the basis $(u^{+},-u^{-})$, testing $G_{+}'$ against $u=u^{+}-u^{-}$, of coordinates $(1,1)$ in this basis, adds the two entries of the first row, which by \eqref{eq:matM} gives $\ip{G_{+}'(u)}{u}=\mathsf a_{+}+\eta$, the identity displayed above. On the odd subspace $\tau=2\tau_{+}$ and $2M'(\tau)\tau_{+}^{2}=b\kappa2^{\kappa}\tau_{+}^{\kappa+1}$, so with $W=M(\tau)\tau_{+}+\lambda\nrm{u^{+}}_{2}^{2}$ one gets $\mathsf a_{+}+\eta=-2b2^{\kappa}(p-1-\kappa)\tau_{+}^{\kappa+1}-2(p-1)\bigl(a\tau_{+}+\lambda\nrm{u^{+}}_{2}^{2}\bigr)$, whose first term is non-positive by \textup{(H4)}; and $a\tau_{+}+\lambda\nrm{u^{+}}_{2}^{2}\ge\lambda_{1}a_{\lambda}\nrm{u^{+}}_{2}^{2}>0$ for $\lambda>\lambda_{*}$ by Poincar\'e, so the expression is negative.
	\end{proof}

	\begin{theorem}[Odd class: attainment without truncation]\label{thm:oddnotrunc}
		Assume \textup{(H1)--(H4)}, let $\lambda>\lambda_{*}$, let $\mathcal R$ be a coordinate reflection leaving $\Omega$ invariant, and recall $\mathcal O_{\lambda}$ and $J^{\mathrm{odd}}(\lambda)$ from \S\ref{sec:intro}. Then:
		\begin{enumerate}
			\item \emph{(Non-emptiness)} $\mathcal O_{\lambda}\ne\varnothing$; more precisely, for every odd $v$ with $v^{+}\not\equiv0$ the fibre $s\mapsto G_{+}(sv)$ changes sign on $(0,\infty)$, so $s_{0}v\in\mathcal O_{\lambda}$ for some $s_{0}>0$;
			\item \emph{(Distance from the boundary)} with
			\[
				\varepsilon(\lambda):=\Bigl(\frac{a_{\lambda}}{2pC_{S}}\Bigr)^{\frac1{p-1}},\qquad
				C_{S}:=C_{\star}\lambda_{1}(\Omega)^{-\vartheta}=C_{S}(N,\alpha,p,\Omega),
			\]
			one has $\varepsilon(\lambda)>0$ and
			\begin{equation}\label{eq:oddsep}
				\mathcal O_{\lambda}\subset\bigl\{u:\ \tau(u^{+})\ge\varepsilon(\lambda)\bigr\}
				\subset\bigl\{u:\ \tau(u)\ge2\varepsilon(\lambda)\bigr\};
			\end{equation}
			in particular $\mathcal O_{\lambda}$ is closed in $H^{1}_{0}(\Omega)$ and $J^{\mathrm{odd}}(\lambda)\ge2\gamma_{0}(\lambda)\varepsilon(\lambda)>0$;
			\item \emph{(Uniform, $\delta$-free constraint qualification)} with $W:=M(\tau)\tau(u^{+})+\lambda\nrm{u^{+}}_{2}^{2}$, for every $u\in\mathcal O_{\lambda}$,
			\begin{equation}\label{eq:oddcq}
				\ip{G_{+}'(u)}{u}=2\bigl[2M'(\tau)\tau(u^{+})^{2}-(p-1)W\bigr]\ \le\ -2(p-1)\,a_{\lambda}\,\varepsilon(\lambda)\ <\ 0 ;
			\end{equation}
			\item \emph{(Attainment)} $J^{\mathrm{odd}}(\lambda)$ is attained; every minimizer $u$ is a weak solution of \eqref{eq:eq}, is odd and hence sign-changing, and with $\bar{\mathcal T}^{\mathrm{odd}}(\lambda):=(J^{\mathrm{odd}}(\lambda)+1)/\gamma_{0}(\lambda)$ it satisfies
			\begin{equation}\label{eq:oddmass}
				\nrm{u^{\pm}}_{2}^{2}\ \ge\ \widehat{\rho}\bigl(\lambda,\bar{\mathcal T}^{\mathrm{odd}}(\lambda)\bigr)\ >\ 0 ;
			\end{equation}
			consequently $u\in\Nnod_{\lambda,\delta}$ for every $\delta\le\widehat{\rho}(\lambda,\bar{\mathcal T}^{\mathrm{odd}}(\lambda))^{1/2}$.
		\end{enumerate}
	\end{theorem}

	\begin{proof}
		For odd $v$ one has $\tau(v^{+})=\tau(v^{-})$, $\nrm{v^{+}}_{2}=\nrm{v^{-}}_{2}$ and $\Psi(v,v^{+})=\Psi(v^{+})+\Psi_{\mathrm{c}}$, so directly from the definition of $G_{+}$,
		\begin{equation}\label{eq:oddG}
			G_{+}(v)=M(\tau)\tau_{+}+\lambda\nrm{v^{+}}_{2}^{2}-p\bigl(\Psi(v^{+})+\Psi_{\mathrm{c}}\bigr),
			\quad \tau_{+}:=\tau(v^{+}).
		\end{equation}

		\emph{(1)} Along $v_{s}:=sv$ with $s>0$ one has $\tau(v_{s}^{+})=s^{2}\tau_{+}$, $\Psi(v_{s}^{+})=s^{2p}\Psi(v^{+})$ and $\Psi_{\mathrm{c}}(v_{s})=s^{2p}\Psi_{\mathrm{c}}$, hence by \eqref{eq:oddG}
		\[
		G_{+}(sv)=s^{2}\bigl(a\tau_{+}+\lambda\nrm{v^{+}}_{2}^{2}\bigr)+b\,2^{\kappa}s^{2\kappa+2}(\tau_{+})^{\kappa+1}-p\,s^{2p}\bigl(\Psi(v^{+})+\Psi_{\mathrm{c}}\bigr),
		\]
		where $M(\tau(sv))=a+b2^{\kappa}s^{2\kappa}(\tau_{+})^{\kappa}$, since $\tau(sv)=2s^{2}\tau_{+}$.
		By Poincar\'e, $a\tau_{+}+\lambda\nrm{v^{+}}_{2}^{2}\ge a_{\lambda}\tau_{+}>0$ because $\lambda>\lambda_{*}$, so $G_{+}(sv)>0$ for all small $s>0$; and $G_{+}(sv)\to-\infty$ as $s\to\infty$, since $2p>2\kappa+2$ by \textup{(H4)}. Continuity gives a zero $s_{0}$.

		\emph{(2)} Let $\varepsilon(\lambda)$ and $C_{S}$ be as in (2). By \eqref{eq:gn}, $\Psi(w)\le C_{S}\tau(w)^{p}$ for every $w\in H^{1}_{0}(\Omega)$.
		Since $\Psi_{\mathrm{c}}\le\Psi(u^{+})$ (Choquard Cauchy--Schwarz, the supports being disjoint), \eqref{eq:oddG} gives for odd $u$
		\[
		G_{+}(u)\ \ge\ a_{\lambda}\tau_{+}-p\bigl(\Psi(u^{+})+\Psi_{\mathrm{c}}\bigr)\ \ge\ a_{\lambda}\tau_{+}-2pC_{S}(\tau_{+})^{p},
		\]
		which is positive whenever $0<\tau_{+}<\varepsilon(\lambda)$.
		Hence every odd zero of $G_{+}$ satisfies $\tau_{+}\ge\varepsilon(\lambda)$, so $\tau=2\tau_{+}\ge2\varepsilon(\lambda)$, which is \eqref{eq:oddsep}. As $\{u:\tau(u)\ge2\varepsilon(\lambda)\}$ and the odd subspace are closed and $G_{+}$ is continuous, $\mathcal O_{\lambda}$ is closed; and \eqref{eq:coer2} gives $J^{\mathrm{odd}}(\lambda)\ge2\gamma_{0}(\lambda)\varepsilon(\lambda)>0$.

		\emph{(3)} By the computation in the proof of Lemma \ref{lem:oddone},
		\[
		\ip{G_{+}'(u)}{u}=-2b2^{\kappa}(p-1-\kappa)(\tau_{+})^{\kappa+1}-2(p-1)\bigl(a\tau_{+}+\lambda\nrm{u^{+}}_{2}^{2}\bigr).
		\]
		Dropping the non-positive first term using \textup{(H4)} and applying Poincar\'e gives
		\[
		\ip{G_{+}'(u)}{u}\ \le\ -2(p-1)a_{\lambda}\tau_{+}\ \le\ -2(p-1)a_{\lambda}\varepsilon(\lambda)<0,
		\]
		where the last step is (2).

		\emph{(4)} On the odd subspace the two Nehari conditions coincide (Lemma \ref{lem:oddone}), and $G_{+}=\tfrac12 \mathcal G$ there, where $\mathcal G(v):=J_{\lambda}'(v)[v]=G_{+}(v)+G_{-}(v)$. The functional $\mathcal G$ is $C^{1}$ on $H^{1}_{0}(\Omega)$, since $J_{\lambda}\in C^{2}$, and at $u\in\mathcal O_{\lambda}$,
		\[
		\mathcal G'(u)[u]=J_{\lambda}''(u)[u,u]+\mathcal G(u)=J_{\lambda}''(u)[u,u]=2\ip{G_{+}'(u)}{u}\ \le\ -4(p-1)a_{\lambda}\varepsilon(\lambda)<0
		\]
		by (3) and \eqref{eq:oddcq}. Hence $\mathcal O_{\lambda}=\{u\ \text{odd}:\ \mathcal G(u)=0,\ \tau(u)\ge2\varepsilon(\lambda)\}$, and the set $\{u\ \text{odd}:\ \mathcal G(u)=0\}$ is, near each point of $\mathcal O_{\lambda}$, a $C^{1}$ hypersurface of the odd subspace by the classical implicit function theorem.

		Let $X:=\{u\in\mathcal O_{\lambda}:J_{\lambda}(u)\le J^{\mathrm{odd}}(\lambda)+1\}$, a non-empty complete metric space by (1) and (2). By Ekeland's variational principle there is $(w_{n})\subset X$ with
		\[
		J_{\lambda}(w_{n})\to J^{\mathrm{odd}}(\lambda),
		\quad
		\nrm{\bigl(J_{\lambda}|_{\mathcal O_{\lambda}}\bigr)'(w_{n})}_{*}\to0 .
		\]
		Here $\|\cdot\|_{*}$ denotes the norm on $T_{w_{n}}^{*}\mathcal O_{\lambda}$ dual to $\|\nabla\cdot\|_{2}$ on $T_{w_{n}}\mathcal O_{\lambda}$.
		\emph{The natural constraint, without $\delta$.} The classical multiplier rule on the $C^{1}$ hypersurface $\{u\ \text{odd}:\ \mathcal G(u)=0\}$ at $w_{n}\in\mathcal O_{\lambda}$ gives $\nu_{n}$ with
		\[
		\nrm{J_{\lambda}'(w_{n})-\nu_{n}\mathcal G'(w_{n})}_{H^{-1}}\ \le\ \sigma_{n},
		\quad
		\sigma_{n}:=\nrm{\bigl(J_{\lambda}|_{\mathcal O_{\lambda}}\bigr)'(w_{n})}_{*}\ \longrightarrow\ 0 .
		\]
		Testing against $w_{n}$ and using $J_{\lambda}'(w_{n})[w_{n}]=\mathcal G(w_{n})=0$ together with \eqref{eq:oddcq},
		\[
		|\nu_{n}|\,\bigl|\mathcal G'(w_{n})[w_{n}]\bigr|\ \le\ \sigma_{n}\nrm{\nabla w_{n}}_{2},
		\quad
		\bigl|\mathcal G'(w_{n})[w_{n}]\bigr|\ \ge\ 4(p-1)a_{\lambda}\varepsilon(\lambda)>0,
		\]
		so $\nu_{n}\to0$; since $\mathcal G'$ is bounded on bounded subsets of $H^{1}_{0}(\Omega)$ and $(w_{n})$ is bounded in $H^{1}_{0}(\Omega)$, this gives $J_{\lambda}'(w_{n})\to0$ in $H^{-1}(\Omega)$.

		\emph{Compactness.} By \eqref{eq:coer2} the sequence is bounded in $H^{1}_{0}(\Omega)$; let $w_{n}\rightharpoonup w$ along a subsequence. By Lemma \ref{lem:psicomp}, $\Psi'(w_{n})\to\Psi'(w)$ in $H^{-1}(\Omega)$, and the subtraction argument of Lemma \ref{lem:T1} gives $M(\tau(w_{n}))\nrm{\nabla(w_{n}-w)}_{2}^{2}\to0$, hence $w_{n}\to w$ strongly. Since $\mathcal O_{\lambda}$ is closed and $\tau\ge2\varepsilon(\lambda)$ there, $w\in\mathcal O_{\lambda}$, $J_{\lambda}(w)=J^{\mathrm{odd}}(\lambda)$ and $J_{\lambda}'(w)=0$: $w$ is a weak solution of \eqref{eq:eq}, odd, hence sign-changing. Finally $\tau(w)\le\bar{\mathcal T}^{\mathrm{odd}}(\lambda)$ by \eqref{eq:coer2} and $J_{\lambda}(w)=J^{\mathrm{odd}}(\lambda)$, so Lemma \ref{lem:rho0} gives \eqref{eq:oddmass}, and the last assertion follows from the definition of $\Nnod_{\lambda,\delta}$.
	\end{proof}

	\subsection{The odd class: large-frequency scaling and the unconditional interval}

	Throughout this subsection, the data are understood to include the fixed profile $\varphi$ entering the proof of Theorem \ref{thm:oddscale}.

	\begin{theorem}[Odd class: large-frequency scaling]\label{thm:oddscale}
		Assume \textup{(H1)--(H4)}, $b>0$ and $2<q\le2(\kappa+1)$, and let $E$ be as in \eqref{eq:oddED}. Then there are $\lambda_{0}>0$ and constants $0<c\le C$, depending only on $N,\alpha,p,\kappa,a,b,\Omega$ and on a fixed profile, such that for every $\lambda\ge\lambda_{0}$
		\begin{equation}\label{eq:oddscale}
			c\,\lambda^{1+E}\ \le\ J^{\mathrm{odd}}(\lambda)\ \le\ C\,\lambda^{1+E}.
		\end{equation}
		In fact, $J_\lambda(u)\ge c\,\lambda^{1+E}$ for every $\lambda\ge\lambda_0$ and every $u\in\Nnod_\lambda$. Moreover, every odd ground state $u$ at $\lambda\ge\lambda_{0}$ satisfies
		\begin{equation}\label{eq:oddmassscal}
			c\,\lambda^{E}\ \le\ \nrm{u}_{2}^{2}\ \le\ C\,\lambda^{E},
			\qquad
			c\,\lambda^{\frac{1+E}{\kappa+1}}\ \le\ \tau(u)\ \le\ C\,\lambda^{\frac{1+E}{\kappa+1}},
		\end{equation}
		with constants $c,C$ depending only on the data.
	\end{theorem}

	\begin{proof}[Proof of Theorem \ref{thm:oddscale}]
		Let $\vartheta=(2p-q)/2$ and $F:=(1-\kappa E)/(2\kappa+2)$; then $F>0$, because $\kappa E<1$ is equivalent to $\kappa<p-1$, which is \textup{(H4)}. From \eqref{eq:oddED} one reads off
		\begin{equation}\label{eq:oddident}
			pE+qF=1+E,\qquad (\kappa+1)(E+2F)=1+E,\qquad \vartheta+\frac{q}{2\kappa+2}=p-\frac{q\kappa}{2\kappa+2}>1,
		\end{equation}
		and on $\Nnod_{\lambda}$ both \eqref{eq:cond2} and \eqref{eq:coeff} are available.

		\emph{Upper bound.} Choose $x_{0}\in\Omega$ and $\varrho>0$ with $B(x_{0},2\varrho)\subset\Omega$ and $B(x_{0},2\varrho)\cap\mathcal R\bigl(B(x_{0},2\varrho)\bigr)=\varnothing$, fix $\varphi\in C^{\infty}_{c}(B(x_{0},\varrho))$ with $\varphi\ge0$, $\varphi\not\equiv0$, and put $\varphi_{\varepsilon}(x):=\varphi\bigl((x-x_{0})/\varepsilon\bigr)$, $v_{\varepsilon}:=\varphi_{\varepsilon}-\varphi_{\varepsilon}\circ\mathcal R$. Then $v_{\varepsilon}$ is odd, $v_{\varepsilon}^{+}=\varphi_{\varepsilon}$ and $v_{\varepsilon}^{-}=\varphi_{\varepsilon}\circ\mathcal R$ have disjoint supports, and
		\[
		\tau(\varphi_{\varepsilon})=\varepsilon^{N-2}\tau(\varphi),\quad
		\nrm{\varphi_{\varepsilon}}_{2}^{2}=\varepsilon^{N}\nrm{\varphi}_{2}^{2},\quad
		\Psi(\varphi_{\varepsilon})=\varepsilon^{N+\alpha}\Psi(\varphi),\quad
		\Psi_{\mathrm{c}}(v_{\varepsilon})=O(\varepsilon^{2N}),
		\]
		the last because $I_{\alpha}\le d^{\alpha-N}$ on pairs at distance at least $d$, and $2N>N+\alpha$. For $\lambda\ge1$ put $\varepsilon:=\lambda^{-F}$ and $s^{2}:=c\lambda^{E+NF}$ with $c>0$; by \eqref{eq:oddG}, $\tau(sv_{\varepsilon})=2s^{2}\varepsilon^{N-2}\tau(\varphi)$, and \eqref{eq:oddident},
		\[
		\begin{aligned}
		G_{+}(sv_{\varepsilon})&=s^{2}\bigl(a\varepsilon^{N-2}\tau(\varphi)+\lambda\varepsilon^{N}\nrm{\varphi}_{2}^{2}\bigr)+b2^{\kappa}s^{2\kappa+2}\varepsilon^{(N-2)(\kappa+1)}\tau(\varphi)^{\kappa+1}\\
		&\quad-p\,s^{2p}\bigl(\varepsilon^{N+\alpha}\Psi(\varphi)+O(\varepsilon^{2N})\bigr)\\
		&=\lambda^{1+E}\Bigl[c\nrm{\varphi}_{2}^{2}+b2^{\kappa}c^{\kappa+1}\tau(\varphi)^{\kappa+1}-pc^{p}\Psi(\varphi)+o(1)\Bigr],
		\end{aligned}
		\]
		the $a$-term being of order $\lambda^{(1+E)/(\kappa+1)}$, the remainder of $\Psi_{\mathrm{c}}$ of order $\lambda^{1+E+F(\alpha-N)}$, and the $o(1)$ uniform for $c$ in compact subsets of $(0,\infty)$. The bracket is continuous in $c$, positive for small $c>0$ and tending to $-\infty$ as $c\to\infty$ since $p>\kappa+1$ by \textup{(H4)}; pick $0<c_{1}<c_{2}$ where it is positive, respectively negative. Since $s\mapsto G_{+}(sv_{\varepsilon})$ is continuous, it has a zero $s_{0}$ with $c_{1}\lambda^{E+NF}\le s_{0}^{2}\le c_{2}\lambda^{E+NF}$ for $\lambda\ge\lambda_{0}$, $\lambda_{0}$ large. Then $u:=s_{0}v_{\varepsilon}\in\mathcal O_{\lambda}$, $\tau(u)=2s_{0}^{2}\varepsilon^{N-2}\tau(\varphi)\le C\lambda^{E+2F}$ and $\lambda\nrm{u}_{2}^{2}=2s_{0}^{2}\varepsilon^{N}\nrm{\varphi}_{2}^{2}\lambda\le C\lambda^{1+E}$, so \eqref{eq:coeff} and $(\kappa+1)(E+2F)=1+E$ give
		\[
		J^{\mathrm{odd}}(\lambda)\ \le\ J_{\lambda}(u)\ =\ \frac a2\Bigl(1-\frac1p\Bigr)\tau(u)+\frac b2\Bigl(\frac1{\kappa+1}-\frac1p\Bigr)\tau(u)^{\kappa+1}+\frac\lambda2\Bigl(1-\frac1p\Bigr)\nrm{u}_{2}^{2}\ \le\ C\lambda^{1+E}.
		\]

		\emph{Lower bound.} Suppose that $J_{\lambda_{n}}(u_{n})=o(\lambda_{n}^{1+E})$ along sequences $\lambda_{n}\to\infty$ and $u_{n}\in\Nnod_{\lambda_{n}}$. Put $m_{n}:=\nrm{u_{n}}_{2}^{2}$, $\tau_{n}:=\tau(u_{n})$, $\mathfrak{m}_{n}:=m_{n}/\lambda_{n}^{E}$ and $\mathcal S_{n}:=\tau_{n}/\lambda_{n}^{(1+E)/(\kappa+1)}$. By \eqref{eq:coeff} all terms of $J_{\lambda_{n}}(u_{n})$ are non-negative, so
		\[
		\frac{p-1}{2p}\,\lambda_{n}m_{n}\ \le\ J_{\lambda_{n}}(u_{n}),\qquad
		\frac{p-\kappa-1}{2p(\kappa+1)}\,b\,\tau_{n}^{\kappa+1}\ \le\ J_{\lambda_{n}}(u_{n}),
		\]
		whence $\mathfrak{m}_{n}\to0$ and $\mathcal S_{n}\to0$. By \eqref{eq:cond2} and \eqref{eq:gn},
		\[
		a\tau_{n}+b\tau_{n}^{\kappa+1}+\lambda_{n}m_{n}=p\Psi(u_{n})\ \le\ pC_{\star}m_{n}^{\vartheta}\tau_{n}^{q/2}.
		\]
		Divide by $\lambda_{n}^{1+E}$ and use $\vartheta E+\frac{q}{2}\frac{1+E}{\kappa+1}=pE+qF=1+E$, which follows from \eqref{eq:oddident}: with $r_{n}:=\mathfrak{m}_{n}+\mathcal S_{n}^{\kappa+1}\to0$,
		\[
		\min\{1,b\}\,r_{n}\ \le\ a\mathcal S_{n}\lambda_{n}^{\frac{1+E}{\kappa+1}-(1+E)}+b\mathcal S_{n}^{\kappa+1}+\mathfrak{m}_{n}\ \le\ pC_{\star}\mathfrak{m}_{n}^{\vartheta}\mathcal S_{n}^{q/2}\ \le\ pC_{\star}r_{n}^{\vartheta+\frac{q}{2\kappa+2}},
		\]
		while $\vartheta+\frac{q}{2\kappa+2}=p-\frac{q\kappa}{2\kappa+2}>1$ by \eqref{eq:oddident}. This is impossible for $r_{n}$ small, so $J_\lambda(u)\ge c\lambda^{1+E}$ for every $\lambda\ge\lambda_0$ and $u\in\Nnod_\lambda$; in particular $J^{\mathrm{odd}}(\lambda)\ge c\lambda^{1+E}$.

		\emph{The mass bounds.} Let $\lambda\ge\lambda_{0}$ and $u\in K^{\mathrm{odd}}_{\lambda}$. From \eqref{eq:coeff} and \eqref{eq:oddscale}, $\lambda\nrm{u}_{2}^{2}\le\frac{2p}{p-1}J^{\mathrm{odd}}(\lambda)\le C\lambda^{1+E}$ and $\tau(u)^{\kappa+1}\le C J^{\mathrm{odd}}(\lambda)\le C\lambda^{1+E}$, so, setting $\mathfrak{m}:=\nrm{u}_{2}^{2}/\lambda^{E}$ and $\mathcal S:=\tau(u)/\lambda^{(1+E)/(\kappa+1)}$, one has $\mathfrak{m}\le C$ and $\mathcal S\le C$.
		Suppose now that $\lambda_{n}\to\infty$ and $u_{n}\in K^{\mathrm{odd}}_{\lambda_{n}}$ satisfy $\mathfrak{m}_{n}\to0$; write $\mathcal S_{n}$ for $\mathcal S$ at $u_{n}$. Since $J_{\lambda_{n}}(u_{n})\ge c\lambda_{n}^{1+E}$ by \eqref{eq:oddscale}, noting that $a\tau(u_{n})/\lambda_{n}^{1+E}\to0$ because $(1+E)/(\kappa+1)<1+E$ and $\mathcal S_{n}\le C$, and dividing \eqref{eq:coeff} by $\lambda_{n}^{1+E}$ gives
		\[
			\frac b2\Bigl(\frac1{\kappa+1}-\frac1p\Bigr)\mathcal S_{n}^{\kappa+1}
			+\frac12\Bigl(1-\frac1p\Bigr)\mathfrak{m}_{n}\ \ge\ \frac c2>0
		\]
		for $n$ large, hence $\mathcal S_{n}\ge c_{1}>0$. On the other hand, dividing the first identity of \eqref{eq:cond2} by $\lambda_{n}^{1+E}$ and using \eqref{eq:gn}, the exponent identity $\vartheta E+\frac{q(1+E)}{2\kappa+2}=1+E$ of \eqref{eq:oddident}, and $\vartheta>0$, one obtains
		\[
			b\,\mathcal S_{n}^{\kappa+1}+\mathfrak{m}_{n}
			\ \le\ \frac{p\Psi(u_{n})}{\lambda_{n}^{1+E}}
			\ \le\ pC_{\star}\,\mathfrak{m}_{n}^{\vartheta}\mathcal S_{n}^{q/2}\ \longrightarrow\ 0 ,
		\]
		whereas the left-hand side is at least $b\,c_{1}^{\kappa+1}$; this is a contradiction. Hence $\mathfrak{m}\ge c$, that is, $\nrm{u}_{2}^{2}\ge c\lambda^{E}$. Finally, if $\mathcal S_{n}\to0$ along a sequence $\lambda_{n}\ge\lambda_{0}$, then $\mathfrak{m}_{n}\in[c,C]$ by the bound just proved, and dividing \eqref{eq:cond2} by $\lambda_{n}^{1+E}$ gives a left-hand side at least $\mathfrak{m}_{n}\ge c$ against a right-hand side at most $pC_{\star}C^{\vartheta}\mathcal S_{n}^{q/2}\to0$; thus $\tau(u)\ge c\lambda^{(1+E)/(\kappa+1)}$ as well.
	\end{proof}

	\begin{proof}[Proof of Theorem \ref{thm:oddinterval}]
		Write $G_{+,\lambda}(v):=M(\tau(v))\tau(v^{+})+\lambda\nrm{v^{+}}_{2}^{2}-p\bigl(\Psi(v^{+})+\Psi_{\mathrm{c}}(v)\bigr)$ for $G_{+}$ at the fixed frequency $\lambda$; then $\mathcal O_{\lambda}=\{v\ \text{odd}:G_{+,\lambda}(v)=0,\ v\not\equiv0\}$, and by Theorem \ref{thm:oddnotrunc}\textup{(4)} every $u\in K^{\mathrm{odd}}_{\lambda}$ is a solution of \eqref{eq:eq}.

		\emph{Step 1 (one-sided derivatives).} Fix \(\lambda>\lambda_{*}\) and \(u\in K^{\mathrm{odd}}_{\lambda}\). The perturbation argument in Step 1 of the proof of Lemma \ref{lem:danskin} reduces, on the odd subspace, to the scalar constraint \(G_{+,\lambda}(v)=0\): since \(\partial_s|_{s=1}G_{+,\lambda}(su)=\ip{G_{+,\lambda}'(u)}{u}<0\) by \eqref{eq:oddcq}, the implicit-function theorem gives for small \(h\) a point \(u_h=s(h)u\in\mathcal O_{\lambda+h}\) with \(s(h)=1+O(h)\). Since \(J_{\lambda}'(u)=0\),
		\[
			J^{\mathrm{odd}}(\lambda+h)\ \le\ J_{\lambda+h}(u_h)\ =\ J^{\mathrm{odd}}(\lambda)+\frac h2\nrm{u}_{2}^{2}+O(h^{2}),
		\]
		whence \(\limsup_{h\downarrow0}h^{-1}\bigl(J^{\mathrm{odd}}(\lambda+h)-J^{\mathrm{odd}}(\lambda)\bigr)\le\frac12\min_{K^{\mathrm{odd}}_{\lambda}}\nrm{u}_{2}^{2}\).

		Conversely, let \(h_n\downarrow0\), \(u_n\in K^{\mathrm{odd}}_{\lambda+h_n}\) and \(\lambda_n:=\lambda+h_n\). The bound just proved and \eqref{eq:coer2} bound \((u_n)\) in \(H^{1}_{0}(\Omega)\); along a subsequence \(u_n\rightharpoonup u\), and testing \(J_{\lambda_n}'(u_n)=0\) with \(u_n-u\) as in the proof of Lemma \ref{lem:select} gives \(u_n\to u\) in \(H^{1}_{0}(\Omega)\); after a further subsequence, \(J_{\lambda}(u)=\lim J_{\lambda_n}(u_n)=\lim J^{\mathrm{odd}}(\lambda_n)\le J^{\mathrm{odd}}(\lambda)\), while \(G_{+,\lambda}(u)=0\) and \(\tau(u)\ge2\varepsilon(\lambda)>0\), so \(u\in K^{\mathrm{odd}}_{\lambda}\). Moving \(u_n\) back by the implicit-function theorem to \(w_n:=s_nu_n\in\mathcal O_\lambda\) with \(s_n=1+O(h_n)\), one has \(J_{\lambda}'(u_n)=-h_nu_n\) and \(J_{\lambda}(w_n)=J_{\lambda}(u_n)+O(h_n^{2})\); hence
		\[
			J^{\mathrm{odd}}(\lambda)\le J_{\lambda}(w_n)=J_{\lambda_n}(u_n)-\frac{h_n}{2}\nrm{u_n}_{2}^{2}+O(h_n^{2}),
		\]
		which gives \(\liminf_{h\downarrow0}h^{-1}\bigl(J^{\mathrm{odd}}(\lambda+h)-J^{\mathrm{odd}}(\lambda)\bigr)\ge\frac12\min_{K^{\mathrm{odd}}_{\lambda}}\nrm{u}_{2}^{2}\). Together with the upper bound this yields \(\bigl(J^{\mathrm{odd}}\bigr)'_{+}(\lambda)=\frac12\min_{K^{\mathrm{odd}}_{\lambda}}\nrm{u}_{2}^{2}\); the same argument with \(h<0\) gives \(\bigl(J^{\mathrm{odd}}\bigr)'_{-}(\lambda)=\frac12\max_{K^{\mathrm{odd}}_{\lambda}}\nrm{u}_{2}^{2}\).

		On a compact subinterval $K$ of \((\lambda_{*},\infty)\) the level \(J^{\mathrm{odd}}\) is bounded: fixing an odd $\varphi_{0}\in H^{1}_{0}(\Omega)$ with $\varphi_{0}^{\pm}\not\equiv0$, \eqref{eq:oddG} shows that $s\mapsto G_{+,\lambda}(s\varphi_{0})$ is positive for small $s$ and dominated by $-ps^{2p}\bigl(\Psi(\varphi_{0}^{+})+\Psi_{\mathrm{c}}(\varphi_{0})\bigr)$ for large $s$, uniformly on $K$, since $\min_{K}a_{\lambda}>0$, $\max_{K}|\lambda|<\infty$ and $2p>2\kappa+2$. Its zeros are thus uniformly bounded; by Lemma \ref{lem:oddone}, $s(\lambda)\varphi_{0}\in\mathcal O_{\lambda}$ and $J^{\mathrm{odd}}(\lambda)\le J_{\lambda}(s(\lambda)\varphi_{0})\le C$ on $K$. Then \eqref{eq:coer2} with \(\nrm{u}_{2}^{2}\le\tau(u)/\lambda_{1}(\Omega)\) bounds \(\nrm{u}_{2}^{2}\) on \(K^{\mathrm{odd}}_{\lambda}\), so the one-sided derivatives are bounded and \(J^{\mathrm{odd}}\) is locally Lipschitz. Finally, \eqref{eq:oddmass} gives \(\nrm{u}_{2}^{2}\ge2\widehat{\rho}(\lambda,\bar{\mathcal T}^{\mathrm{odd}}(\lambda))>0\) on \(K^{\mathrm{odd}}_{\lambda}\), so \(\bigl(J^{\mathrm{odd}}\bigr)'_{+}>0\) and \(J^{\mathrm{odd}}\) is strictly increasing.

		\emph{Step 2 (a bound on $(\lambda_{*},\ell]$).} Fix $\ell>0$. For $\lambda\in(\lambda_{*},\ell]$ and $u\in K^{\mathrm{odd}}_{\lambda}$ the strict monotonicity gives $J_{\lambda}(u)=J^{\mathrm{odd}}(\lambda)\le J^{\mathrm{odd}}(\ell)$, and \eqref{eq:coeff} together with $a\tau+\lambda\nrm{u}_{2}^{2}\ge a_{\lambda}\tau>0$ gives $\frac{p-\kappa-1}{2p(\kappa+1)}b\,\tau(u)^{\kappa+1}\le J_{\lambda}(u)\le J^{\mathrm{odd}}(\ell)$. Hence
		\[
		\tau(u)\ \le\ \bar\tau_{1}:=\Bigl[\frac{2p(\kappa+1)J^{\mathrm{odd}}(\ell)}{(p-\kappa-1)b}\Bigr]^{\frac1{\kappa+1}},
		\qquad
		\nrm{u}_{2}^{2}\ \le\ \frac{\tau(u)}{\lambda_{1}(\Omega)}\ \le\ \frac{\bar\tau_{1}}{\lambda_{1}(\Omega)}=\mu_{0}(\ell),
		\]
		so $\bigl(J^{\mathrm{odd}}\bigr)'_{-}(\lambda)\le\mu_{0}(\ell)/2$ on $(\lambda_{*},\ell]$.

		\emph{Step 3 (an intermediate value).} Let $c>\mu_{0}(\ell)$ and put $f_{c}(\lambda):=J^{\mathrm{odd}}(\lambda)-\frac c2\lambda$. On $(\lambda_{*},\ell]$ one has $(f_{c})'_{+}=(J^{\mathrm{odd}})'_{+}-\frac c2\le\frac{\mu_{0}(\ell)-c}2<0$, so $f_{c}$ is strictly decreasing there; as $\lambda\to\infty$, Theorem \ref{thm:oddscale} gives $f_{c}(\lambda)\ge c'\lambda^{1+E}-\frac c2\lambda\to+\infty$. Hence $f_{c}$ attains its minimum over $(\lambda_{*},\infty)$, every minimizer $\tilde\lambda$ satisfies $\tilde\lambda\ge\ell$, and at such a point $(f_{c})'_{+}(\tilde\lambda)\ge0\ge(f_{c})'_{-}(\tilde\lambda)$, that is, by Step 1,
		\[
		\frac12\min_{K^{\mathrm{odd}}_{\tilde\lambda}}\nrm{u}_{2}^{2}\ \ge\ \frac c2\ \ge\ \frac12\max_{K^{\mathrm{odd}}_{\tilde\lambda}}\nrm{u}_{2}^{2}.
		\]
		Thus $\nrm{u}_{2}^{2}=c$ for every $u\in K^{\mathrm{odd}}_{\tilde\lambda}$, and $\bigl(J^{\mathrm{odd}}\bigr)'_{\pm}(\tilde\lambda)=\frac c2$: $J^{\mathrm{odd}}$ is differentiable at $\tilde\lambda$ with derivative $c/2$, and every $u\in K^{\mathrm{odd}}_{\tilde\lambda}$ is an odd, hence sign-changing, solution of \eqref{eq:eq} at multiplier $\tilde\lambda$ with $\nrm{u}_{2}^{2}=c$.
	\end{proof}

	\begin{remark}[Truncation and \eqref{eq:TI} are inactive in the odd class at large frequency]\label{rem:oddtrunc}
		Assume \textup{(H1)--(H4)}, $b>0$, $2<q<2(\kappa+1)$, and let $\delta>0$. By \eqref{eq:oddmassscal} every $u\in K^{\mathrm{odd}}_{\lambda}$ with $\lambda\ge\lambda_{0}$ satisfies $2\nrm{u^{\pm}}_{2}^{2}=\nrm{u}_{2}^{2}\ge c\lambda^{E}>2\delta^{2}$ for $\lambda$ large, by oddness; hence $K^{\mathrm{odd}}_{\lambda}\subset\Nnod_{\lambda,\delta}$, so, writing $K^{\mathrm{odd}}_{\lambda,\delta}$ and $J^{\mathrm{odd}}_{\delta}$ for the truncated objects formed inside the odd class, one has $K^{\mathrm{odd}}_{\lambda,\delta}=K^{\mathrm{odd}}_{\lambda}$ and $J^{\mathrm{odd}}_{\delta}(\lambda)=J^{\mathrm{odd}}(\lambda)$ for $\lambda$ large. Thus the truncated odd masses satisfy $m_{\delta}^{\pm}(\lambda)\asymp\lambda^{E}$ at large frequency.
	\end{remark}

	\begin{proposition}[General truncated class: large-frequency scaling and inactivity]\label{prop:generaltrunc}
	Assume \textup{(H1)--(H4)}, $b>0$, $2<q<2(\kappa+1)$.
	\begin{enumerate}
		\item[(i)] For every fixed $\delta>0$, there are $\lambda_{0}=\lambda_{0}(\delta)>0$ and constants $0<c\le C$, depending only on the data, such that for every $\lambda\ge\lambda_{0}$
		\begin{equation}\label{eq:generaltrunc}
			c\,\lambda^{1+E}\ \le\ J_{\delta}(\lambda)\ \le\ C\,\lambda^{1+E}.
		\end{equation}
		Moreover, for every fixed $C'>0$, if $\lambda_{n}\to\infty$ and $u_{n}\in\Nnod_{\lambda_{n}}$ satisfy $J_{\lambda_{n}}(u_{n})\le C'\lambda_{n}^{1+E}$, then
		\[
			\nrm{u_{n}}_{2}^{2}\asymp\lambda_{n}^{E},
			\qquad
			\tau(u_{n})\asymp\lambda_{n}^{\frac{1+E}{\kappa+1}}.
		\]
		In particular, whenever $K_{\lambda,\delta}\ne\varnothing$ at arbitrarily large $\lambda$, every $u\in K_{\lambda,\delta}$ satisfies $\nrm{u}_{2}^{2}\asymp\lambda^{E}$ along such frequencies.
		\item[(ii)] There is $\delta_{*}>0$, depending only on the data, such that for every $\delta\in(0,\delta_{*})$ there is $\lambda_{0}(\delta)>0$ with \textup{(TI)}$_{\lambda,\delta}$ valid for every $\lambda\ge\lambda_{0}(\delta)$. Moreover, if $\kappa\ge2$, the same conclusion holds for every fixed $\delta>0$ (with $\lambda_{0}$ depending on $\delta$), so no smallness restriction is needed.
	\end{enumerate}
\end{proposition}

	\begin{proof}[Proof of Proposition \ref{prop:generaltrunc}(i)]
		The lower bound in \eqref{eq:generaltrunc} follows from $\Nnod_{\lambda,\delta}\subset\Nnod_{\lambda}$ and the universal lower bound of Theorem \ref{thm:oddscale}. For the upper bound, the test point $u=s_{0}v_{\varepsilon}$ in the proof of Theorem \ref{thm:oddscale} has both nodal masses of order $\lambda^{E}$; hence, for fixed $\delta$, it belongs to $\Nnod_{\lambda,\delta}$ for all sufficiently large $\lambda$, and $J_{\delta}(\lambda)\le J_{\lambda}(u)\le C\lambda^{1+E}$.

		Let now $C'>0$ and let $u_{n}$ be as in the second assertion. From \eqref{eq:coeff}, the non-negativity of all three terms gives $\mathfrak{m}_{n}:=\nrm{u_{n}}_{2}^{2}/\lambda_{n}^{E}\le C'$ and $\mathcal S_{n}:=\tau(u_{n})/\lambda_{n}^{(1+E)/(\kappa+1)}\le C'$, after enlarging $C'$ if necessary. The two-step argument of Theorem \ref{thm:oddscale} (first rule out $\mathfrak{m}_{n}\to0$ using the universal lower bound $J_{\lambda}(u)\ge c\lambda^{1+E}$ for $u\in\Nnod_{\lambda}$ and \eqref{eq:cond2}--\eqref{eq:gn}; then rule out $\mathcal S_{n}\to0$ once $\mathfrak{m}_{n}\in[c,C']$) applies verbatim and yields $\mathfrak{m}_{n}\ge c$ and $\mathcal S_{n}\ge c$. Together with the displayed upper bounds this proves the claimed two-sided estimates.
	\end{proof}

	\begin{proposition}[Large-frequency lower bounds for the nodal components]\label{prop:masscomp}
		Assume \textup{(H1)--(H4)}, $b>0$, $2<q<2(\kappa+1)$, and fix $C>0$. Put
		\[
			\zeta:=\begin{cases}
				E, & q\ge4,\\[2pt]
				\dfrac{(\kappa-1)(2p-q)}{(p-2)\bigl((2\kappa+2)(p-1)-q\kappa\bigr)}, & q<4.
			\end{cases}
		\]
		Then $\zeta\ge0$, and there are $\lambda_{0}>0$ and $c>0$, depending only on the data and $C$, such that every $\lambda\ge\lambda_{0}$ and every $u\in\Nnod_{\lambda}$ with $J_{\lambda}(u)\le C\lambda^{1+E}$ satisfy
		\[
			\nrm{u^{\pm}}_{2}^{2}\ \ge\ c\,\lambda^{\zeta}.
		\]
	\end{proposition}

	\begin{proof}
		Write $m_{\pm}:=\nrm{u^{\pm}}_{2}^{2}$, $\mathfrak{m}_{\pm}:=m_{\pm}/\lambda^{E}$ and $\mathcal S_{\pm}:=\tau(u^{\pm})/\lambda^{\Gamma}$, where $\Gamma:=(1+E)/(\kappa+1)$. By \eqref{eq:coeff} for the upper bounds and the second assertion of Proposition \ref{prop:generaltrunc}(i) with $C'=C$ for the lower ones (failure along a sequence $\lambda_{n}\to\infty$ is a contradiction), there are $\lambda_{0}>0$ and constants $0<c_{\mathrm{sc}}\le C_{\mathrm{sc}}$, depending only on the data and $C$, such that $\mathfrak{m}:=\mathfrak{m}_{+}+\mathfrak{m}_{-}\in[c_{\mathrm{sc}},C_{\mathrm{sc}}]$ and $\mathcal S:=\tau(u)/\lambda^{\Gamma}\in[c_{\mathrm{sc}},C_{\mathrm{sc}}]$ for every $\lambda\ge\lambda_{0}$ and every $u\in\Nnod_{\lambda}$ with $J_{\lambda}(u)\le C\lambda^{1+E}$. In particular $\tau(u)\ge c_{\mathrm{sc}}\lambda^{\Gamma}$ and $\mathcal S_{\pm}\le C_{\mathrm{sc}}$.

		We treat $u^{-}$, the other sign being identical. The negative Nehari identity reads $M(\tau)\tau(u^{-})+\lambda m_{-}=p(\Psi(u^{-})+\Psi_{\mathrm{c}})$. Drop $\lambda m_{-}\ge0$ and use $M(\tau)\ge b\tau^{\kappa}\ge b c_{\mathrm{sc}}^{\kappa}\lambda^{\kappa\Gamma}$. Let $\vartheta=(2p-q)/2$. By \eqref{eq:gn} and the Choquard Cauchy--Schwarz inequality,
		\[
		\Psi(u^{-})\le C_{\star}m_{-}^{\vartheta}\tau(u^{-})^{q/2},
		\qquad
		\Psi_{\mathrm{c}}\le C\bigl(\tau(u^{+})\tau(u^{-})\bigr)^{q/4}(m_{+}m_{-})^{\vartheta/2}.
		\]
		Using $\tau(u^{+})^{q/4}m_{+}^{\vartheta/2}\le C\lambda^{(1+E)/2}$ (from $\mathcal S_{+},\mathfrak{m}_{+}\le C_{\mathrm{sc}}$ and $q\Gamma/4+\vartheta E/2=(1+E)/2$), dividing by $\lambda^{1+E}$ gives
		\begin{equation}\label{eq:complower}
			b c_{\mathrm{sc}}^{\kappa}\,\mathcal S_{-}
			\ \le\ pC_{\star}\mathfrak{m}_{-}^{\vartheta}\mathcal S_{-}^{q/2}
			+C\mathfrak{m}_{-}^{\vartheta/2}\mathcal S_{-}^{q/4},
		\end{equation}
		with $C$ depending only on the data and $C_{\mathrm{sc}}$.

		Suppose now that $\mathfrak{m}_{-,n}\to0$ along a sequence $\lambda_{n}\to\infty$; write $\mathcal S_{n}:=\mathcal S_{-}$ at $u_{n}$, so $\mathcal S_{n}\le C_{\mathrm{sc}}$. If $q\ge4$, then $q/2-1>0$, so the coefficient of the first term on the right of \eqref{eq:complower} tends to $0$; for $n$ large it is at most $bc_{\mathrm{sc}}^{\kappa}/2$, and hence
		\[
			\frac{b c_{\mathrm{sc}}^{\kappa}}{2}\ \le\ C\mathfrak{m}_{-,n}^{\vartheta/2}\mathcal S_{n}^{q/4-1}\ \longrightarrow\ 0,
		\]
		where we divided by $\mathcal S_{n}>0$ and used $q/4-1\ge0$. This is a contradiction.

		If $q<4$, put $\varsigma:=2\vartheta/(4-q)>1$ and
		\[
			T_{*}:=\Bigl(\frac{4C}{b c_{\mathrm{sc}}^{\kappa}}\Bigr)^{\frac{4}{4-q}}\mathfrak{m}_{-,n}^{\frac{2\vartheta}{4-q}}.
		\]
		On the set $\mathcal S_{n}\ge T_{*}$ the second term of \eqref{eq:complower} is at most $(b c_{\mathrm{sc}}^{\kappa}/4)\mathcal S_{n}$, while for $n$ large the first one is also at most $(b c_{\mathrm{sc}}^{\kappa}/4)\mathcal S_{n}$; \eqref{eq:complower} is then impossible. Hence $\mathcal S_{n}<T_{*}$. By Poincar\'e's inequality on $u^{-}$,
		\[
			\lambda_{1}(\Omega)\,\mathfrak{m}_{-,n}\lambda_{n}^{E}
			\ \le\ \tau(u_{n}^{-})=\mathcal S_{n}\lambda_{n}^{\Gamma}
			\ <\ T_{*}\lambda_{n}^{\Gamma},
		\]
		that is $\mathfrak{m}_{-,n}^{\varsigma-1}\ge c\lambda_{n}^{E-\Gamma}$. Since $\varsigma-1=2(p-2)/(4-q)$ and $\Gamma-E=(1-\kappa E)/(\kappa+1)$, this yields
		\[
			m_{-,n}=\mathfrak{m}_{-,n}\lambda_{n}^{E}\ \ge\ c\,\lambda_{n}^{\zeta}.
		\]
		The same argument applies to $u^{+}$.
	\end{proof}

	\begin{proof}[Proof of Proposition \ref{prop:generaltrunc}(ii)]
		Fix $\delta>0$. By Proposition \ref{prop:generaltrunc}(i) there are $\lambda_{0}(\delta)>0$ and $C_{0}>0$, depending only on the data, such that $\Jdelta(\lambda)\le C_{0}\lambda^{1+E}$ for every $\lambda\ge\lambda_{0}(\delta)$. For $\lambda\ge\max\{\lambda_{0}(\delta),1\}$ and $u\in X_{\lambda,\delta}$ we have $J_{\lambda}(u)\le\Jdelta(\lambda)+1\le(C_{0}+1)\lambda^{1+E}$, so Proposition \ref{prop:masscomp} gives
		\[
			\nrm{u^{\pm}}_{2}^{2}\ \ge\ c\,\lambda^{\zeta}
		\]
		with $c>0$ depending only on the data. Set $\delta_{*}:=\sqrt c$. If $\delta\in(0,\delta_{*})$ and $\kappa=1$, then $q<4$, hence $\zeta=0$, and $\nrm{u^{\pm}}_{2}\ge\sqrt c>\delta$ uniformly at large frequency, which is \textup{(TI)}$_{\lambda,\delta}$. If $\kappa\ge2$, then $\zeta>0$ because $2<q<2(\kappa+1)$ (the case $q<4$ in the definition of $\zeta$ still has $\kappa-1>0$); for every fixed $\delta>0$, choosing $\lambda$ large enough that $c\lambda^{\zeta}>(\delta+1)^{2}$ gives \textup{(TI)}$_{\lambda,\delta}$ with gap $1$. This also proves the stated $\delta<\delta_{*}$ clause in that range.
	\end{proof}

	\begin{proof}[Proof of Proposition \ref{prop:gtrunc}]
		Fix $\ell>L$, where $L=\max\{\lambda_{0}(\delta),\lambda_{\mathrm{nd}}\}$ is as in the statement. On $[L,\infty)$ we have \textup{(ND)}$_{\lambda,\delta}$ by assumption and \textup{(TI)}$_{\lambda,\delta}$ by Proposition \ref{prop:generaltrunc}(ii); the proof of Lemma \ref{lem:danskin} is local and therefore applies on this half-line. In particular $\Jdelta$ is locally Lipschitz on $(L,\infty)$ with the derivative formulas \eqref{eq:danskin}, and $(\Jdelta)'_{+}\ge\delta^{2}>0$ because $\nrm{u^{\pm}}_{2}\ge\delta$. Hence $\Jdelta$ is strictly increasing on $[L,\infty)$; in particular $\Jdelta(\lambda)\le\Jdelta(\ell)$ for $\lambda\in[L,\ell]$. For $u\in K_{\lambda,\delta}$, \eqref{eq:coeff} and $a\tau+\lambda\nrm{u}_{2}^{2}\ge a_{\lambda}\tau>0$ yield
		\[
			\frac b2\Bigl(\frac1{\kappa+1}-\frac1p\Bigr)\tau(u)^{\kappa+1}
			\ \le\ J_{\lambda}(u)\ \le\ \Jdelta(\ell),
		\]
		with $\mu_{\delta}(\ell):=\frac1{\lambda_{1}(\Omega)}\Bigl[\frac{2p(\kappa+1)}{(p-\kappa-1)b}\,\Jdelta(\ell)\Bigr]^{\frac1{\kappa+1}}$, so that $\Upsilon_{\delta}(\ell)=\max\{\mu_{\delta}(\ell),\,2\Jdelta(\ell)/(\ell-L)\}$. By Poincar\'e's inequality, $\nrm{u}_{2}^{2}\le\mu_{\delta}(\ell)\le\Upsilon_{\delta}(\ell)$ on $[L,\ell]$. Thus $(\Jdelta)'_{-}\le\mu_{\delta}(\ell)/2$ and $(\Jdelta)'_{+}\le\mu_{\delta}(\ell)/2$ on this interval.

		Let $c>\Upsilon_{\delta}(\ell)$ and $f_{c}(\lambda):=\Jdelta(\lambda)-\frac c2\lambda$. On $[L,\ell]$, $(f_c)'_+\le(\mu_\delta(\ell)-c)/2<0$; on $(\lambda_*,L)$, $\Jdelta\ge0$ and $\ell-\lambda>\ell-L$ give
		\[
			f_c(\lambda)-f_c(\ell)=\Jdelta(\lambda)-\Jdelta(\ell)+\frac c2(\ell-\lambda)\ge-\Jdelta(\ell)+\frac c2(\ell-L)>0.
		\]
		Thus $f_c(\lambda)>f_c(\ell)$ for every $\lambda<\ell$, while Proposition \ref{prop:generaltrunc}(i) gives $f_c(\lambda)\ge c'\lambda^{1+E}-\frac c2\lambda\to+\infty$ as $\lambda\to\infty$. Hence $f_c$ has a minimizer $\tilde\lambda\ge\ell$, at which $(f_c)'_+\ge0\ge(f_c)'_-$. As in Step 3 of the proof of Theorem \ref{thm:oddinterval}, \eqref{eq:danskin} then yields $\frac12\min_{K_{\tilde\lambda,\delta}}\nrm{u}_{2}^{2}\ge\frac c2\ge\frac12\max_{K_{\tilde\lambda,\delta}}\nrm{u}_{2}^{2}$, so every $u\in K_{\tilde\lambda,\delta}$ satisfies $\nrm{u}_{2}^{2}=c$ and $(\Jdelta)'_{\pm}(\tilde\lambda)=c/2$. By Lemma \ref{lem:T1} and Lemma \ref{lem:manifold}, every $u\in K_{\tilde\lambda,\delta}$ is a sign-changing weak solution of \eqref{eq:eq}; hence $\mathfrak M_{\delta}\supset(\Upsilon_{\delta}(\ell),\infty)$.
	\end{proof}

	\subsection{The mass-positivity dichotomy}
	\begin{proof}[Proof of Theorem \ref{thm:dichotomy}]
		\emph{(1)} Adding the two Nehari identities (equivalently, $\lambda=\lambda(u)$ in \eqref{eq:lamu}) gives $M(\tau)\tau+\lambda\nrm{u}_{2}^{2}=p\Psi(u)$, the cross terms assembling into the full Choquard functional. For $\lambda\le0$, Poincar\'e gives $\lambda\nrm{u}_{2}^{2}\ge\min\{\lambda,0\}\tau/\lambda_{1}$; for $\lambda\ge0$ the term is non-negative. Hence, with $m:=\nrm{u}_{2}^{2}$ and the first inequality of \eqref{eq:gn} applied to $w=u$,
		\[
		a_{\lambda}\tau+b\tau^{\kappa+1}\ \le\ p\Psi(u)\ \le\ pC_{\star}\,m^{\,p-q/2}\,\tau^{\,q/2},
		\qquad 1<\frac q2\le\kappa+1.
		\]
		If $q=2(\kappa+1)$, the $b$-term alone gives $b\tau^{\kappa+1}\le pC_{\star}m^{p-q/2}\tau^{\kappa+1}$, so $m^{p-q/2}\ge b/(pC_{\star})$, which is \eqref{eq:masspos} (here $p-q/2=p-\kappa-1>0$ by \textup{(H4)}). If $q<2(\kappa+1)$, the two single-term inequalities give the two-sided bound
		\[
		\tau^{\,q/2-1}\ \ge\ \frac{a_{\lambda}}{pC_{\star}m^{\,p-q/2}},
		\quad
		\tau^{\,\kappa+1-q/2}\ \le\ \frac{pC_{\star}m^{\,p-q/2}}{b}.
		\]
		Raising the first to the power $\kappa+1-q/2$ and the second to the power $q/2-1$ and combining yields
		$a_{\lambda}^{\kappa+1-q/2}\,b^{\,q/2-1}\le\bigl(pC_{\star}m^{\,p-q/2}\bigr)^{\kappa}$, which is \eqref{eq:masspos}. Since $q>2$ the exponent of $b$ is positive, so $\rho_{*}(\lambda)\to0$ as $b\to0$.

		\emph{Large-frequency gain.} Assume now $q<2(\kappa+1)$; put $\vartheta=(2p-q)/2$, $\Gamma=(1+E)/(\kappa+1)$ and, for $\lambda\ge1$ and $u\in\Nnod_{\lambda}$, $\mathfrak{m}:=\nrm{u}_{2}^{2}/\lambda^{E}$ and $\mathcal S:=\tau(u)/\lambda^{\Gamma}$. Since $(\kappa+1)\Gamma=1+E$ and $\vartheta E+\frac q2\Gamma=1+E$, as follows from \eqref{eq:oddED}, the first identity of \eqref{eq:cond2} and \eqref{eq:gn} give, after division by $\lambda^{1+E}$,
		\[
			a\mathcal S\lambda^{\Gamma-(1+E)}+b\mathcal S^{\kappa+1}+\mathfrak{m}
			\ \le\ pC_{\star}\mathfrak{m}^{\vartheta}\mathcal S^{q/2}.
		\]
		Suppose that $\mathfrak{m}_{n}\to0$ along $\lambda_{n}\to\infty$, $u_{n}\in\Nnod_{\lambda_{n}}$, and write $\mathcal S_{n}$ for $\mathcal S$. Dropping the non-negative first term gives $b\mathcal S_{n}^{\kappa+1}\le pC_{\star}\mathfrak{m}_{n}^{\vartheta}\mathcal S_{n}^{q/2}$; as $d:=\kappa+1-q/2>0$, this yields $\mathcal S_{n}\le C\mathfrak{m}_{n}^{\vartheta/d}\to0$. Dividing \eqref{eq:coeff} by $\lambda_{n}^{1+E}$ then gives
		\[
			\frac{J_{\lambda_{n}}(u_{n})}{\lambda_{n}^{1+E}}
			=\frac a2\Bigl(1-\frac1p\Bigr)\mathcal S_{n}\lambda_{n}^{\Gamma-(1+E)}
			+\frac b2\Bigl(\frac1{\kappa+1}-\frac1p\Bigr)\mathcal S_{n}^{\kappa+1}
			+\frac12\Bigl(1-\frac1p\Bigr)\mathfrak{m}_{n}\ \longrightarrow\ 0,
		\]
		contradicting the lower bound $J_{\lambda_{n}}(u_{n})\ge c\lambda_{n}^{1+E}$ of Theorem \ref{thm:oddscale}. Hence $\mathfrak{m}$ is bounded away from $0$ at large frequency, which is \eqref{eq:massgrowth}.

		\emph{(2)} Fix $\lambda\in\R$, two points $x_{\pm}\in\Omega$ with $|x_{+}-x_{-}|\ge d_{0}>0$, and $\varphi\in C_{c}^{\infty}(B(0,1))$ with $0\le\varphi\le1$ and $\varphi\ge c>0$ on $B(0,\frac12)$; for $\varepsilon$ small enough that $B(x_{\pm},\varepsilon)\subset\Omega$ put $v_{\varepsilon}:=\varphi\bigl((\cdot-x_{+})/\varepsilon\bigr)-\varphi\bigl((\cdot-x_{-})/\varepsilon\bigr)$. The two parts are translates of one another, so by the translation invariance of the Riesz kernel on $\R^{N}$ (functions extended by zero),
		\[
		\begin{aligned}
			&\tau_{\pm}=\tau_{\varepsilon}=\varepsilon^{N-2}\nrm{\nabla\varphi}_{2}^{2},\quad
			m_{\pm}=m_{\varepsilon}=\varepsilon^{N}\nrm{\varphi}_{2}^{2},\\
			&\Psi(v_{\varepsilon}^{+})=\Psi(v_{\varepsilon}^{-})=:\Psi_{\varphi},\quad
			\Psi_{\mathrm c,\varepsilon}:=\Psi(v_{\varepsilon}^{+},v_{\varepsilon}^{-}),\\
			\Psi_{\varphi}=\varepsilon^{N+\alpha}\Psi(\varphi)\quad\text{(by scaling)},
		\end{aligned}
		\]
		and $0<\Psi_{\mathrm c,\varepsilon}\le C\varepsilon^{2N}d_{0}^{\alpha-N}=o(\Psi_{\varphi})$. Consequently $G_{+}(sv_{\varepsilon})=G_{-}(sv_{\varepsilon})$ for every $s>0$, and after division by $s^{2}$ the diagonal Nehari equation reads $h_{\varepsilon}(s)=0$ with
		\[
		h_{\varepsilon}(s):=a\tau_{\varepsilon}+\lambda m_{\varepsilon}+b\,2^{\kappa}\tau_{\varepsilon}^{\kappa+1}s^{2\kappa}-p\bigl(\Psi_{\varphi}+\Psi_{\mathrm c,\varepsilon}\bigr)s^{2p-2}.
		\]
		Here $A_{0}:=a\tau_{\varepsilon}+\lambda m_{\varepsilon}>0$ as soon as $\varepsilon$ is chosen with $\varepsilon^{2}<a\nrm{\nabla\varphi}_{2}^{2}/(|\lambda|\nrm{\varphi}_{2}^{2})$ when $\lambda<0$ (and automatically for $\lambda\ge0$), so that $h_{\varepsilon}(0)=A_{0}>0$ and $h_{\varepsilon}(s)\to-\infty$; since $p-1>\kappa$, $h_{\varepsilon}'$ changes sign exactly once (from $+$ to $-$), so $h_{\varepsilon}$ is unimodal and has a unique positive root $s_{\varepsilon}$ (strictly decreasing if $b=0$); thus $u_{\varepsilon}:=s_{\varepsilon}v_{\varepsilon}\in\Nnod_{\lambda}$. At the root, with $B:=b\,2^{\kappa}\tau_{\varepsilon}^{\kappa+1}$,
		\[
		p\bigl(\Psi_{\varphi}+\Psi_{\mathrm c,\varepsilon}\bigr)s_{\varepsilon}^{2p-2}=A_{0}+B\,s_{\varepsilon}^{2\kappa},
		\]
		so $Bs_{\varepsilon}^{2\kappa}\ge A_{0}$ gives $s_{\varepsilon}^{2(p-\kappa-1)}\le2B/(p\Psi_{\varphi})$ and $A_{0}\ge Bs_{\varepsilon}^{2\kappa}$ gives $s_{\varepsilon}^{2(p-1)}\le2A_{0}/(p\Psi_{\varphi})$. Therefore
		\[
		\nrm{u_{\varepsilon}}_{2}^{2}=2s_{\varepsilon}^{2}m_{\varepsilon}\ \le\ 2m_{\varepsilon}\max\Bigl\{\bigl(2A_{0}/(p\Psi_{\varphi})\bigr)^{\frac1{p-1}},\ \bigl(2B/(p\Psi_{\varphi})\bigr)^{\frac1{p-\kappa-1}}\Bigr\}.
		\]
		For small $\varepsilon$, $A_{0}\le C\varepsilon^{N-2}$ ($\lambda$ fixed) and $\Psi_{\varphi}=\varepsilon^{N+\alpha}\Psi(\varphi)$, so the two terms are $O\bigl(\varepsilon^{N-\frac{2+\alpha}{p-1}}\bigr)=O\bigl(\varepsilon^{\frac{q-2}{p-1}}\bigr)$ and $O\bigl(\varepsilon^{N-\frac{N+\alpha-(N-2)(\kappa+1)}{p-\kappa-1}}\bigr)=O\bigl(\varepsilon^{\frac{q-2\kappa-2}{p-\kappa-1}}\bigr)$. For $b=0$ only the first occurs, with positive exponent since $q>2$; for $b>0$ and $q>2(\kappa+1)$ both exponents are positive. Hence $\nrm{u_{\varepsilon}}_{2}^{2}\to0$, which is \eqref{eq:collapse}. For every fixed $\lambda\in\R$ the root $s_{\varepsilon}$ exists as above, so the family in particular gives $\Nnod_{\lambda}\ne\varnothing$; the mass estimate and the collapse statement are restricted to the two regimes $b=0$ and $b>0$, $q>2(\kappa+1)$.
	\end{proof}

	\emph{The lower end and the Kirchhoff coefficient.} For a fixed reference shape $v$, with $m_{\mathrm b}:=\nrm{v}_{2}^{2}$, $\tau_{\mathrm b}:=\tau(v)$ and $\Psi_{0}:=\Psi(v)$, balancing the Kirchhoff against the Choquard term in the Nehari condition $a\tau_{\mathrm b}s^{2}+b\tau_{\mathrm b}^{\kappa+1}s^{2\kappa+2}=p\Psi_{0}s^{2p}$ at $\lambda=0$ fixes the scale $s_0>0$ by $s_0^{2(p-\kappa-1)}=b\tau_{\mathrm b}^{\kappa+1}/(p\Psi_{0})$ and the mass
	\begin{equation}
		m_{\mathrm{th}}=m_{\mathrm b}\Bigl(\frac{b\tau_{\mathrm b}^{\kappa+1}}{p\Psi_{0}}\Bigr)^{\frac{1}{p-\kappa-1}}=m_{\mathrm b}s_0^{2},
	\end{equation}
	which tends to $0$ as $b\downarrow0$, the exponent being positive by \textup{(H4)}. The bound \eqref{eq:lowerend} of Proposition \ref{prop:lowerend} is a different object: it is uniform on bounded ranges of $b$ --- notably as $b\downarrow0$ --- while its threshold depends on $b$ through $\bar{\mathcal T}(0)=(J_{0}(u_{0})+1)/\gamma_{0}(0)$ in \eqref{eq:deltas}, and $\widehat{\rho}$ decreases with $\bar{\mathcal T}$.

	\begin{remark}[The one-signed analogue]\label{rem:consist}
		Replacing throughout ``$u^{\pm}\not\equiv0$'' and the pair ``$u^{+}$, $u^{-}$'' by ``$u\ge0$, $u\not\equiv0$'' yields the \emph{one-signed} action ground state at frequency $\lambda$ together with its mass interval. The natural-constraint step is simpler: the one-signed Nehari set is the single $C^{1}$ equation $G(u):=M(\tau)\tau+\lambda\nrm{u}_{2}^{2}-p\Psi=0$, a hypersurface near any $u$ with $G'(u)[u]\ne0$, so the classical multiplier rule gives $J_{\lambda}'(u)=0$ directly (test against $u$), and the deformation-and-degree argument of Lemma \ref{lem:descent} is not needed.
	\end{remark}

\section*{Funding}
	This research did not receive any specific grant from funding agencies in the public, commercial, or not-for-profit sectors.

	\section*{Declaration of competing interest}
	The author declares that there are no known competing financial interests or personal relationships that could have appeared to influence the work reported in this paper.

	\section*{Data availability}
	No data was used for the research described in the article.

\end{document}